\documentclass[11pt,a4paper]{article}
\usepackage[T1]{fontenc}
\usepackage[utf8]{inputenc}
\usepackage[british]{babel}
\usepackage[a4paper,margin=30mm]{geometry}
\usepackage{amsmath,amssymb,amsthm}
\usepackage[shortlabels]{enumitem}
\usepackage{array,booktabs}
\usepackage{graphicx}
\usepackage[numbers,sort&compress]{natbib}
\usepackage[colorlinks=true,allcolors=blue]{hyperref}

\theoremstyle{plain}
\newtheorem{theorem}{Theorem}[section]
\newtheorem{proposition}[theorem]{Proposition}
\newtheorem{lemma}[theorem]{Lemma}
\newtheorem{corollary}[theorem]{Corollary}
\theoremstyle{definition}
\newtheorem{assumption}[theorem]{Assumption}
\newtheorem{definition}[theorem]{Definition}

\numberwithin{equation}{section}
\newcommand{\dd}{\,\mathrm d}
\DeclareMathOperator{\Tr}{tr}
\DeclareMathOperator{\softplus}{softplus}
\DeclareMathOperator{\supp}{supp}
\DeclareMathOperator{\KL}{KL}

\title{Minimax estimation of the diffusion coefficient of a multidimensional stochastic process via neural networks\thanks{This work was supported by the French National Research Agency (ANR) under the France 2030 program, reference ANR-23-EXMA-0011 (MIRTE project).}}

\author{%
Mathis Ribordy\thanks{CEREMADE, CNRS, Université Paris Dauphine-PSL, Place du Maréchal de Lattre de Tassigny, 75016 Paris, France. E-mail: \texttt{ribordy@ceremade.dauphine.fr}. ORCID: 0009-0001-6061-0594.}}

\date{}

\begin{document}

\maketitle

\begin{abstract}
This paper focuses on the estimation of the diffusion coefficient of a multidimensional, time-homogeneous stochastic process over a compact domain using neural networks, based on high-frequency observations of independent paths. We introduce a neural network estimator that is positive definite by construction, as required by downstream financial applications. Under conditions on the time step, we show that the minimax rate of convergence over a class of diffusion coefficients defined by nonlinear wavelet approximation is $(\log(NM)/(NM))^{2m/(2m+1)}$ where $NM$ is the number of observations and $m$ the approximation order of the class, and that our estimator achieves this rate. In the numerical experiments in dimensions $2$ and $5$, the estimation risk decreases with the number of paths as predicted by our upper bound, and the estimator has a smaller risk than a kernel estimator and a projection on the prewavelet basis.\end{abstract}

\section{Introduction}
\label{sec:introduction}

In this paper, we study the nonparametric estimation of the diffusion coefficient of a multidimensional, time-homogeneous stochastic process, from $N$ independent paths observed at high frequency over a finite horizon. We determine the minimax rate over a class of diffusion coefficients whose wavelet expansion is well approximated by its largest terms, and we show that a neural network estimator, positive definite by construction, attains it.

Let $T > 0$, and let $(\Omega, \mathcal F, (\mathcal F_t)_{t \ge 0}, \mathbb P)$ be a filtered probability space satisfying the usual conditions. We consider the $d$-dimensional stochastic process $X = (X_t)_{t \in [0,T]}$ that solves the stochastic differential equation
\begin{equation}
\label{eq:sde}
\left\{ \begin{aligned}&\dd X_t = b(X_t) \dd t + \sigma(X_t) \dd B_t, \\
    &X_0 \quad \mathcal F_0\text{-measurable with law} \quad \nu,
\end{aligned} \right.
\end{equation}
where $b: \mathbb R^d \to \mathbb R^d$ is of class $C^2$ and bounded together with its derivatives, $B=(B_t)_{t \in [0,T]}$ is a $d$-dimensional Brownian motion, and $\sigma: \mathbb R^d \to \mathbb R^{d\times d}$ is unknown. 

The law of $X$ depends on $\sigma$ only through the diffusion coefficient $a := \sigma \sigma^\top$ \citep{StroockVaradhan1979}, so that $\sigma$ is identifiable only up to an orthogonal transformation. We therefore aim to estimate $a : \mathbb R^d \to \mathbb S_+^d$, where $\mathbb S_+^d$ is the set of symmetric positive semidefinite $d \times d$ matrices.

Stochastic processes provide a widely used framework for modelling continuous-time random dynamics in fields such as finance \citep{Merton1973,Vasicek1977,CoxIngersollRoss1985}, biology \citep{Fisher1937,Turing1952}, physics \citep{Kramers1940,Chandrasekhar1943}, and engineering \citep{KalmanBucy1961,Kushner1967}. More recently, they have become the basis of diffusion-based generative modelling \citep{HoEtAl2020,SongEtAl2021}.

Over a short interval of length $\Delta > 0$, the increments of $X$ are mostly driven by the diffusion coefficient (whose contribution is of order $\sqrt{\Delta}$, whereas that of the drift $b$ is of order $\Delta$). High-frequency observations, that is, observations for which $\Delta \to 0$, consequently provide direct information about the diffusion coefficient.

There are two ways to recover the information carried by the increments: either we observe a single path, often under an additional assumption such as ergodicity, or we observe several paths over a finite horizon. Here, we assume that we have access to $N$ independent copies $X^{(1)}, \dots , X^{(N)}$ of $X$, each observed at high frequency on the uniform time grid $t_n = n\Delta$, $0 \le n \le M$, with $\Delta = T/M \to 0$.

This setting combines three difficulties. First, the $M$ observations of a path are strongly dependent and $T$ is fixed, so that refining the time grid does not replace new paths. Second, $a$ takes values in the $d \times d$ symmetric matrices, so the number of real functions to estimate, $d(d+1)/2$, grows quadratically with $d$. Third, in order to ensure the well-posedness of downstream financial applications, every prediction must be symmetric positive definite, and a least-squares estimator over a class of functions, such as a class of neural networks, need not satisfy this geometric constraint.

\subsection{Approach and contributions}
\label{sec:contributions}

We address the nonparametric estimation of the diffusion coefficient $a$ over a compact set $Q \subset \mathbb R^d$ using neural networks. More precisely, our estimation target is the restriction
\begin{equation*}
a_0 := a \mathbf 1_Q .
\end{equation*}

The assumption of a compact domain is standard in the literature \citep{Hoffmann1999Adaptive,ComteGenonCatalotRozenholc2007,EllaMintsa2024,OgaKoike2024,ZhaoLiuHoffmann2026}. In the following, a function defined on $Q$ is extended by zero outside $Q$. We assume that, for all $x \in \mathbb R^d$, the eigenvalues of $a(x)$ are bounded from below by a constant $\lambda > 0$, so that $a$ is positive definite. 

We expand $a_0$ in a tensor basis of compactly supported spline prewavelets \citep{ChuiWang1992,ChuiQuak1992,Jia2006} and assume that, for an order $m \ge 2$ and a radius $R > 0$, the error of the expansion restricted to its $S$ largest coefficients is at most $RS^{-m}$ for every integer $S \ge 1$. The class is defined in Section~\ref{sec:class}, where an additional condition bounds each coefficient. Such classes are the classes of nonlinear approximation \citep{DeVore1998}. They contain diffusion coefficients whose variations are concentrated in unknown regions of $Q$, a setting in which, in nonparametric regression, neural networks outperform kernel and projection estimators \citep{DonohoJohnstone1998,HayakawaSuzuki2020}.

We impose on our estimator the positivity constraint satisfied by $a$ on $Q$. When the coordinates of $X$ are the log-prices of $d$ assets, $w^\top a(x)w$ is the instantaneous variance of the portfolio with weights $w\in\mathbb R^d$. An estimate with a negative eigenvalue therefore attributes a negative variance to some portfolio, and an optimizer under a risk budget may then take arbitrarily large positions \citep{SchmelzerHauser2013}. Moreover, applications such as principal component analysis and portfolio optimization rely on positive definiteness. Yet several estimators designed for high-frequency data give up this property in exchange for accuracy \citep{HayashiYoshida2005,AitSahaliaFanXiu2010,FanLiYu2012}, as pointed out in \cite{BoudtEtAl2017}. The usual remedy is a projection onto the cone of positive semidefinite matrices after the estimation, which distorts the accuracy of the individual entries \citep{FanLiYu2012}.

We impose the constraint in the estimator itself instead. A neural network $H$ produces a vector, which we compose with an operator $\mathcal A$ that maps it to a positive definite matrix. Our estimator is of the form $(\mathcal A \circ H)\mathbf 1_Q$. We do not claim that neural networks outperform a thresholding estimator built on this basis, however, such an estimator would require the basis to be known and would have to be projected onto the positive definite matrices afterwards. 

\paragraph{Contributions.}
\begin{enumerate}[(i)]
\item We determine the minimax rate of convergence for $d \ge 2$ over the class described above, with a condition on the time step $\Delta$, and we give one-sided bounds outside this condition.  When $d \ge 3$, we show that the rate cannot hold for every time step, since the number $N$ of paths alone bounds the accuracy of every estimator from below. To our knowledge, no minimax rate was available for multidimensional diffusion coefficients observed along independent paths over a finite horizon.
\item We develop two tools. 
  \begin{enumerate}[(a)] 
  \item We bound the $\chi^2$ divergence between the transition densities of two stochastic processes whose diffusion coefficients differ by a function $g$ by a constant times $\lVert g\rVert^2_{L_2}+\Delta\lVert\nabla g\rVert^2_{L_2}$.
  \item We propose the operator $\mathcal A$, a variant of the factorization $LDL^\top$ in the spirit of \cite{PinheiroBates1996}. The operator is smooth, and its inverse is explicit and can be approximated, together with its derivatives, by neural networks of fixed depth (Section~\ref{sec:estimator}).
  \end{enumerate}
\item We prove an approximation result for the same class. Neural networks with the activation $\tanh$ approximate each of its elements in $L_2(Q)$, with a number of nonzero weights of the order of the number of terms that the expansion in the basis needs for the same accuracy, and with a control of the derivatives (Section~\ref{sec:upper}). Results of this kind are known in $L_2(\mathbb R^d)$ for functions that are sparse in affine systems \citep{BolcskeiGrohsKutyniokPetersen2019}.
\item We illustrate the upper bound of the estimation risk, and we compare our estimator with a kernel estimator and a projection estimator, in numerical experiments (Section~\ref{sec:numerics}).
\end{enumerate}

\subsection{Literature review}
\label{sec:literature}
There is a large literature on the estimation of the coefficients of a stochastic process. Early work treats one-dimensional processes observed along a single path. In \cite{Dohnal1987}, a parameter of the diffusion coefficient is estimated from densely sampled observations, and a maximum-contrast approach is introduced for the drift in \cite{GenonCatalot1990}. A kernel estimator is proposed in \cite{FlorensZmirou1993}, and the estimation of the diffusion coefficient under $L_p$ loss is studied in \cite{Hoffmann1999Lp}. In the multidimensional case, a parametric diffusion coefficient is estimated in \cite{GenonCatalotJacod1993} from high-frequency observations of one path over a finite horizon, and a Nadaraya--Watson kernel estimator of a state-dependent diffusion coefficient is introduced in \cite{BandiMoloche2018}. A related literature in financial econometrics estimates the integrated covariance $\int_0^t\sigma(X_s)\sigma(X_s)^\top\dd s$ along one path. It includes estimators of the realized volatility \cite{AndersenEtAl2003,BarndorffNielsenShephard2004}, estimators of the covariation of processes observed at nonsynchronous times \cite{HayashiYoshida2005}, and methods that are robust to market microstructure noise \cite{ZhangMyklandAitSahalia2005,AitSahaliaFanXiu2010,ChristensenKinnebrockPodolskij2010}.

The framework of $N$ independent paths observed over a finite horizon, without ergodicity, is studied for the nonparametric estimation of the drift of a one-dimensional stochastic process in \cite{ComteGenonCatalot2020}, where the paths are observed continuously. In \cite{denis2024}, $N$ independent paths are observed over a finite horizon on a common discrete grid, and nonparametric estimators of the drift functions and of the diffusion coefficient are constructed as part of a plug-in classification procedure. In \cite{EllaMintsa2024}, ridge estimators of the diffusion coefficient are built by minimizing a least-squares contrast. The subsequent work \cite{EllaMintsa2025Minimax} establishes matching minimax lower bounds on compact intervals for both the single-path and repeated-path settings, and also studies estimation on growing intervals and on the real line.

Minimax rates for the diffusion coefficient are obtained in \cite{HoffmannRay2025}, for a reflected stochastic process in a bounded domain whose diffusion coefficient is $2fI_d$ and whose drift is $\nabla f$, for a scalar function $f$, observed at high frequency along one path. Over Hölder balls of smoothness $s$, the rate $n^{-2s/(2s+d)}$ in squared $L_2$ norm, for $n$ observations, is proved there to be a minimax lower bound, and it is attained by penalized least-squares estimators and by posterior means. For low-frequency observations of the same model, consistent inference on $f$ is studied in \cite{Nickl2024}.

Neural network estimators have also been considered for inference for stochastic processes. In \cite{RenEtAl2024}, both the drift and a spatially inhomogeneous diffusion coefficient are estimated from a single multidimensional ergodic path, and the convergence rate obtained for the diffusion coefficient over Hölder classes of smoothness $s$ is $n^{-2s/(2s+d)}$, for $n$ observations, up to logarithmic factors and a term of the order of the time step. Deep neural networks estimate the drift of a multidimensional stochastic process observed along one long path in \cite{OgaKoike2024}, and the drift from discretely observed independent copies of a multidimensional stochastic process in \cite{ZhaoLiuHoffmann2026}. More recently, in \cite{GloterYoshida2026}, the diffusion coefficient of a multidimensional process is estimated from a single path observed at high frequency over a long time horizon, under a mixing condition. A Gaussian quasi-likelihood contrast is minimized over a general class of functions, and the minimizer is projected onto a Hölder class. For sparse neural networks with the ReLU activation $u\mapsto\max\{0,u\}$, the resulting bound is the rate of \cite{SchmidtHieber2020}, up to logarithmic factors and a term of the order of the squared time step. The case of independent paths over a finite horizon is only outlined there, in a remark, without a lower bound, and the neural network estimator carries no positivity constraint, whereas ours is positive definite by construction.

In regression with independent observations, sparse neural networks with the ReLU activation attain the minimax rates up to logarithmic factors under a composition assumption on the regression function \cite{SchmidtHieber2020}. Sparse neural networks with general activation functions, $\tanh$ and the sigmoid included, attain the rate $n^{-2s/(2s+d)}$ over Hölder balls of smoothness $s$, for $n$ observations, up to a power of $\log n$ \cite{OhnandKim}. Neural networks of fixed depth with the sigmoid activation approximate functions of Hölder smoothness in \cite{Langer2021}, and fully connected neural networks with the ReLU activation attain rates that avoid the curse of dimensionality under structural assumptions in \cite{KohlerLanger2021}. In \cite{NakadaImaizumi2020}, the rate does not deteriorate with $d$ when the covariates have a support of low Minkowski dimension. On classes of functions whose coefficients in a wavelet basis are sparse, deep neural networks with the ReLU activation attain the minimax rate up to logarithmic factors, while linear estimators do not attain it \cite{HayakawaSuzuki2020}. That paper treats Gaussian regression with independent design points and weak $\ell_p$ balls of coefficients in an orthonormal wavelet basis, mostly in dimension one. Linear estimators do not attain the minimax rates over Besov and Triebel classes with $p<2$ \cite{DonohoJohnstone1998}, and deep neural networks outperform them over Besov spaces \cite{Suzuki2019}.

\subsection{Organization of the paper}
\label{sec:organization}

This paper is organized as follows. Section~\ref{sec:setting} introduces the model, the class of diffusion coefficients under consideration, and the estimator. Section~\ref{sec:results} states the main result, namely the minimax rate of convergence over the class and the fact that our estimator attains it. Sections~\ref{sec:upper} and~\ref{sec:lower} describe the proofs of the upper and lower bounds of the minimax risk, respectively. Section~\ref{sec:numerics} presents numerical experiments. The technical proofs are deferred to the appendices.

\section{Setting and notation}
\label{sec:setting}

We denote by $\mathbb S^d$ (respectively $\mathbb S^d_{++}$) the set of symmetric (respectively symmetric positive definite) $d \times d$ matrices. For $A, B \in \mathbb S^d$, we write $A \preceq B$ if $B - A$ is positive semidefinite (Loewner order). We denote by $\lVert\cdot\rVert_F$ the Frobenius norm, and we set $p_d := d(d+1)/2$. For $l \in \mathbb N_0^d$, we set $|l|_1 := \sum_r l_r$ and $|l|_\infty := \max_r l_r$. For two quantities $u, v > 0$, we write $u \asymp v$ if there exist constants $0 < c \le C$, independent of $N$, $M$, $\Delta$, $R$ and $S$, such that $cu \le v \le Cu$. Throughout, $Q$ is a product of $d$ compact intervals with nonempty interior, and a function defined on $Q$ is extended by zero outside $Q$. For a matrix-valued function $g$ on a set $U$, we set $\lVert g \rVert_{\infty,U} := \sup_{x \in U} \lVert g(x) \rVert_F$, and we use the same notation, with the Euclidean norm, for a vector-valued function. For an integer $k \ge 0$, we set $\lVert g \rVert_{C^k(U)} := \max_{|\gamma|_1 \le k} \lVert \partial^\gamma g \rVert_{\infty,U}$, and we write $\lVert g \rVert_{C^k}$ when $U = \mathbb R^d$. Finally, $\lVert g \rVert^2_{L_2(Q)} := \int_Q \lVert g(x) \rVert_F^2 \,\mathrm dx$.

\subsection{Observation model}
\label{sec:model}

In the following, the drift $b$ and the initial law $\nu$ are fixed, and $b$ is of class $C^2$ and bounded together with its derivatives of order $1$ and $2$. Let $0 < \lambda < \Lambda$ and $L_0 > 0$. We consider the diffusion coefficients $a \in C^2(\mathbb R^d; \mathbb S^d)$ such that
\begin{equation}
\label{eq:ellipticity}
\left\{ \begin{aligned}
&\lambda I_d \preceq a(x) \preceq \Lambda I_d \quad \text{for all } x \in \mathbb R^d, \\
&\lVert a \rVert_{C^2} \le L_0 .
\end{aligned} \right.
\end{equation}
For such an $a$, equation~\eqref{eq:sde} with $\sigma = a^{1/2}$, the unique square root of $a$ with values in $\mathbb S^d_{++}$, admits a unique strong solution $X$. Let $X^{(1)}, \dots, X^{(N)}$ be $N$ independent copies of $X$. The data are
\begin{equation*}
\mathcal D_N := \bigl\{ X^{(i)}_{t_n} : 1 \le i \le N,\ 0 \le n \le M \bigr\} .
\end{equation*}
We denote by $\mathbf P_a$ the law of $\mathcal D_N$, and by $\mathbb E_a$ the associated expectation. This law depends on $\sigma$ only through $\sigma\sigma^\top$ \citep{StroockVaradhan1979}.

\begin{assumption}
\label{ass:initial}
The law $\nu$ of $X_0$ has a density $f_\nu$, and there exists a constant $C_\nu > 0$ such that $f_\nu \le C_\nu$ on $\mathbb R^d$.
\end{assumption}

We fix $r_\nu > 0$ such that $\nu\bigl(B(0; r_\nu)\bigr) \ge \frac12$, where $B(0; r_\nu)$ is the closed ball with centre $0$ and radius $r_\nu$.

Following \cite{EllaMintsa2024}, we call design measure the measure $\mathbb P_{a,M}$ defined, for every Borel set $E \subset Q$, by
\begin{equation*}
\mathbb P_{a,M}(E) := \frac1M \sum_{n=0}^{M-1} \mathbb P(X_{t_n} \in E) ,
\end{equation*}
and we set, for a measurable $g : Q \to \mathbb S^d$,
\begin{equation*}
\lVert g \rVert^2_{L_2(\mathbb P_{a,M})} := \int_Q \lVert g(x) \rVert_F^2 \, \mathbb P_{a,M}(\mathrm dx) .
\end{equation*}
Under Assumption~\ref{ass:initial} and for $M \ge 2$, there exist constants $0 < c_{\mathbb P} \le C_{\mathbb P}$, independent of $a$ and $M$, such that
\begin{equation*}
c_{\mathbb P}|E| \le \mathbb P_{a,M}(E) \le C_{\mathbb P}|E| ,
\end{equation*}
where $|E|$ denotes the Lebesgue measure of $E$ (Lemma~\ref{lem:design}).
The norms $\lVert\cdot\rVert_{L_2(Q)}$ and $\lVert\cdot\rVert_{L_2(\mathbb P_{a,M})}$ are therefore equivalent, uniformly in $a$. When the coefficient $a$ is fixed, we simply write $\mathbb P_M$.

The classical approach to estimating the diffusion coefficient relies on the quadratic variation of $X$ \citep{ComteGenonCatalotRozenholc2007,EllaMintsa2024}. We set
\begin{equation*}
Y^{(i)}_n := \frac{\bigl(X^{(i)}_{t_{n+1}} - X^{(i)}_{t_n}\bigr)\bigl(X^{(i)}_{t_{n+1}} - X^{(i)}_{t_n}\bigr)^\top}{\Delta} , \qquad 1 \le i \le N,\ 0 \le n \le M-1 .
\end{equation*}

An estimator is a measurable map $\widetilde a$ that sends the data $\mathcal D_N$ to a function from $Q$ to $\mathbb S^d$. We measure its quality by its mean squared error along a copy $X'$ of $X$ independent of $\mathcal D_N$, called the estimation risk,
\begin{equation*}
\mathcal R(\widetilde a, a_0) := \mathbb E_a\biggl[ \frac1M \sum_{n=0}^{M-1} \bigl\lVert \widetilde a(X'_{t_n}) - a_0(X'_{t_n}) \bigr\rVert_F^2 \biggr] = \mathbb E_a\Bigl[ \lVert \widetilde a - a_0 \rVert^2_{L_2(\mathbb P_M)} \Bigr] .
\end{equation*}
The estimation procedure then consists in minimizing, over a class $\mathcal M$ of functions, the empirical loss
\begin{equation*}
\mathcal Q_{\mathcal D_N}(g) := \frac1{NM} \sum_{i=1}^N \sum_{n=0}^{M-1} \bigl\lVert g(X^{(i)}_{t_n}) - Y^{(i)}_n \bigr\rVert_F^2 .
\end{equation*}
For a class $\Sigma$ of functions satisfying \eqref{eq:ellipticity}, the minimax risk is
\begin{equation}
\label{eq:minimax-risk}
\mathfrak R(\Sigma) := \inf_{\widetilde a} \sup_{a \in \Sigma} \mathcal R(\widetilde a, a \mathbf 1_Q) ,
\end{equation}
where the infimum is taken over all estimators, and the risk of $a$ is computed under $\mathbf P_a$.

\subsection{Class of diffusion coefficients}
\label{sec:class}

The class is defined through the coefficients of $a_0$ in a basis of spline prewavelets. Let $m \ge 2$ and $p := m+1$. For $j \ge 0$, let $V_j$ be the space of splines of degree $p$ on $[0,1]$ with knots at $2^{-j}\mathbb Z \cap (0,1)$. We set $W_0 := V_0$ and, for $j \ge 1$, we let $W_j$ be the orthogonal complement of $V_{j-1}$ in $V_j$, for the scalar product of $L_2(0,1)$.

We use the bases $\{\varphi_{j,i}\}_{i \in \mathcal I_j}$ of $W_j$ made of the semi-orthogonal spline wavelets of \cite{ChuiWang1992}, adapted to the end points of $[0,1]$ in \cite{ChuiQuak1992} and \cite{Jia2006}, and normalized by $\lVert \varphi_{j,i} \rVert_{\infty,[0,1]} = 1$. With $T_Q$ the affine map from $Q$ onto $[0,1]^d$, we construct the system $\{\psi_{l,i}\}$, indexed by $l \in \mathbb N_0^d$ and $i \in \mathcal I_{l_1} \times \dots \times \mathcal I_{l_d}$, defined by
\begin{equation*}
\psi_{l,i}(x) := 2^{|l|_1/2} \prod_{r=1}^d \varphi_{l_r,i_r}\bigl((T_Q x)_r\bigr) .
\end{equation*}
This system is a Riesz basis of $L_2(Q)$ \cite{Jia2006} (Lemma~\ref{lem:prewavelets}).
Thus, every $g \in L_2(Q; \mathbb S^d)$ admits a unique decomposition $g = \sum_{l,i} w_{l,i}\psi_{l,i}$, with $w_{l,i} \in \mathbb S^d$ and $\sum_{l,i} \lVert w_{l,i} \rVert_F^2 \asymp \lVert g \rVert^2_{L_2(Q)}$. We write $|w|_{(1)} \ge |w|_{(2)} \ge \cdots$ for the norms $|w_{l,i}| := \lVert w_{l,i} \rVert_F$, arranged in nonincreasing order.

\begin{definition}
\label{def:class}
Let $R > 0$. The class $\Sigma^m(R, L_0)$ is the set of functions $a \in C^2(\mathbb R^d; \mathbb S^d)$ such that the following hold.
\begin{enumerate}[(a)]
\item The function $a$ satisfies \eqref{eq:ellipticity}.
\item The coefficients $w_{l,i}$ of $a_0 = a \mathbf 1_Q$ in the basis $\{\psi_{l,i}\}$ satisfy $|w_{l,i}| \le L_0 2^{-|l|_1/2 - m|l|_\infty}$ for all $(l,i)$.
\item The same coefficients satisfy $\sum_{k > S} |w|_{(k)}^2 \le R^2 S^{-2m}$ for every integer $S \ge 1$.
\end{enumerate}
\end{definition}

We set $\mu := (\lambda+\Lambda)/2$ and $a_\star := \mu I_d$. The class $\Sigma^m(R, L_0)$ contains the constant coefficient $a_\star$ provided that $L_0 \ge L^\ast$ and $R \ge R^\ast$, for numbers $L^\ast$ and $R^\ast$ that depend only on $d$, $m$, $\lambda$, $\Lambda$ and $Q$ (Lemma~\ref{lem:nonempty}).

\subsection{The estimator}
\label{sec:estimator}

A neural network produces a vector of size $p_d$, and the following operator transforms this vector into a positive definite matrix.

\begin{definition}
\label{def:decoder}
Let $c_{\mathrm{stab}} \in (0, \lambda)$. For every $h = (\alpha_1, \dots, \alpha_d, \xi_2, \dots, \xi_d) \in \mathbb R^{p_d}$, with $\alpha_r \in \mathbb R$ and $\xi_r \in \mathbb R^{r-1}$, we set $\boldsymbol v_r(h) := c_{\mathrm{stab}} + \softplus(\alpha_r)$, where $\softplus(u) := \log(1 + e^u)$. We set $\boldsymbol A_1(h) := (\boldsymbol v_1(h))$ and, for every $r = 2, \dots, d$,
\begin{equation}
\label{eq:decoder-recursion}
\boldsymbol A_r(h) :=
\begin{pmatrix}
\boldsymbol A_{r-1}(h) & \xi_r \\
\xi_r^\top & \boldsymbol v_r(h) + \xi_r^\top \boldsymbol A_{r-1}(h)^{-1} \xi_r
\end{pmatrix} .
\end{equation}
We then define the operator $\mathcal A : \mathbb R^{p_d} \to \mathbb S^d_{++}$ by $\mathcal A(h) := \boldsymbol A_d(h)$.
\end{definition}

By induction on $r$, the matrix $\boldsymbol A_r(h)$ is positive definite, since the Schur complement of $\boldsymbol A_{r-1}(h)$ in $\boldsymbol A_r(h)$ is $\boldsymbol v_r(h) > c_{\mathrm{stab}} > 0$. The operator $\mathcal A$ is of class $C^\infty$, and it is a bijection from $\mathbb R^{p_d}$ onto the set of symmetric matrices whose successive Schur complements exceed $c_{\mathrm{stab}}$. Since $c_{\mathrm{stab}} < \lambda$, this set contains the values of every function that satisfies \eqref{eq:ellipticity}.

To produce the vector $h$, we use a neural network with $\mathsf D$ hidden layers of width $S$ and activation $\tanh$, applied coordinatewise. Its output is the vector
\begin{equation*}
H_\theta(x) = W^{(\mathsf D+1)} z_{\mathsf D}(x) + v^{(\mathsf D+1)} ,
\end{equation*}
with $z_0(x) = x$ and $z_j(x) = \tanh\bigl(W^{(j)} z_{j-1}(x) + v^{(j)}\bigr)$, where the parameter $\theta$ denotes the collection of the weights and vectors $(W^{(j)}, v^{(j)})$. We denote by $\lVert\theta\rVert_0$ the number of nonzero parameters, and by $\lVert\theta\rVert_\infty$ the largest of their moduli.

\begin{definition}
\label{def:networks}
Let $\kappa_F > 0$ and $B_H > 0$. For every integer $S \ge 1$, we set $F_S := S^{\kappa_F}$. The class of neural networks $\mathcal F_S$ is the set of functions $H_\theta$ with $\mathsf D$ hidden layers of width $S$ such that $\lVert\theta\rVert_0 \le S$, $\lVert\theta\rVert_\infty \le F_S$ and $\lVert H_\theta \rVert_{\infty,Q} \le B_H$.
\end{definition}

We now define the class of estimators of our diffusion coefficient.

\begin{definition}
\label{def:decoded-class}
For an integer $S \ge 1$ and $L > 0$, the class of estimators is
\begin{equation*}
\mathcal M_{S,L} := \Bigl\{ (\mathcal A \circ H) \mathbf 1_Q : H \in \mathcal F_S,\ \lVert \mathcal A \circ H \rVert_{C^{m-1}(Q)} \le L \Bigr\} .
\end{equation*}
\end{definition}

Finally, we define the optimization gap, that is, the gap between the empirical loss of an estimator in $\mathcal M_{S,L}$ and the smallest empirical loss that one can hope to obtain over the class.

\begin{definition}
\label{def:estimator}
Let $\widetilde a$ be an estimator with values in $\mathcal M_{S,L}$. Its optimization gap is
\begin{equation*}
\mathsf G(\widetilde a) := \mathcal Q_{\mathcal D_N}(\widetilde a) - \inf_{g \in \mathcal M_{S,L}} \mathcal Q_{\mathcal D_N}(g) \ge 0 ,
\end{equation*}
and its expected optimization gap is $\Psi^{\mathcal M_{S,L}}(\widetilde a) := \mathbb E_a[\mathsf G(\widetilde a)]$. A least-squares estimator over $\mathcal M_{S,L}$ is an estimator $\widehat a$ with values in $\mathcal M_{S,L}$ such that $\mathsf G(\widehat a) = 0$.
\end{definition}

\section{Main result}
\label{sec:results}

This section is devoted to our main result. Let $T > 0$ be the time horizon and $\Delta$ the time step at which we discretize our data.

\begin{definition}
\label{def:scheme}
The observation scheme is said to be admissible if there exist $\delta > 0$ and $0 < c_\Delta \le C_\Delta$ such that $c_\Delta N^{-\delta} \le \Delta \le C_\Delta N^{-\delta}$ for every $N \ge 1$, and
\begin{equation}
\label{eq:window}
\frac{m}{m+1} \le \delta < \frac{4m^2}{2m(d-1)+d-2} .
\end{equation}
\end{definition}

Under an admissible scheme, the number $NM$ of labels is of the order of $N^{1+\delta}$. The left bound requires a time step small enough for the bias of the labels, of order $\Delta$ \citep{ComteGenonCatalotRozenholc2007}, to remain below the desired statistical accuracy. The right bound requires, conversely, that the time step not be too small. Reducing the time step adds points on the same $N$ paths, without exploring new regions of $Q$. For $d \ge 3$, Theorem~\ref{thm:floor} shows that a restriction of this kind cannot be removed, although we do not claim that the threshold $\delta^\ast$ is sharp.

The window is nonempty if and only if $m \ge (d-1)/2$ (Lemma~\ref{lem:window}). We write
\begin{equation*}
\delta^\ast := \frac{4m^2}{2m(d-1)+d-2} ,
\end{equation*}
and the sparsity level of the neural network is
\begin{equation}
\label{eq:sparsity-level}
S_{NM} := \biggl\lceil \Bigl( \frac{NMR^2}{\log(NM)} \Bigr)^{\frac{1}{2m+1}} \biggr\rceil .
\end{equation}

We now present the main result of this paper.

\begin{theorem}
\label{thm:minimax}
Suppose that Assumption~\ref{ass:initial} holds. Let $d \ge 2$ and $m \ge 2$, let $L_0 \ge L^\ast$ and $R \ge R^\ast$, let $\mathsf D \ge \lceil \log_2(m+1) \rceil + \lceil \log_2 d \rceil + 4$ be an integer, and let the observation scheme be admissible. Then there exist constants $\kappa_F > 0$, $B_H > 0$ and $L \ge \mu\sqrt d$, and an integer $N_0$, such that, for every $N \ge N_0$,
\begin{equation*}
\mathfrak R\bigl(\Sigma^m(R, L_0)\bigr) \asymp R^{\frac{2}{2m+1}} \Bigl( \frac{\log(NM)}{NM} \Bigr)^{\frac{2m}{2m+1}} .
\end{equation*}
Moreover, a least-squares estimator $\widehat a$ over $\mathcal M_{S_{NM},L}$, with $\mathsf D$ hidden layers and the constants $\kappa_F$, $B_H$ and $L$, exists, and every such estimator attains this rate, that is,
\begin{equation*}
\sup_{a \in \Sigma^m(R, L_0)} \mathcal R\bigl(\widehat a, a \mathbf 1_Q\bigr) \asymp \mathfrak R\bigl(\Sigma^m(R, L_0)\bigr) .
\end{equation*}
\end{theorem}

The constants of the two relations $\asymp$ depend only on $d$, $m$, $T$, $Q$, $b$, $C_\nu$, $r_\nu$, $\lambda$, $\Lambda$, $L_0$, $c_{\mathrm{stab}}$ and $\mathsf D$, and $N_0$ depends in addition on $\delta$, $c_\Delta$, $C_\Delta$ and $R$. We prove Theorem~\ref{thm:minimax} in Appendix~\ref{sec:proof-minimax}. Its two statements remain true when the estimation risk is replaced by $\mathbb E_a\bigl[\lVert \widetilde a - a \rVert^2_{L_2(Q)}\bigr]$ (Corollary~\ref{cor:l2}).

Outside the admissible schemes, the minimax risk can be bounded by quantities similar to the rate of the theorem.

\begin{proposition}
\label{prop:one-sided}
Suppose that Assumption~\ref{ass:initial} holds, and let $d \ge 2$, $m \ge 2$, $L_0$, $R$ and $\mathsf D$ be as in Theorem~\ref{thm:minimax}. Suppose moreover that $c_\Delta N^{-\delta} \le \Delta \le C_\Delta N^{-\delta}$ for every $N \ge 1$, with $\delta > 0$ and $0 < c_\Delta \le C_\Delta$. Then there exist constants $\kappa_F > 0$, $B_H > 0$, $L \ge \mu\sqrt d$, $c_{\mathrm{low}} > 0$ and $C_{\mathrm{up}}$, and an integer $N_0$, which may be taken equal to that of Theorem~\ref{thm:minimax}, such that the following hold for every $N \ge N_0$.
\begin{enumerate}[(i)]
\item If $\delta > \frac{2}{d+2m-2}$, then
\begin{equation*}
\mathfrak R\bigl(\Sigma^m(R, L_0)\bigr) \ge c_{\mathrm{low}} R^{\frac{2}{2m+1}} \Bigl( \frac{\log(NM)}{NM} \Bigr)^{\frac{2m}{2m+1}} .
\end{equation*}
\item If $\delta < \delta^\ast$, then a least-squares estimator $\widehat a$ over $\mathcal M_{S_{NM},L}$, with $\mathsf D$ hidden layers and the constants $\kappa_F$, $B_H$ and $L$, exists, and every such estimator satisfies
\begin{equation*}
\sup_{a \in \Sigma^m(R, L_0)} \mathcal R\bigl(\widehat a, a \mathbf 1_Q\bigr) \le C_{\mathrm{up}} \biggl( R^{\frac{2}{2m+1}} \Bigl( \frac{\log(NM)}{NM} \Bigr)^{\frac{2m}{2m+1}} + \Delta^2 \biggr) .
\end{equation*}
\end{enumerate}
\end{proposition}

In dimension $d \ge 3$, the number $N$ of paths limits the accuracy of every estimator, whatever the value of $M$.

\begin{theorem}
\label{thm:floor}
Suppose that Assumption~\ref{ass:initial} holds. Let $d \ge 3$ and $m \ge 2$, and let $L_0 \ge L^\ast$ and $R \ge R^\ast$. Then there exist a constant $c_{\mathrm{floor}} > 0$ and an integer $N_{\mathrm{floor}}$ such that, for every $N \ge N_{\mathrm{floor}}$ and every $M \ge 2$,
\begin{equation}
\label{eq:floor}
\mathfrak R\bigl(\Sigma^m(R, L_0)\bigr) \ge c_{\mathrm{floor}} R^{\frac{2}{2m+1}} N^{-\frac{2m(d+2m)}{(2m+1)(d-2)}} .
\end{equation}
\end{theorem}

This bound coincides with the rate of Theorem~\ref{thm:minimax}, up to a logarithm, when
\begin{equation*}
\delta = \frac{2m+2}{d-2} > \frac{4m^2}{2m(d-1)+d-2} ,
\end{equation*}
provided that $d \ge 3$ and $m \ge 2$. The two theorems are therefore consistent. The minimax rate remains open for $\delta \ge \delta^\ast$, and for $\delta < m/(m+1)$, where the two bounds of Proposition~\ref{prop:one-sided} differ by $\Delta^2$.

\section{Proof of the upper bound: overview}
\label{sec:upper}

In Sections~\ref{sec:upper} and~\ref{sec:lower}, $c$ and $C$ denote positive constants that depend only on $d$, $m$, $T$, $Q$, $b$, $C_\nu$, $r_\nu$, $\lambda$, $\Lambda$, $L_0$, $c_{\mathrm{stab}}$ and $\mathsf D$, and whose value may change from one occurrence to another. This section is devoted to an overview of the proof of the upper bound of Theorem~\ref{thm:minimax}. This proof relies on four steps. First, we approximate the diffusion coefficient $a_0$ by an element of $\mathcal M_{S,L}$. Second, we bound the empirical estimation risk on the training set, and then we transfer this bound to the estimation risk along an independent path. Finally, we choose the sparsity level $S$ of the neural network that minimizes the estimation risk. The complete proofs are given in Appendix~\ref{app:upper}.

Let $\mathcal G_n$ be the sigma-field generated by the variables $X^{(i)}_s$, $s \le t_n$, $1 \le i \le N$. We write
\begin{equation}
  \label{eq:decomposition}
Y^{(i)}_n = a_0(X^{(i)}_{t_n}) + \beta^{(i)}_n + \eta^{(i)}_n ,
\qquad
\eta^{(i)}_n := Y^{(i)}_n - \mathbb E\bigl[ Y^{(i)}_n \mid \mathcal G_n \bigr] .
\end{equation}
The bias $\beta^{(i)}_n$ is $\mathcal G_n$-measurable, and an Itô--Taylor expansion of the second moment of $Y_n^{(i)}$ gives $\lVert \beta^{(i)}_n \rVert_F \le C\Delta$ on $\{X^{(i)}_{t_n} \in Q\}$. The noise $\eta^{(i)}_n$ is $\mathcal G_{n+1}$-measurable and centred given $\mathcal G_n$. Since the paths are independent Markov processes, $\eta^{(1)}_n, \dots, \eta^{(N)}_n$ are independent given $\mathcal G_n$, and since $\lVert Y^{(i)}_n \rVert_F = |X^{(i)}_{t_{n+1}} - X^{(i)}_{t_n}|^2/\Delta$ and the increments have Gaussian tails, $\mathbb E[\exp(c \lVert \eta^{(i)}_n \rVert_F) \mid \mathcal G_n] \le C$ (Lemma~\ref{lem:decomposition}).

We denote by $\widehat{\mathbb P}_{N,M}$ the empirical measure of the $NM$ observation points $X^{(i)}_{t_n}$, $n < M$, so that, for every function $g$,
\begin{equation*}
  \lVert g \rVert^2_{L_2(\widehat{\mathbb P}_{N,M})} = \frac{1}{NM} \sum_{i,n} \lVert g(X^{(i)}_{t_n}) \rVert_F^2, \quad \mathbb E[\lVert g \rVert^2_{L_2(\widehat{\mathbb P}_{N,M})}] = \lVert g \rVert^2_{L_2(\mathbb P_M)}.
\end{equation*}
The empirical estimation risk on the training set of an estimator $\widetilde a$ is
\begin{equation*}
\widehat{\mathcal R}_{\mathcal D_N}(\widetilde a, a_0) := \mathbb E_a[\lVert \widetilde a - a_0 \rVert^2_{L_2(\widehat{\mathbb P}_{N,M})}] .
\end{equation*}

\subsection{Approximation of diffusion coefficients by elements of $\mathcal M_{S,L}$}

We fix $\mathsf D$ as in Theorem~\ref{thm:minimax}.

\begin{theorem}
\label{thm:approximation}
Let $L_0 \ge L^\ast$ and $R \ge R^\ast$. Then there exist constants $\kappa_F > 0$, $B_H > 0$, $L \ge \mu\sqrt d$ and $C_{\mathrm{app}}$, and an integer $S_1$ that depends in addition on $R$, such that, for $F_S = S^{\kappa_F}$, for every $a \in \Sigma^m(R, L_0)$ and for every $S \ge S_1$, the class $\mathcal M_{S,L}$ contains an element $a^\circ$ with
\begin{equation*}
\lVert a^\circ - a \rVert_{L_2(Q)} \le C_{\mathrm{app}} R S^{-m} .
\end{equation*}
\end{theorem}

We prove Theorem~\ref{thm:approximation} in Appendix~\ref{app:approximation}. The first part of the proof is devoted to bounding the $S$ largest terms of the expansion of $a_0$ in the prewavelet basis. Each of these $S$ terms is replaced by a neural network, with $\tanh$ activation. The weights of these networks are polynomial in $S$. We then sum these networks, and denote the sum by $\Gamma$.

The network $\Gamma$ approximates $a$, but it is not of the form required by the class $\mathcal M_{S,L}$, which contains only functions $\mathcal A \circ H$. We therefore compose $\Gamma$ with a network $\mathcal N$ that approximates $\mathcal A^{-1}$, and we set $H := \mathcal N \circ \Gamma$ and $a^\circ := \mathcal A \circ H$. The function $a^\circ$ is then close to $\mathcal A \circ \mathcal A^{-1} \circ a = a$.

The depth of $H$ explains the condition on $\mathsf D$ in Theorem~\ref{thm:minimax}. Each of the $S$ networks has $\lceil \log_2(m+1) \rceil + \lceil \log_2 d \rceil + 1$ hidden layers, and $\mathcal N$ adds three, which gives $\lceil \log_2(m+1) \rceil + \lceil \log_2 d \rceil + 4$.

\subsection{Upper bound of $\widehat{\mathcal R}_{\mathcal D_N}$}
For $2 \le S \le NM$, every estimator $\widetilde a$ with values in $\mathcal M_{S,L}$ satisfies (Theorem~\ref{thm:oracle-emp})
\begin{equation}
\label{eq:oracle-emp}
\widehat{\mathcal R}_{\mathcal D_N}(\widetilde a, a_0) \le 2 \inf_{a \in \mathcal M_{S,L}} \mathcal R(a, a_0) + 2 \Psi^{\mathcal M_{S,L}}(\widetilde a) + C \Bigl( \frac{S \log(NM)}{NM} + \Delta^2 \Bigr) .
\end{equation}
To prove \eqref{eq:oracle-emp}, let $a \in \mathcal M_{S,L}$. By the definition of the optimization gap, $\mathcal Q_{\mathcal D_N}(\widetilde a) \le \mathcal Q_{\mathcal D_N}(a) + \mathsf G(\widetilde a)$. Substituting \eqref{eq:decomposition} gives
\begin{equation}
\label{eq:basic}
\lVert \widetilde a - a_0 \rVert^2_{L_2(\widehat{\mathbb P}_{N,M})} \le \lVert a - a_0 \rVert^2_{L_2(\widehat{\mathbb P}_{N,M})} + \mathsf G(\widetilde a) + 2 \langle \widetilde a - a, \beta \rangle_{NM} + 2 \langle \widetilde a - a, \eta \rangle_{NM} ,
\end{equation}
with $\langle g, \eta \rangle_{NM} := \frac{1}{NM} \sum_{i,n} \langle g(X^{(i)}_{t_n}), \eta^{(i)}_n \rangle_F$, and $\langle g, \beta \rangle_{NM}$ defined in the same way. The Cauchy--Schwarz and Young inequalities and the bound $\lVert \beta^{(i)}_n \rVert_F \le C\Delta$ give $2 \langle \widetilde a - a, \beta \rangle_{NM} \le u \lVert \widetilde a - a \rVert^2_{L_2(\widehat{\mathbb P}_{N,M})} + C\Delta^2/u$ for every $u > 0$.

For the noise term, we fix a function $g$ and set $U_n := \frac{1}{NM} \sum_i \langle g(X^{(i)}_{t_n}), \eta^{(i)}_n \rangle_F$. The sequence $(U_n)$ is a martingale difference sequence for $(\mathcal G_n)$, with sum $\langle g, \eta \rangle_{NM}$, and each $U_n$ is a sum of $N$ terms that are independent given $\mathcal G_n$. A Bernstein inequality for martingales \citep{Freedman1975}, in the form of Lemmas~\ref{lem:bernstein} and~\ref{lem:interlacing}, then gives, for all $\mathsf x > 0$ and $\mathsf v > 0$,
\begin{equation*}
\mathbb P\bigl( \langle g, \eta \rangle_{NM} \ge \mathsf x ,\ \mathsf V \le \mathsf v \bigr) \le \exp\Bigl( - \frac{\mathsf x^2}{2(\mathsf v + \mathsf b \mathsf x)} \Bigr) ,
\qquad
\mathsf V \le \frac{C \lVert g \rVert^2_{L_2(\widehat{\mathbb P}_{N,M})}}{NM} ,
\quad
\mathsf b := \frac{\lVert g \rVert_{\infty,Q}}{c_\eta NM} ,
\end{equation*}
where $\mathsf V$ is the sum of the conditional variances of the variables $U_n$ and $c_\eta$ is the constant of Lemma~\ref{lem:decomposition}. Since $\widetilde a - a$ depends on the data, we apply this inequality to the elements of an $\varepsilon$-net $\mathcal H_\varepsilon$ of the differences of two elements of $\mathcal M_{S,L}$, for the norm $\lVert\cdot\rVert_{\infty,Q}$ and with $\varepsilon := S/(NM)$. The number of nonzero parameters of the networks gives $\log|\mathcal H_\varepsilon| \le CS\log(NM)$ (Lemma~\ref{lem:covering}). Since $\mathsf V$ depends on $\lVert g \rVert_{L_2(\widehat{\mathbb P}_{N,M})}$, we apply the inequality on each event $\{2^{k-1}\varepsilon < \lVert g \rVert_{L_2(\widehat{\mathbb P}_{N,M})} \le 2^k\varepsilon\}$. A union bound over $g$ and $k$ gives an event of probability at least $1 - (NM)^{-1}$ on which, for every $g \in \mathcal H_\varepsilon$,
\begin{equation*}
\langle g, \eta \rangle_{NM} \le C \sqrt{\frac{S\log(NM)}{NM}} \, \lVert g \rVert_{L_2(\widehat{\mathbb P}_{N,M})} + C \frac{S\log(NM)}{NM} .
\end{equation*}
By Young's inequality, $2\langle \widetilde a - a, \eta \rangle_{NM} \le u \lVert \widetilde a - a \rVert^2_{L_2(\widehat{\mathbb P}_{N,M})} + C S\log(NM)/(uNM)$ on this event. Substituting these two bounds on the bias term and on the noise term into \eqref{eq:basic} and taking the expectation gives \eqref{eq:oracle-emp}.

\subsection{Upper bound of $\mathcal R$}

We compare the norms of $L_2(\widehat{\mathbb P}_{N,M})$ and of $L_2(\mathbb P_M)$ uniformly over $\mathcal M_{S,L}$. For a constant $C_{\mathsf E}$, made explicit in \eqref{eq:design-term}, we set
\begin{equation*}
  \mathsf E_N := \left\{ \begin{aligned}
  &0 && \text{if } d = 2 , \\
  &C_{\mathsf E} \bigl( S\log(NM)/N \bigr)^{(d+2m-2)/(d-2)} && \text{if } d \ge 3 .
  \end{aligned} \right.
\end{equation*}

There is a constant $c_{\mathsf E} > 0$ such that, if $S\log^2(NM) \le c_{\mathsf E} N$, which is condition \eqref{eq:budget}, there is an event of probability at least $1 - (NM)^{-1}$ on which, for every $a \in \mathcal M_{S,L}$, the function $g := a - a_0$ satisfies (Lemma~\ref{lem:ratio})
\begin{equation}
\label{eq:comparison}
\Bigl| \lVert g \rVert^2_{L_2(\widehat{\mathbb P}_{N,M})} - \lVert g \rVert^2_{L_2(\mathbb P_M)} \Bigr| \le \frac12 \lVert g \rVert^2_{L_2(\mathbb P_M)} + \mathsf E_N + C \frac{S\log(NM)}{NM} .
\end{equation}
To prove \eqref{eq:comparison}, we write
\begin{equation*}
\lVert g \rVert^2_{L_2(\widehat{\mathbb P}_{N,M})} = \frac1N \sum_{i=1}^N O_i(g) ,
\qquad
O_i(g) := \frac1M \sum_{n=0}^{M-1} \bigl\lVert g(X^{(i)}_{t_n}) \bigr\rVert_F^2 .
\end{equation*}
By the Markov property and the Gaussian upper bound on the transition density (Lemma~\ref{lem:occupation}), we have $\mathbb E[O_1(g)^q] \le q! \, \mathsf v_g \mathsf b_g^{q-1}$ for every $q \ge 1$, where $\mathsf v_g := \lVert g \rVert^2_{L_2(\mathbb P_M)}$, $\log_+ := \max\{\log, 0\}$ and, for a constant $C_{\mathrm{occ}}$,
\begin{equation*}
  \mathsf b_g := \left\{ \begin{aligned}
  &\frac{C_{\mathrm{occ}}}{T} \Bigl( \lVert g \rVert_{\infty,Q}^{2-4/d} \, \mathsf v_g^{2/d} + \Delta \lVert g \rVert_{\infty,Q}^2 \Bigr) && \text{if } d \ge 3 , \\
  &\frac{C_{\mathrm{occ}}}{T} \Bigl( \mathsf v_g \Bigl( 1 + \log_+ \frac{T \lVert g \rVert_{\infty,Q}^2}{\mathsf v_g} \Bigr) + \Delta \lVert g \rVert_{\infty,Q}^2 \Bigr) && \text{if } d = 2 .
  \end{aligned} \right.
\end{equation*}
Bernstein's inequality for the $N$ variables $O_i(g)$ then gives, with probability at least $1 - 2e^{-\mathsf t}$,
\begin{equation*}
\Bigl| \lVert g \rVert^2_{L_2(\widehat{\mathbb P}_{N,M})} - \mathsf v_g \Bigr| \le C \sqrt{\frac{\mathsf v_g (\mathsf b_g + \mathsf v_g) \mathsf t}{N}} + C \frac{(\mathsf b_g + \mathsf v_g) \mathsf t}{N} .
\end{equation*}

We apply this bound to the elements of an $(NM)^{-1}$-net of $\mathcal M_{S,L}$, with $\mathsf t$ of the order of $S\log(NM)$. The condition $S\log^2(NM) \le c_{\mathsf E} N$ ensures that the terms proportional to $\mathsf v_g$ sum to at most $\frac12 \mathsf v_g$. On the event of \eqref{eq:comparison}, the function $g = \widetilde a - a_0$ satisfies $\lVert g \rVert^2_{L_2(\mathbb P_M)} \le 2\lVert g \rVert^2_{L_2(\widehat{\mathbb P}_{N,M})} + 2\mathsf E_N + CS\log(NM)/(NM)$. Taking expectations and inserting \eqref{eq:oracle-emp} gives (Theorem~\ref{thm:population})
\begin{equation}
\label{eq:oracle}
\mathcal R(\widetilde a, a_0) \le C \Bigl( \inf_{a \in \mathcal M_{S,L}} \mathcal R(a, a_0) + \Psi^{\mathcal M_{S,L}}(\widetilde a) + \frac{S \log(NM)}{NM} + \mathsf E_N + \Delta^2 \Bigr) .
\end{equation}

\subsection{Choice of the sparsity level $S$}

By Theorem~\ref{thm:approximation}, for $S \ge S_1$, the approximation error $\inf_{a \in \mathcal M_{S,L}} \mathcal R(a, a_0)$ in \eqref{eq:oracle} is at most $C_{\mathbb P} C_{\mathrm{app}}^2 R^2S^{-2m}$. We choose $S = S_{NM}$, which is the best trade-off between this bound and the term $S\log(NM)/(NM)$ in \eqref{eq:oracle}. For a least-squares estimator, \eqref{eq:oracle} then becomes
  \begin{equation*}
  \mathcal R(\widehat a, a_0) \le C \biggl( R^{\frac{2}{2m+1}} \Bigl( \frac{\log(NM)}{NM} \Bigr)^{\frac{2m}{2m+1}} + \mathsf E_N + \Delta^2 \biggr) .
  \end{equation*}
  For $N$ large (Lemma~\ref{lem:remainders}), $\mathsf E_N$ is at most the rate of Theorem~\ref{thm:minimax} when $\delta < \delta^\ast$, which gives Proposition~\ref{prop:one-sided}(ii), and the term $\Delta^2$ is at most the rate when $\delta \ge m/(m+1)$. Under an admissible scheme, both conditions hold, which gives the upper bound of Theorem~\ref{thm:minimax}.

\section{Proof of the lower bound: overview}
\label{sec:lower}

This section is devoted to an overview of the proof of the lower bounds of Theorem~\ref{thm:minimax} and of Theorem~\ref{thm:floor}. This proof relies on four steps. First, we construct hypotheses in $\Sigma^m(R, L_0)$ that are well separated in the norm of $L_2(Q)$. Second, we bound the divergence between the laws of the data under two hypotheses. We then apply Fano's lemma, which gives Proposition~\ref{prop:one-sided}(i). Finally, when $d \ge 3$, we apply Assouad's lemma, which gives Theorem~\ref{thm:floor}. The complete proofs are given in Appendix~\ref{app:lower}.

The norms of $L_2(Q)$ and of $L_2(\mathbb P_{a,M})$ are equivalent uniformly in $a$, so that, for every estimator $\widetilde a$ and every $a \in \Sigma^m(R, L_0)$,
\begin{equation}
\label{eq:reduction}
\mathcal R(\widetilde a, a \mathbf 1_Q) \ge c_{\mathbb P} \, \mathbb E_a\Bigl[ \lVert \widetilde a - a \rVert^2_{L_2(Q)} \Bigr] ,
\end{equation}
and it is enough to bound the error in the norm of $L_2(Q)$ from below.

\subsection{Construction of the hypotheses}

We perturb the first diagonal entry of $a_\star$ by prewavelets of one level. Let $\boldsymbol k := (k, \dots, k)$, let $\mathcal J_k$ be the set of the indices $i$ such that the support of $\psi_{\boldsymbol k, i}$ lies in the interior of $Q$, and let $e_1$ be the first vector of the canonical basis of $\mathbb R^d$. The set $\mathcal J_k$ has at least $c2^{dk}$ elements. For $\mathsf c > 0$ and $J \subset \mathcal J_k$ with $s$ elements, we set
\begin{equation*}
a_J := a_\star + \mathsf c \sum_{i \in J} \psi_{\boldsymbol k, i} \, e_1 e_1^\top .
\end{equation*}
The triple $(\mathsf c, k, J)$ is said to be admissible if, for a constant $c_{\mathrm{adm}}$ small enough,
\begin{equation*}
\mathsf c \, 2^{k(d/2+m)} \le c_{\mathrm{adm}} ,
\qquad
(2s)^{2m+1} \mathsf c^2 \le R^2 ,
\qquad
s \mathsf c^2 \le 4^{-m} .
\end{equation*}
By Lemma~\ref{lem:hypotheses}, for admissible triples $(\mathsf c, k, J)$ and $(\mathsf c, k, J')$, the function $a_J$ belongs to $\Sigma^m(R, L_0)$, and
\begin{equation}
\label{eq:hypotheses}
\lVert a_J - a_{J'} \rVert^2_{L_2(Q)} \ge C_{\mathrm{hyp}}^{-1} \mathsf c^2 |J \mathbin{\triangle} J'| ,
\qquad
\lVert a_J - a_\star \rVert^2_{L_2(\mathbb R^d)} + 4^{-k} \lVert \nabla(a_J - a_\star) \rVert^2_{L_2(\mathbb R^d)} \le C_{\mathrm{hyp}} \mathsf c^2 s ,
\end{equation}
where $J \mathbin{\triangle} J'$ is the symmetric difference of $J$ and $J'$.

\subsection{Upper bound of the divergence}

Let $a$ satisfy \eqref{eq:ellipticity}, and suppose that $g := a - a_\star$ has compact support and that $\lVert g \rVert_{\infty,\mathbb R^d} \le \mu/128$. Then (Lemma~\ref{lem:kl})
\begin{equation}
\label{eq:kl}
\KL(\mathbf P_a, \mathbf P_{a_\star}) \le C NM \Bigl( \lVert g \rVert^2_{L_2(\mathbb R^d)} + \Delta \lVert \nabla g \rVert^2_{L_2(\mathbb R^d)} \Bigr) .
\end{equation}
To prove \eqref{eq:kl}, we denote by $p_a(t, x, \cdot)$ the density of $X_t$ under $a$, for the solution started at $x$, and we set $p_\star := p_{a_\star}$. Under $\mathbf P_a$, the data are $N$ independent Markov chains with initial law $\nu$ and transition density $p_a(\Delta, \cdot, \cdot)$. Conditioning on the current state $X_{t_n}$, we write $\KL(\mathbf P_a, \mathbf P_{a_\star})$ as $N$ times the sum over $n < M$ of the expected Kullback--Leibler divergence between the transition densities $p_a(\Delta, X_{t_n}, \cdot)$ and $p_\star(\Delta, X_{t_n}, \cdot)$. This divergence is at most the $\chi^2$ divergence between the same densities \citep{Tsybakov2009}. Since the law of $X_{t_n}$ under $\mathbf P_a$ has a density bounded by $C$, each expectation is at most $C$ times the integral over $x$ of this divergence, which Proposition~\ref{prop:chi-square} bounds.

\begin{proposition}
\label{prop:chi-square}
Under the same assumptions on $a$ and $g$, for every $0 < \Delta \le T$,
\begin{equation*}
\int_{\mathbb R^d} \int_{\mathbb R^d} \frac{\bigl( p_a(\Delta, x, y) - p_\star(\Delta, x, y) \bigr)^2}{p_\star(\Delta, x, y)} \dd x \dd y \le C \Bigl( \lVert g \rVert^2_{L_2(\mathbb R^d)} + \Delta \lVert \nabla g \rVert^2_{L_2(\mathbb R^d)} \Bigr) .
\end{equation*}
\end{proposition}

We prove Proposition~\ref{prop:chi-square} in Appendix~\ref{app:chi-square}, from Duhamel's formula for $p_a - p_\star$ and Gaussian bounds on the derivatives of $p_\star$.

For an admissible triple with $\Delta 4^k \le 1$, \eqref{eq:kl} and \eqref{eq:hypotheses} give $\KL(\mathbf P_{a_J}, \mathbf P_{a_\star}) \le C NM \mathsf c^2 s$.

\subsection{Lower bound of the minimax risk}

If $NM$ is large enough and $\Delta \le c_{\mathrm s} (\log(NM)/NM)^{2/(d+2m)}$ for a suitable constant $c_{\mathrm s} > 0$, then (Theorem~\ref{thm:lower})
\begin{equation}
\label{eq:lower}
\mathfrak R\bigl(\Sigma^m(R, L_0)\bigr) \ge c R^{\frac{2}{2m+1}} \Bigl( \frac{\log(NM)}{NM} \Bigr)^{\frac{2m}{2m+1}} .
\end{equation}
The condition on $\Delta$ holds for $N$ large when $\delta > 2/(d+2m-2)$, so that \eqref{eq:lower} gives Proposition~\ref{prop:one-sided}(i).

To prove \eqref{eq:lower}, we take $\mathsf c^2 := c_{\mathrm{amp}} \log(NM)/(NM)$ for a constant $c_{\mathrm{amp}}$ chosen small enough, the largest $k$ such that $\mathsf c \, 2^{k(d/2+m)} \le c_{\mathrm{adm}}$, and $s := \lfloor \frac12 (R^2/\mathsf c^2)^{1/(2m+1)} \rfloor$. Every triple $(\mathsf c, k, J)$ with $J \subset \mathcal J_k$ and $|J| = s$ is then admissible, and the condition on $\Delta$ gives $\Delta 4^k \le 1$. A combinatorial lemma of Varshamov--Gilbert type (Lemma~\ref{lem:gv}) gives a family $\mathfrak J$ of such sets with $|J \mathbin{\triangle} J'| > s/2$ for distinct $J, J' \in \mathfrak J$ and $\log|\mathfrak J| \ge \frac s2 \log(|\mathcal J_k|/s)$. Since $2^{dk}$ is of the order of $\mathsf c^{-2d/(d+2m)}$, $s$ is of the order of $\mathsf c^{-2/(2m+1)}$ and $d \ge 2$, we obtain $\log|\mathfrak J| \ge c \, s \log(NM)$.

By \eqref{eq:hypotheses}, two distinct hypotheses are at distance at least $2\mathsf r$ in $L_2(Q)$, with $\mathsf r^2 := \mathsf c^2 s/(8C_{\mathrm{hyp}})$. Since $\Delta 4^k \le 1$, $\KL(\mathbf P_{a_J}, \mathbf P_{a_\star}) \le C NM \mathsf c^2 s = C c_{\mathrm{amp}} s\log(NM) \le \frac{1}{16} \log|\mathfrak J|$. Fano's lemma \citep{Tsybakov2009} then gives $\max_J \mathbf P_{a_J}( \lVert \widetilde a - a_J \rVert_{L_2(Q)} \ge \mathsf r ) \ge \frac14$ for every estimator $\widetilde a$, where the maximum is over $J \in \mathfrak J \cup \{\varnothing\}$. Markov's inequality and \eqref{eq:reduction} give $\mathfrak R(\Sigma^m(R, L_0)) \ge c \, \mathsf c^2 s \ge c R^{2/(2m+1)} \mathsf c^{4m/(2m+1)}$, which is \eqref{eq:lower}.

\subsection{Lower bound of the minimax risk when $d \ge 3$}

Theorem~\ref{thm:floor} rests on two facts about a ball $B(y; r)$ with $r \le 1$. A path enters $B(y; r)$ before the time $T$ with probability at most $C_{\mathrm{hit}} r^{d-2}$ (Lemma~\ref{lem:hitting}). If two coefficients coincide outside $B(y; r)$, then the solutions of \eqref{eq:sde} that they define from the same Brownian motion and the same initial point coincide until the path enters the ball, by strong uniqueness. The total variation distance between the laws of the data under the two coefficients is therefore at most $NC_{\mathrm{hit}} r^{d-2}$ (Lemma~\ref{lem:coupling}).

We take the smallest level $k$ such that the supports of the prewavelets of level $\boldsymbol k$ lie in balls of radius $r_k \le C2^{-k}$ with $NC_{\mathrm{hit}} r_k^{d-2} \le \frac12$, the amplitude $\mathsf c := c_{\mathrm{adm}} 2^{-k(d/2+m)}$, the integer $s := \lfloor \frac12 (R^2/\mathsf c^2)^{1/(2m+1)} \rfloor$, and a set $\mathcal J^1 \subset \mathcal J_k$ of $s$ indices whose prewavelets have disjoint supports. For $J \subset \mathcal J^1$ and $i \in \mathcal J^1 \setminus J$, the hypotheses $a_J$ and $a_{J \cup \{i\}}$ differ only on the support of $\psi_{\boldsymbol k, i}$, where their distance in $L_2$ is at least $c \, \mathsf c$, and the total variation distance between $\mathbf P_{a_J}$ and $\mathbf P_{a_{J \cup \{i\}}}$ is at most $\frac12$. Since the supports are disjoint, averaging over the $2^s$ subsets $J$ of $\mathcal J^1$, which is Assouad's argument, gives $\max_J \mathbb E_{a_J}[\lVert \widetilde a - a_J \rVert^2_{L_2(Q)}] \ge c \, s\mathsf c^2 \ge cR^{2/(2m+1)} 2^{-2km(d+2m)/(2m+1)}$. The minimality of $k$ gives $2^{-k} \ge cN^{-1/(d-2)}$, and \eqref{eq:reduction} then gives \eqref{eq:floor}. The complete proof is in Appendix~\ref{sec:floor}.

\section{Numerical experiments}
\label{sec:numerics}

Throughout this section, we fix $Q = [-3,3]^d$, $T = 1$, the drift $b(x) = \tanh(1-x)$, applied coordinatewise, the initial law $\nu = \mathcal N(0, I_d)$, and we estimate the diffusion coefficient
\begin{equation}
\label{eq:numerics-coefficient}
a(x) := I_d + \sum_{k=1}^{6} c_k \, \phi_k(x) \, u_k u_k^\top ,
\end{equation}
where $u_1, \dots, u_6$ are unit vectors of $\mathbb R^d$, $(c_1, \dots, c_6) = (1.5, 1.2, 0.9, 0.6, 0.5, 0.3)$, and each $\phi_k$ is a product of B-splines of degree $6$ in one or two coordinates, with maximum $1$, so that $I_d \preceq a(x) \preceq 6 I_d$. This coefficient varies only in six small regions of $Q$. It has finitely many nonzero coefficients in the prewavelet basis with $m = 5$, and it therefore belongs to $\Sigma^5(R, L_0)$ for $R$ and $L_0$ large enough. First, we examine how the estimation risk evolves with $N$. Then, we compare our estimator with a kernel estimator and with a projection on the prewavelet basis.

\subsection{Experimental setup}

We take $M = 576$, $d \in \{2, 5\}$ and $N \in \{128, 256, 512, 1024, 2048\}$. The paths are simulated by the Euler--Maruyama scheme with step $\Delta/10$. The estimation risk is approximated on $1000$ independent test paths. The neural networks have $\mathsf D = \lceil \log_2(m+1) \rceil + \lceil \log_2 d \rceil + 4$ hidden layers, as in Theorem~\ref{thm:minimax}, they have width $16$ or $32$, and half or all of their weights are nonzero. We take $c_{\mathrm{stab}} = 0.5$. The networks are trained with the Adam optimizer \citep{KingmaBa2015}, with early stopping \citep{Prechelt1998} on $1000$ validation paths. Each configuration is repeated $30$ times independently, and we report the mean risk with its $95\%$ confidence interval. All implementations use PyTorch \citep{PaszkeEtAl2019}. The details are given in Appendix~\ref{app:numerics}.

\subsection{Numerical study of the upper bound}

\begin{figure}[!ht]
\centering
\includegraphics[width=0.82\textwidth]{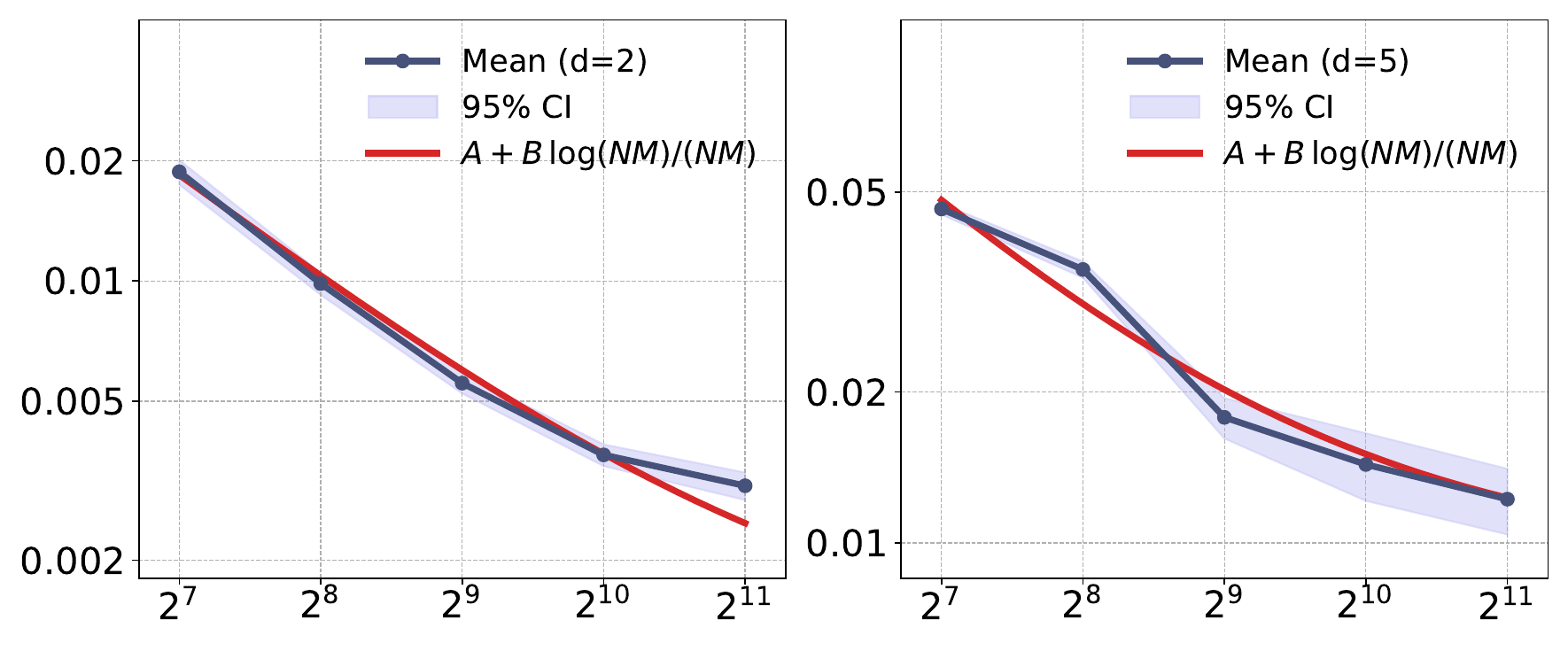}
\caption{Estimation risk of the neural network estimator as a function of $N$, on logarithmic scales, for $d = 2$ (left) and $d = 5$ (right), and the curve $A + B \log(NM)/(NM)$ fitted to the five points.}
\label{fig:upper-bound}
\end{figure}

For $d = 2$, we have $\mathsf E_N = 0$, and $\Delta^2$ is of the order of $3 \cdot 10^{-6}$, so that the bound is of the form $A + B \log(NM)/(NM)$ for two constants $A$ and $B$. For $d = 5$, the bound contains in addition the term $\mathsf E_N$, and we compare the risk with a curve of the same form. Figure~\ref{fig:upper-bound} shows the estimation risk as a function of $N$ for the network of width $32$ with half of its weights, together with this curve, where $A$ and $B$ are fitted by least squares. The risk follows the form of the bound in both dimensions, with a coefficient of determination of $0.995$ for $d = 2$ and of $0.959$ for $d = 5$. For $d = 2$ and $N = 2048$, the risk exceeds the fitted curve. Most of the corresponding trainings reach the maximal number of steps, which suggests that the optimization gap is larger there.

\subsection{Comparison with kernel and projection estimators}

\begin{figure}[!ht]
\centering
\includegraphics[width=0.82\textwidth]{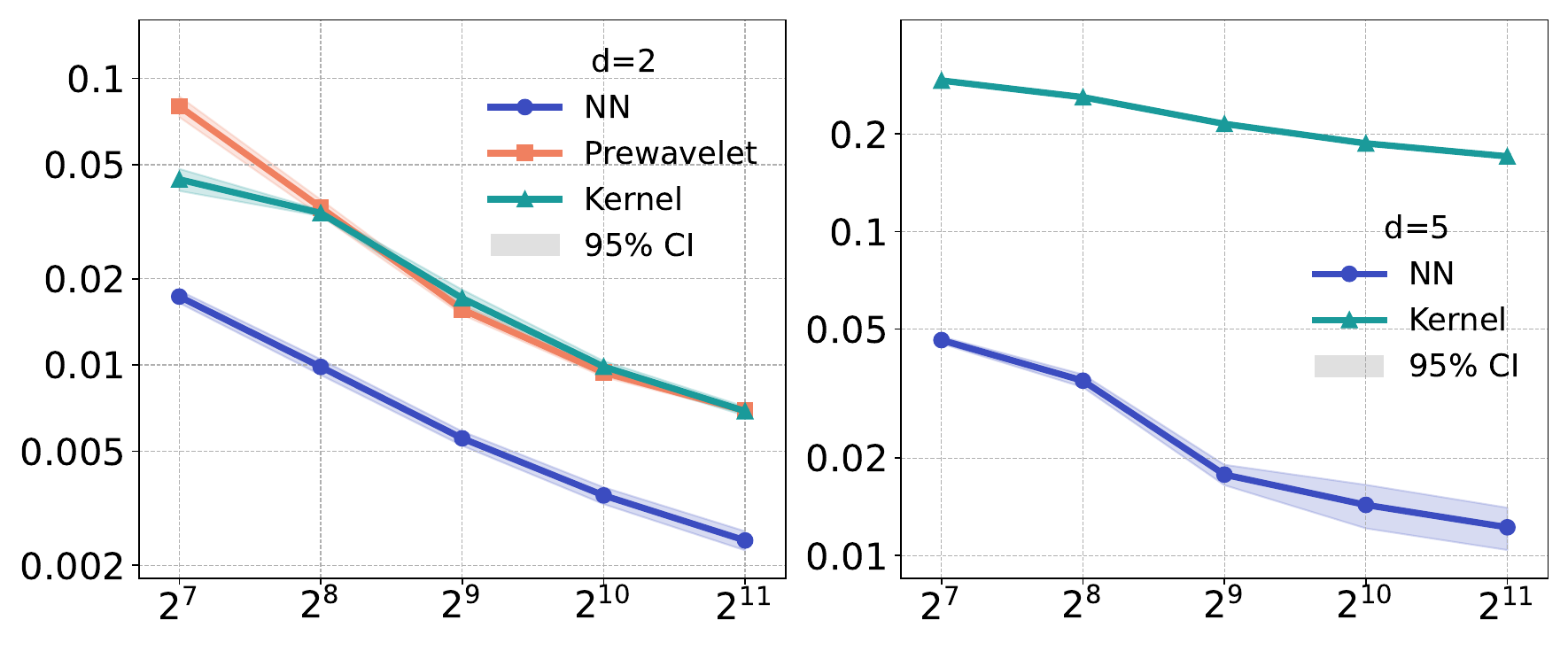}
\caption{Estimation risk as a function of $N$, on logarithmic scales, of the neural network estimator (NN), of the prewavelet projection and of the kernel estimator, for $d = 2$ (left) and $d = 5$ (right).}
\label{fig:comparison}
\end{figure}

We compare our estimator with the Nadaraya--Watson estimator \citep{Nadaraya1964,Watson1964} with a Gaussian kernel and, for $d = 2$, with the least-squares projection on the prewavelets of level at most $J$. For each $N$, the hyperparameters of the three methods are selected on the validation paths. Figure~\ref{fig:comparison} shows that, for $d = 2$, the risk of our estimator is between $2.5$ and $4.5$ times smaller than that of the two other methods and that, for $d = 5$, it is between $6$ and $14$ times smaller than that of the kernel estimator. The projection is not computed for $d = 5$, where its basis has more than $10^6$ functions at the levels of the bumps. Note that the coefficient \eqref{eq:numerics-coefficient} belongs to the space on which the projection is computed, which favours this method. Finally, the projection is not positive definite at up to $0.3\%$ of the test points, whereas our estimator is positive definite everywhere by construction.

\subsection{Conclusion}

On this example, the risk of our estimator decreases with $N$ in the way predicted by the upper bound, and it is smaller than that of the two linear methods. These experiments concern one coefficient and a restricted grid of architectures, and they do not test the dependence of the bound on $M$ or on the size of the network.

\bibliographystyle{plainnat}
\bibliography{references}

\appendix

\section*{Organization of the appendices}
Appendix~\ref{app:setting} fixes the notation and proves the auxiliary results on the setting, and Appendix~\ref{sec:main} complements the main results. Appendices~\ref{app:upper} and~\ref{app:lower} prove the upper and lower bounds, and the proofs of Theorems~\ref{thm:minimax} and~\ref{thm:floor}, of Proposition~\ref{prop:one-sided} and of Corollary~\ref{cor:l2} are in Appendices~\ref{sec:proof-minimax} and~\ref{sec:floor}. Appendices~\ref{app:analytic} to~\ref{app:gap} contain the analytic tools, the constructions of neural networks, the Gaussian estimates and auxiliary proofs. Appendix~\ref{app:numerics} gives the details of the numerical experiments.

\section{Auxiliary results on the setting}
\label{app:setting}

Proofs not given in place are in Appendix~\ref{app:analytic}.

\subsection{Notation}
\label{sec:notation}

\paragraph{Matrices and vectors.}
For matrices $A,A'$ of the same size, $\langle A,A'\rangle_F:=\Tr(A^\top A')$, $\lVert A\rVert_{\mathrm{op}}$ is the operator norm and $|A|:=\lVert A\rVert_F$; $|\cdot|$ is also the Euclidean norm. The map $\mathcal V:\mathbb R^{p_d}\to\mathbb S^d$ sends $y=(y_{rs})_{1\le r\le s\le d}$ to the symmetric matrix with diagonal entries $y_{rr}$ and entries $y_{rs}/\sqrt2$ at the positions $(r,s)$ and $(s,r)$, $r<s$; since $\lVert\mathcal V(y)\rVert_F^2=\sum_ry_{rr}^2+\sum_{r<s}y_{rs}^2=|y|^2$, it is a linear isometry onto $\mathbb S^d$.

\paragraph{Multi-indices and functions.}
For $\gamma,l\in\mathbb N_0^d$, $|\gamma|_1:=\sum_r\gamma_r$, $|\gamma|_\infty:=\max_r\gamma_r$, $\partial^\gamma:=\partial_1^{\gamma_1}\cdots\partial_d^{\gamma_d}$ and $\langle\gamma,l\rangle:=\sum_r\gamma_rl_r$; for an integer $k\ge0$, $\boldsymbol k:=(k,\dots,k)$ is the isotropic level $k$. For $D\subset\mathbb R^d$ and $g:D\to E$, $\lVert g\rVert_{\infty,D}:=\sup_D|g|$, $\lVert g\rVert_{L_2(D)}^2:=\int_D|g(x)|^2\dd x$, and $\lVert g\rVert_{C^k(D)}:=\max_{|\gamma|_1\le k}\lVert\partial^\gamma g\rVert_{\infty,D}$ if $g$ is of class $C^k$ on $D$ (on a closed set: the derivatives of order at most $k$ exist in the interior and extend continuously to the set); $\lVert g\rVert_{C^k}:=\lVert g\rVert_{C^k(\mathbb R^d)}$, and $|Q|$ is the volume of $Q$.

\paragraph{Probability.}
Probabilities on $\Omega$ are in bold; $\mathbf P_x$, $\mathbb E_x$ refer to the solution of \eqref{eq:sde} started at $x\in\mathbb R^d$. The design measures $\mathbb P_{a,M}$, $\mathbb P_M$ and $\widehat{\mathbb P}_{N,M}$ are measures on $Q$.

\subsection{Model}
\label{app:model}

\subsubsection{The stochastic differential equation and the data}
\label{sec:diffusion}

We assume that $\sigma\sigma^\top$ satisfies \eqref{eq:ellipticity}. The generator of a diffusion coefficient $a$ is $\mathcal L_af:=b\cdot\nabla f+\frac12\Tr(a\nabla^2f)$, and $\mathcal L:=\mathcal L_{\sigma\sigma^\top}$. We take $M\ge2$; the training dataset is $\mathcal D_N:=\{(X^{(i)}_{t_0},\dots,X^{(i)}_{t_M}):1\le i\le N\}$, and $\mathcal G_n$, $0\le n\le M$, is the sigma-field generated by the $X^{(i)}_s$, $s\le t_n$, $1\le i\le N$. The design points are the $X^{(i)}_{t_n}$, $n\le M-1$, with labels $Y^{(i)}_n$.

If $a$ satisfies \eqref{eq:ellipticity}, then $a^{1/2}$ is Lipschitz, since $\lVert A^{1/2}-A'^{1/2}\rVert_{\mathrm{op}}\le(2\sqrt\lambda)^{-1}\lVert A-A'\rVert_{\mathrm{op}}$ for $A,A'\succeq\lambda I_d$; as $b$ is Lipschitz, \eqref{eq:sde} with $\sigma=a^{1/2}$ has a unique strong solution. Since the martingale problem for $(\sigma\sigma^\top,b)$ is well posed \cite{StroockVaradhan1979}, the law of a solution depends on $\sigma$ only through $\sigma\sigma^\top$, and the data have the law $\mathbf P_{\sigma\sigma^\top}$.

We write $\mathbb P_M:=\mathbb P_{\sigma\sigma^\top,M}$ for the design measure of Section~\ref{sec:setting}. With $\widehat{\mathbb P}_{N,M}:=\frac1{NM}\sum_{i,n<M}\delta_{X^{(i)}_{t_n}}$ the empirical design measure, the two norms of a measurable $g:Q\to\mathbb S^d$, extended by zero, are
\begin{equation}
\label{eq:two-norms}
\lVert g\rVert_{L_2(\mathbb P_M)}^2:=\frac1M\sum_{n=0}^{M-1}\mathbb E\Bigl[\bigl\lVert g(X_{t_n})\bigr\rVert_F^2\Bigr],
\qquad
\lVert g\rVert_{L_2(\widehat{\mathbb P}_{N,M})}^2:=\frac1{NM}\sum_{i=1}^N\sum_{n=0}^{M-1}\bigl\lVert g(X^{(i)}_{t_n})\bigr\rVert_F^2 .
\end{equation}

\begin{lemma}
\label{lem:aronson}
Let $a\in C^2(\mathbb R^d;\mathbb S^d)$ satisfy \eqref{eq:ellipticity}, and let $X$ solve \eqref{eq:sde} with $\sigma=a^{1/2}$, started at $x\in\mathbb R^d$. Then, for $t>0$, $X_t$ has a density $p_a(t,x,\cdot)$, $(x,y)\mapsto p_a(t,x,y)$ is continuous, and $p_a(t+s,x,y)=\int p_a(t,x,\xi)p_a(s,\xi,y)\dd\xi$ for all $s,t>0$, $x,y\in\mathbb R^d$. There are $C_{\mathrm A}\ge1$ and $\alpha_0\in(0,1]$, depending only on $d$, $\lambda$, $\Lambda$, $L_0$, $\lVert b\rVert_{\infty,\mathbb R^d}$ and $T$, such that, for $0<t\le T$ and $x,y,z\in\mathbb R^d$:
\begin{enumerate}[(i)]
\item $C_{\mathrm A}^{-1}t^{-d/2}e^{-C_{\mathrm A}|y-x|^2/t}\le p_a(t,x,y)\le C_{\mathrm A}t^{-d/2}e^{-|y-x|^2/(C_{\mathrm A}t)}$;
\item if $|z-y|<r:=\min\{1,\sqrt t/4\}$, then
\begin{multline*}
\bigl|p_a(t,x,z)-p_a(t,x,y)\bigr|\\
\le C_{\mathrm A}\Bigl(\frac{|z-y|}r\Bigr)^{\alpha_0}
\sup\Bigl\{p_a(v,x,\xi):t-4r^2<v\le t,\max_{1\le j\le d}|\xi_j-y_j|<r\Bigr\}.
\end{multline*}
\end{enumerate}
\end{lemma}

\begin{lemma}
\label{lem:design}
Under Assumption~\ref{ass:initial}, there are constants $0<c_{\mathbb P}\le C_{\mathbb P}$ and $C_\infty$ such that, for every $a\in C^2(\mathbb R^d;\mathbb S^d)$ satisfying \eqref{eq:ellipticity}, under $\mathbf P_a$ each $X_{t_n}$ has a density bounded by $C_\infty$, and the design measure $\mathbb P_{a,M}$ satisfies $c_{\mathbb P}\int_Q\lVert g(x)\rVert_F^2\dd x\le\lVert g\rVert^2_{L_2(\mathbb P_{a,M})}\le C_{\mathbb P}\int_Q\lVert g(x)\rVert_F^2\dd x$ for every measurable $g:Q\to\mathbb S^d$ and every $M\ge2$. In particular (take $g=\mathbf 1_Ae_1e_1^\top$), $c_{\mathbb P}|A|\le\mathbb P_{a,M}(A)\le C_{\mathbb P}|A|$ for every Borel set $A\subset Q$.
\end{lemma}

\subsubsection{The operator \texorpdfstring{$\mathcal A$}{A}}
\label{sec:operator}

If $\boldsymbol A_{r-1}(h)$ is positive definite, then $\boldsymbol A_r(h)$ in \eqref{eq:decoder-recursion} is defined, and
\begin{equation*}
\boldsymbol A_r(h)=\Pi_r\,\mathrm{diag}(\boldsymbol A_{r-1}(h),\boldsymbol v_r(h))\,\Pi_r^\top,
\qquad
\Pi_r:=\bigl(\begin{smallmatrix}I_{r-1}&0\\ \xi_r^\top\boldsymbol A_{r-1}(h)^{-1}&1\end{smallmatrix}\bigr)\text{ invertible}.
\end{equation*} As $\boldsymbol v_1(h)>0$, induction on $r$ shows that every $\boldsymbol A_r(h)$ is well defined and positive definite, with Schur complement $\boldsymbol v_r(h)>c_{\mathrm{stab}}$; so $\mathcal A$ takes values in $\mathbb S^d_{++}$.

\begin{lemma}
\label{lem:schur-margin}
Let $\lambda'>0$, let $r\ge2$, and let
$A=\bigl(\begin{smallmatrix}A'&u\\ u^\top&c\end{smallmatrix}\bigr)\in\mathbb S^r$, with $A'\in\mathbb S^{r-1}$, satisfy $A\succeq\lambda'I_r$. Then $A'$ is invertible, and $v:=c-u^\top A'^{-1}u\ge\lambda'$.
\end{lemma}

\begin{proof}
Since $A'\succeq\lambda'I_{r-1}$, $A'$ is invertible. For $y\in\mathbb R$, the quadratic form of $A$ at $z:=(-A'^{-1}uy,y)$ equals $vy^2$ and is at least $\lambda'|z|^2\ge\lambda'y^2$, so $v\ge\lambda'$.
\end{proof}

For $A\in\mathbb S^d_{++}$, let $A_r$ be its leading $r\times r$ block, $v_1:=A_{11}$ and, for $2\le r\le d$, $u_r\in\mathbb R^{r-1}$ the first $r-1$ entries of the last column of $A_r$ and $v_r:=A_{rr}-u_r^\top A_{r-1}^{-1}u_r$. The $v_r$ are $C^\infty$ on the open set $\mathbb S^d_{++}$, so $\mathcal C^+:=\{A\in\mathbb S^d_{++}:v_r>c_{\mathrm{stab}},\ 1\le r\le d\}$ is open in $\mathbb S^d$. If $A\succeq\lambda I_d$, then $v_1\ge\lambda$, $A_r\succeq\lambda I_r$, and Lemma~\ref{lem:schur-margin} with $\lambda'=\lambda$ gives $v_r\ge\lambda>c_{\mathrm{stab}}$ for $r\ge2$; so $\mathcal C^+$ contains the values of every function satisfying \eqref{eq:ellipticity}.

\begin{proposition}
\label{prop:decoder}
The operator $\mathcal A$ is of class $C^\infty$. For every bounded convex $D\subset\mathbb R^{p_d}$, there is $L_{\mathcal A}(D)$ such that $\lVert\mathcal A(h)-\mathcal A(h')\rVert_F\le L_{\mathcal A}(D)|h-h'|$ for all $h,h'\in D$, and every derivative of $\mathcal A$ is bounded on $D$.
\end{proposition}

\begin{proof}
By induction on $r$, the entries of $\boldsymbol A_r$ are $C^\infty$ in $h$: for $r=1$ since $\softplus$ is $C^\infty$; then, $\boldsymbol A_{r-1}(h)$ being positive definite, the entries of $\boldsymbol A_{r-1}^{-1}$, hence $\xi_r^\top\boldsymbol A_{r-1}^{-1}\xi_r$ and $\boldsymbol A_r$, are $C^\infty$. For $D$ bounded and convex, continuous derivatives are bounded on the compact closure of $D$, and the mean value inequality on the segments of $D$ gives the Lipschitz bound.
\end{proof}

\begin{lemma}
\label{lem:inverse}
The operator $\mathcal A$ is a bijection from $\mathbb R^{p_d}$ onto $\mathcal C^+$. The inverse $\mathcal A^{-1}$ is of class $C^\infty$ on $\mathcal C^+$, and it is given by
\begin{equation}
\label{eq:inverse-coordinates}
\alpha_r=\log\bigl(e^{v_r-c_{\mathrm{stab}}}-1\bigr),
\qquad
\xi_r=u_r.
\end{equation}
\end{lemma}

\begin{proof}
Let $A\in\mathcal C^+$ and define $h$ by \eqref{eq:inverse-coordinates}. As $\softplus(\alpha_r)=v_r-c_{\mathrm{stab}}$, $\boldsymbol v_r(h)=v_r$ for all $r$, so $\boldsymbol A_1(h)=(A_{11})$. If $\boldsymbol A_{r-1}(h)=A_{r-1}$, the last column of $\boldsymbol A_r(h)$ in \eqref{eq:decoder-recursion} has entries $\xi_r=u_r$ above the diagonal and lower right entry $v_r+u_r^\top A_{r-1}^{-1}u_r=A_{rr}$, so $\boldsymbol A_r(h)=A_r$; hence $\mathcal A(h)=A$. As $\alpha\mapsto c_{\mathrm{stab}}+\softplus(\alpha)$ is a bijection of $\mathbb R$ onto $(c_{\mathrm{stab}},\infty)$, induction on $r$ shows that $\boldsymbol A_r(h)$ determines $\alpha_1,\dots,\alpha_r$ and $\xi_2,\dots,\xi_r$. Every $\mathcal A(h)$ is positive definite with Schur complements $v_r=\boldsymbol v_r(h)>c_{\mathrm{stab}}$, so it lies in $\mathcal C^+$, and $\mathcal A$ is a bijection onto $\mathcal C^+$. On the open set $\mathcal C^+$, the maps in \eqref{eq:inverse-coordinates} are compositions of $C^\infty$ functions, so $\mathcal A^{-1}$ is $C^\infty$.
\end{proof}

Put $\mathbb S^d_{\lambda,L_0}:=\{A\in\mathbb S^d:A\succeq\lambda I_d,\ \lVert A\rVert_F\le L_0\}$, $\mathfrak d:=(\lambda-c_{\mathrm{stab}})/3$, and, for $r>0$, let $\mathcal U_r$ be the set of $A\in\mathbb S^d$ at Frobenius distance less than $r$ from $\mathbb S^d_{\lambda,L_0}$. The set $\mathbb S^d_{\lambda,L_0}$ is compact and contains the values of every function satisfying \eqref{eq:ellipticity}, since $\lVert a(x)\rVert_F\le\lVert a\rVert_{C^2}\le L_0$.

\begin{lemma}
\label{lem:chart}
There are a map $\mathcal A^\dagger\in C^\infty(\mathbb S^d;\mathbb R^{p_d})$, which vanishes outside a compact set, and a constant $C_\dagger\ge1$, both depending only on $d$, $\lambda$, $L_0$ and $c_{\mathrm{stab}}$, such that:
\begin{enumerate}[(i)]
\item $\mathcal U_{\mathfrak d}\subset\mathcal C^+$ and $\mathcal A^\dagger=\mathcal A^{-1}$ on $\mathcal U_{\mathfrak d}$;
\item $\lVert\mathcal A(\mathcal A^\dagger(A))-A_0\rVert_F\le C_\dagger\lVert A-A_0\rVert_F$ for all $A\in\mathbb S^d$ and $A_0\in\mathbb S^d_{\lambda,L_0}$.
\end{enumerate}
\end{lemma}

From now on, $\mathcal A^\dagger$ is the map built in the proof, and we put $B_H:=1+\sup_{A\in\mathbb S^d}|\mathcal A^\dagger(A)|$, a number that depends only on $d$, $\lambda$, $L_0$ and $c_{\mathrm{stab}}$. This is the constant $B_H$ of Theorems~\ref{thm:minimax} and~\ref{thm:approximation} and of Proposition~\ref{prop:one-sided}.

\subsubsection{The prewavelet system}
\label{sec:prewavelets}

\begin{definition}
\label{def:prewavelets}
Recall $p=m+1\ge3$, and let $V_l$, $W_l$ be as in Section~\ref{sec:setting}. Let $N_p$ be the cardinal B-spline of degree $p$, supported on $[0,p+1]$. Then $V_l$ is spanned by the restrictions to $[0,1]$ of $x\mapsto N_p(2^lx-k)$, $-p\le k<2^l$, $L_2([0,1])=\bigoplus_{l\ge0}W_l$, and $\dim W_l=2^{l-1}$ for $l\ge1$.

Let $\psi_p$ be the semi-orthogonal spline wavelet of degree $p$ of \cite{ChuiWang1992}, supported on $[0,2p+1]$, in the form of \cite{Jia2006}, and let $l_p$ be the least integer with $2^{l_p-1}\ge2p+1$. For $l\ge l_p$, $\{\varphi_{l,i}\}_{i\in\mathcal I_l}$ is the basis of $W_l$ of \cite{Jia2006}, after \cite{ChuiQuak1992}: its inner elements are $x\mapsto\psi_p(2^{l-1}x-i)$, $0\le i\le2^{l-1}-2p-1$; its $p$ left boundary elements are $x\mapsto\psi^{\mathrm b}_\iota(2^{l-1}x)$, $1\le\iota\le p$, for $p$ fixed splines $\psi^{\mathrm b}_\iota$, and its $p$ right boundary elements are their reflections $x\mapsto\psi^{\mathrm b}_\iota(2^{l-1}(1-x))$. For $1\le l<l_p$, $\{\varphi_{l,i}\}_{i\in\mathcal I_l}$ is a fixed basis of $W_l$, and for $l=0$ the basis of $V_0$ formed by the restrictions of $N_p(\cdot-k)$, $-p\le k\le0$. All are normalized by $\lVert\varphi_{l,i}\rVert_{\infty,[0,1]}=1$.

Let $(T_Qx)_r:=(x_r-\underline q_r)/(\overline q_r-\underline q_r)$. For $l\in\mathbb N_0^d$, $i\in\mathcal I_l:=\mathcal I_{l_1}\times\cdots\times\mathcal I_{l_d}$ and $x\in Q$, put $\Psi_{l,i}(x):=\prod_{r=1}^d\varphi_{l_r,i_r}((T_Qx)_r)$ and $\psi_{l,i}:=2^{|l|_1/2}\Psi_{l,i}$. The prewavelet system is $\{\psi_{l,i}:l\in\mathbb N_0^d,i\in\mathcal I_l\}$.
\end{definition}

Until further notice, $C_\psi\ge1$ is a constant depending only on $p$, $d$ and $Q$.

\begin{lemma}
\label{lem:structure}
\begin{enumerate}[(i)]
\item Each $\varphi_{l,i}$ is a linear combination of at most $C_\psi$ restricted B-splines of $V_l$, each of which is a linear combination of $p+2$ functions $x\mapsto(t-x)^p_+$, with $t\in2^{-l}\mathbb Z\cap[-p,p+1]$ and coefficients of modulus at most $C_\psi2^{lp}$.
\item $|\mathcal I_l|\le C_\psi2^{|l|_1}$, and for all $l\in\mathbb N_0^d$ and $x\in Q$, at most $C_\psi$ indices $i\in\mathcal I_l$ satisfy $x\in\supp\Psi_{l,i}$. Each $\varphi_{l,i}$ is of class $C^{p-1}$ on $[0,1]$, and $\lVert\partial^\gamma\Psi_{l,i}\rVert_{\infty,Q}\le C_\psi2^{\langle\gamma,l\rangle}$ for every $\gamma\in\mathbb N_0^d$ with $|\gamma|_\infty\le p-1$.
\end{enumerate}
\end{lemma}

\begin{lemma}
\label{lem:prewavelets}
\begin{enumerate}[(i)]
\item Every $a\in L_2(Q;\mathbb S^d)$ has a unique expansion $a=\sum_{l,i}w_{l,i}\psi_{l,i}$, $w_{l,i}\in\mathbb S^d$, converging in $L_2(Q)$, and for every square-summable array $(w_{l,i})$ in $\mathbb S^d$,
\begin{equation}
\label{eq:riesz}
C_\psi^{-1}\sum_{l,i}|w_{l,i}|^2\le
\Bigl\lVert\sum_{l,i}w_{l,i}\psi_{l,i}\Bigr\rVert_{L_2(Q)}^2\le C_\psi\sum_{l,i}|w_{l,i}|^2 .
\end{equation}
\item There is an integer $k_Q$, depending only on $p$, such that, for $k\ge k_Q$, the set $\mathcal J_k$ of the $i\in\mathcal I_{\boldsymbol k}$ with $\supp\Psi_{\boldsymbol k,i}$ in the interior of $Q$ has at least $C_\psi^{-1}2^{dk}$ elements; for $i\in\mathcal J_k$, $\Psi_{\boldsymbol k,i}$, extended by zero, lies in $C^{p-1}(\mathbb R^d)$; and $\lVert\sum_{i\in\mathcal J_k}c_i\psi_{\boldsymbol k,i}\rVert^2_{L_2(Q)}\ge C_\psi^{-1}\sum_{i\in\mathcal J_k}c_i^2$ for every real array $(c_i)_{i\in\mathcal J_k}$.
\end{enumerate}
\end{lemma}

\subsubsection{The parameter class}
\label{app:class}

The coefficients of a function on $\mathbb R^d$ are those of its restriction to $Q$.

\begin{lemma}
\label{lem:regularity}
Let $(w_{l,i})$ be an array of symmetric matrices satisfying condition (b) of Definition~\ref{def:class}. Then there is $C_{\mathrm{reg}}\ge1$, depending only on $p$, $d$, $m$ and $Q$, such that, for every set of indices $\mathcal S$, $a_{\mathcal S}:=\sum_{(l,i)\in\mathcal S}w_{l,i}\psi_{l,i}$ is of class $C^{m-1}$ on $Q$ and $\lVert\partial^\gamma a_{\mathcal S}\rVert_{\infty,Q}\le C_{\mathrm{reg}}L_0$ for $|\gamma|_1\le m-1$.
\end{lemma}

For $a\in\Sigma^m(R,L_0)$, Lemma~\ref{lem:regularity} with all indices shows that the expansion of $a$ and its derivatives of order at most $m-1$ converge uniformly on $Q$; as $a$ is continuous, the limit is $a$, so
\begin{equation}
\label{eq:class-regularity}
\lVert a\rVert_{C^{m-1}(Q)}\le C_{\mathrm{reg}}L_0 .
\end{equation}
Let $w^\star$ be the coefficient array of $a_\star$, $H_0:=(p+1)^d$, $L^\ast:=\max\{\mu\sqrt d+1,\max_{i\in\mathcal I_{\boldsymbol 0}}|w^\star_{\boldsymbol 0,i}|\}$ and $R^\ast:=H_0^m(1+\lVert w^\star\rVert_{\ell_2}^2)^{1/2}$.

\begin{lemma}
\label{lem:nonempty}
If $L_0\ge L^\ast$ and $R\ge R^\ast$, then $a_\star\in\Sigma^m(R,L_0)$.
\end{lemma}

\subsection{Estimator}
\label{app:estimator}

\begin{lemma}
\label{lem:Mbounds}
There is a constant $\mathcal B$, depending only on $d$, $\lambda$, $L_0$ and $c_{\mathrm{stab}}$, such that $\lVert a(x)\rVert_F\le\mathcal B/2$ for every $a\in\mathcal M_{S,L}$ and every $x\in Q$.
\end{lemma}

\begin{proof}
$\mathcal A$ is continuous (Proposition~\ref{prop:decoder}), so $\mathcal B/2:=\max_{|h|\le B_H}\lVert\mathcal A(h)\rVert_F<\infty$, and $|H(x)|\le B_H$ for $(\mathcal A\circ H)\mathbf 1_Q\in\mathcal M_{S,L}$ and $x\in Q$ (Definition~\ref{def:networks}).
\end{proof}

\subsubsection{Labels, loss and risks}
\label{sec:risks}

\begin{definition}
\label{def:pseudolabel}
The label of the design point $X^{(i)}_{t_n}$, $n\le M-1$, is the quadratic increment $Y^{(i)}_n$ of Section~\ref{sec:model}. For a generic path $X$, we write $Y_n$.
\end{definition}

\begin{lemma}
\label{lem:moments}
For every $q\ge1$ there is $C_q$ such that, for $1\le i\le N$, $0\le n\le M-1$ and $t\in(0,\Delta]$, $\mathbb E[|X^{(i)}_{t_n+t}-X^{(i)}_{t_n}|^{2q}\mid\mathcal G_n]\le C_qt^q$, and there are $c_X,C_X>0$ such that $\mathbb E[\exp(c_X|X^{(i)}_{t_n+t}-X^{(i)}_{t_n}|^2/t)\mid\mathcal G_n]\le C_X$. The same bounds hold under $\mathbf P_x$, $x\in\mathbb R^d$, with $n=0$.
\end{lemma}

An estimator is a map $\widetilde a:\Omega\times Q\to\mathbb S^d$, measurable for the product of the sigma-field of $\mathcal D_N$ and the Borel sigma-field of $Q$, extended by zero outside $Q$; a measurable $a:Q\to\mathbb S^d$ is an estimator that does not depend on the data. The empirical loss is $\mathcal Q_{\mathcal D_N}(\widetilde a)=\frac1{NM}\sum_{i,n}\lVert\widetilde a(X^{(i)}_{t_n})-Y^{(i)}_n\rVert_F^2$. The estimation risk is $\mathcal R(\widetilde a,a_0)=\mathbb E[\lVert\widetilde a-a_0\rVert^2_{L_2(\mathbb P_M)}]$, the norm being evaluated at $\widetilde a(\omega,\cdot)$, and the empirical training risk is $\widehat{\mathcal R}_{\mathcal D_N}(\widetilde a,a_0)=\mathbb E[\lVert\widetilde a-a_0\rVert^2_{L_2(\widehat{\mathbb P}_{N,M})}]$; both may be infinite. For measurable $a:Q\to\mathbb S^d$, $\widehat{\mathcal R}_{\mathcal D_N}(a,a_0)=\mathcal R(a,a_0)=\lVert a-a_0\rVert^2_{L_2(\mathbb P_M)}$ by \eqref{eq:two-norms}, as the paths have the law of $X$.

\subsubsection{The estimator}
\label{sec:the-estimator}

An estimator $\widetilde a$ has values in $\mathcal M_{S,L}$ if $\widetilde a(\omega,\cdot)\in\mathcal M_{S,L}$ for every $\omega$. By \eqref{eq:inverse-coordinates}, $h_\star:=\mathcal A^{-1}(a_\star)$ has the coordinates $\alpha_r=\alpha_\star:=\log(e^{\mu-c_{\mathrm{stab}}}-1)$ and $\xi_r=0$.

\begin{lemma}
\label{lem:existence}
Let $L_0\ge L^\ast$, $L\ge\mu\sqrt d$ and $S\ge S_\star:=\max\{d,|\alpha_\star|^{1/\kappa_F}\}$. Then, for every value of the data, $\mathcal Q_{\mathcal D_N}$ attains its minimum over $\mathcal M_{S,L}$, and there is an estimator $\widehat a$ with values in $\mathcal M_{S,L}$ such that $\mathcal Q_{\mathcal D_N}(\widehat a)=\min_{a\in\mathcal M_{S,L}}\mathcal Q_{\mathcal D_N}(a)$.
\end{lemma}

\subsubsection{Oracle}
\label{sec:oracle-risk}

By the Markov property and time homogeneity, the conditional law of $Y_n$ given $X_{t_n}=x$ is, for every $n$, the law of $\Delta^{-1}(X_\Delta-x)(X_\Delta-x)^\top$ under $\mathbf P_x$, so the oracle
\begin{equation}
\label{eq:oracle-app}
\bar a(x):=\mathbb E\bigl[Y_n\mid X_{t_n}=x\bigr]\mathbf 1_Q(x)
=\frac1\Delta\mathbb E_x\bigl[(X_\Delta-x)(X_\Delta-x)^\top\bigr]\mathbf 1_Q(x),
\qquad x\in\mathbb R^d ,
\end{equation}
depends neither on $n$ nor on the path. The oracle enters the proofs of the main results only through the bias of the labels (Lemmas~\ref{lem:ito-taylor} and~\ref{lem:decomposition}).

\begin{lemma}
\label{lem:ito-taylor}
For $t\in(0,\Delta]$ and $x\in Q$, $t^{-1}\mathbb E_x[(X_t-x)(X_t-x)^\top]=a_0(x)+t\mathcal T(t,x)$, with $\sup_{0<t\le\Delta}\sup_{x\in Q}\lVert\mathcal T(t,x)\rVert_F\le C_\beta$, where $C_\beta$ depends only on $d$, $\Lambda$, $L_0$, $T$ and $\lVert b\rVert_{C^2}$.
\end{lemma}

By \eqref{eq:oracle-app} and Lemma~\ref{lem:ito-taylor} with $t=\Delta$, $\lVert\bar a-a_0\rVert_F\le C_\beta\Delta$ on $Q$.

\section{Complements to the main results}
\label{sec:main}

\begin{lemma}
\label{lem:window}
Let $d\ge2$. Then the set of exponents $\delta$ that satisfy \eqref{eq:window} is nonempty if and only if $m\ge(d-1)/2$.
\end{lemma}

\begin{proof}
As $2m(d-1)+d-2>0$ and the right end point is excluded, the set is nonempty if and only if $m(2m(d-1)+d-2)<4m^2(m+1)$, that is, $d<2m+2$, which, for integers $d$ and $m$, holds if and only if $m\ge(d-1)/2$.
\end{proof}

\begin{corollary}
\label{cor:l2}
Under the assumptions of Theorem~\ref{thm:minimax}, and with its notation, each of the two quantities
\begin{equation*}
\inf_{\widetilde a}\sup_{a\in\Sigma^m(R,L_0)}\mathbb E_a\bigl[\lVert\widetilde a-a\rVert^2_{L_2(Q)}\bigr],
\qquad
\sup_{a\in\Sigma^m(R,L_0)}\mathbb E_a\bigl[\lVert\widehat a-a\rVert^2_{L_2(Q)}\bigr]
\end{equation*}
is, for every $N\ge N_0$, of the order of $R^{\frac2{2m+1}}(\log(NM)/NM)^{\frac{2m}{2m+1}}$, in the sense of the relation $\asymp$. Here the infimum runs over all estimators.
\end{corollary}

These two quantities involve neither $\Delta$ nor the design measure. The corollary is proved in Appendix~\ref{sec:proof-minimax}.

\begin{corollary}
\label{cor:drift}
Let $B>0$. Then, under the assumptions of Theorem~\ref{thm:minimax}, the two relations of this theorem hold uniformly over the drifts $b$ with $\lVert b\rVert_{C^2}\le B$ and over the laws $\nu$ that satisfy Assumption~\ref{ass:initial} with fixed $C_\nu$ and $r_\nu$, with $B$ in place of $b$ in the list of the quantities on which the constants depend. In particular, the rate of Theorem~\ref{thm:minimax} is also the minimax rate when the supremum in \eqref{eq:minimax-risk} runs over these drifts and these laws as well.
\end{corollary}

\section{Proof of the upper bound}
\label{app:upper}

Unless stated otherwise, a constant in this section depends only on $d$, $m$, $T$, $Q$, $b$, $C_\nu$, $r_\nu$, $\lambda$, $\Lambda$, $L_0$, $c_{\mathrm{stab}}$, and on the depth $\mathsf D$ and the constants $\kappa_F$ and $L$ of $\mathcal M_{S,L}$; $C$ denotes such a constant, which may change from line to line.

\subsection{Approximation by sparse neural networks}
\label{sec:approximation}

Neural networks with other input and output dimensions, and with $\mathsf D'$ hidden layers, are defined as in Appendix~\ref{app:estimator}. Theorem~\ref{thm:realization}, Lemma~\ref{lem:chart-network}, which relies on \cite{Deryck2021}, and Theorem~\ref{thm:approximation-app} are proved in Appendices~\ref{app:realization}, \ref{app:chart-network} and~\ref{app:approximation}.

\begin{theorem}
\label{thm:realization}
Let $j\le p-1$ and $\mathfrak a\in(0,1)$, and put $\mathsf D_\Psi:=\lceil\log_2p\rceil+\lceil\log_2d\rceil+1$. Then, for every $l\in\mathbb N_0^d$ and $i\in\mathcal I_l$, there is a neural network $\widetilde\Psi_{l,i}$ with input dimension $d$, output dimension $1$ and $\mathsf D_\Psi$ hidden layers, whose width and number of nonzero parameters are at most $C_{\mathrm{blk}}$, and whose weights have modulus at most $C_{\mathrm{blk}}(2^{|l|_1}/\mathfrak a)^{\kappa_1}$, such that $\lVert\partial^\gamma(\widetilde\Psi_{l,i}-\Psi_{l,i})\rVert_{\infty,Q}\le\mathfrak a$ for every $\gamma$ with $|\gamma|_1\le j$. The constants $C_{\mathrm{blk}}$ and $\kappa_1$ depend only on $p$, $d$, $j$ and $Q$.
\end{theorem}

\begin{lemma}
\label{lem:chart-network}
Let $B'\ge1$, and let $\mathsf D_{\mathrm{id}}\ge1$ be an integer. Then there are constants $C_{\mathrm{ch}}\ge p_d$, depending only on $d$, $m$, $\lambda$, $L_0$, $c_{\mathrm{stab}}$, $B'$ and $\mathsf D_{\mathrm{id}}$, and $\kappa_2>0$, depending only on $d$ and $m$, such that the following holds. Let $G$ be a neural network with input dimension $d$, output dimension $p_d$ and $\mathsf D'\ge1$ hidden layers of width at most $w_G$, with at most $S'$ nonzero parameters, of modulus at most $F'$, such that $\lVert G\rVert_{C^{m-1}(Q)}\le B'$. For every $\varepsilon\in(0,1]$, there is a neural network $H$ with input dimension $d$, output dimension $p_d$ and $\mathsf D'+\mathsf D_{\mathrm{id}}+2$ hidden layers of width at most $\max\{w_G,C_{\mathrm{ch}}\varepsilon^{-1/(d+2m)}\}$, with at most $S'+C_{\mathrm{ch}}\varepsilon^{-1/(d+2m)}$ nonzero parameters, of modulus at most $\max\{F',C_{\mathrm{ch}}\varepsilon^{-\kappa_2}\}$, such that $\lVert H\rVert_{\infty,Q}\le B_H$ and $\lVert\partial^\gamma(H-\mathcal A^\dagger\circ\mathcal V\circ G)\rVert_{\infty,Q}\le C_{\mathrm{ch}}\varepsilon$ for every $\gamma$ with $|\gamma|_1\le m-1$.
\end{lemma}

From now on, $\mathsf D\ge\mathsf D_\Psi+3$ is a fixed integer, the neural networks of Definition~\ref{def:networks} have $\mathsf D$ hidden layers, and $\mathsf D_{\mathrm{id}}:=\mathsf D-\mathsf D_\Psi-2\ge1$. Since $p=m+1$, this is the depth condition of Theorem~\ref{thm:minimax}.

\begin{theorem}[Restatement of Theorem~\ref{thm:approximation}]
\label{thm:approximation-app}
Under the hypotheses of Theorem~\ref{thm:approximation}, and with $\mathsf D$ as above, the conclusion of Theorem~\ref{thm:approximation} holds.
\end{theorem}

\subsection{Bias and noise of the labels}
\label{sec:bias-noise}

From now on, $d\ge2$, Assumption~\ref{ass:initial} holds, $\sigma\sigma^\top\in\Sigma^m(R,L_0)$, and $a_0=\sigma\sigma^\top\mathbf 1_Q$. As in Section~\ref{sec:upper}, $Y^{(i)}_n=a_0(X^{(i)}_{t_n})+\beta^{(i)}_n+\eta^{(i)}_n$, with the bias $\beta^{(i)}_n:=\mathbb E[Y^{(i)}_n\mid\mathcal G_n]-a_0(X^{(i)}_{t_n})$ and the noise $\eta^{(i)}_n:=Y^{(i)}_n-\mathbb E[Y^{(i)}_n\mid\mathcal G_n]$.

\begin{lemma}
\label{lem:decomposition}
Let $1\le i\le N$ and $0\le n<M$. Then the random matrix $\beta^{(i)}_n$ is $\mathcal G_n$-measurable, and $\lVert\beta^{(i)}_n\rVert_F\le C_\beta\Delta$ if $X^{(i)}_{t_n}\in Q$. The random matrix $\eta^{(i)}_n$ is $\mathcal G_{n+1}$-measurable and satisfies $\mathbb E[\eta^{(i)}_n\mid\mathcal G_n]=0$, and $\eta^{(1)}_n,\dots,\eta^{(N)}_n$ are independent given $\mathcal G_n$. There are constants $c_\eta,C_\eta>0$ such that $\mathbb E[\exp(c_\eta\lVert\eta^{(i)}_n\rVert_F)\mid\mathcal G_n]\le C_\eta$.
\end{lemma}

\begin{proof}
By the Markov property and \eqref{eq:oracle-app}, $\mathbb E[Y^{(i)}_n\mid\mathcal G_n]=\Delta^{-1}\mathbb E_x[(X_\Delta-x)(X_\Delta-x)^\top]$ at $x=X^{(i)}_{t_n}$, so Lemma~\ref{lem:ito-taylor} with $t=\Delta$ gives $\beta^{(i)}_n=\Delta\mathcal T(\Delta,X^{(i)}_{t_n})$ on $\{X^{(i)}_{t_n}\in Q\}$, hence the bound. By definition, $\eta^{(i)}_n$ is a function of $X^{(i)}_{t_n}$ and of the increment of $X^{(i)}$ on $[t_n,t_{n+1}]$, hence $\mathcal G_{n+1}$-measurable; since the paths are independent Markov processes, these increments are independent across $i$ given $\mathcal G_n$. As $\lVert Y^{(i)}_n\rVert_F=|X^{(i)}_{t_{n+1}}-X^{(i)}_{t_n}|^2/\Delta$, Lemma~\ref{lem:moments} and Jensen's inequality give $\mathbb E[\exp(c_X\lVert Y^{(i)}_n\rVert_F)\mid\mathcal G_n]\le C_X$ and $\exp(c_X\mathbb E[\lVert Y^{(i)}_n\rVert_F\mid\mathcal G_n])\le C_X$. Since $\lVert\eta^{(i)}_n\rVert_F\le\lVert Y^{(i)}_n\rVert_F+\mathbb E[\lVert Y^{(i)}_n\rVert_F\mid\mathcal G_n]$, the claim holds with $c_\eta=c_X$ and $C_\eta=C_X^2$.
\end{proof}

\subsection{Oracle inequality in the empirical norm}
\label{sec:oracle-emp}

For a set $\mathcal Y$ of maps from $Q$ to $\mathbb S^d$ and $\varepsilon>0$, $\mathcal N(\varepsilon,\mathcal Y)$ is the smallest cardinality of an $\varepsilon$-net of $\mathcal Y$ for $\lVert\cdot\rVert_{\infty,Q}$. Lemma~\ref{lem:covering} is proved in Appendix~\ref{app:covering}.

\begin{lemma}
\label{lem:covering}
There is a constant $C_{\mathrm{cov}}$ such that, for every $S\ge2$ and every $\varepsilon\in(0,1]$, $\log\mathcal N(\varepsilon,\mathcal M_{S,L})\le C_{\mathrm{cov}}S(\log S+\log(1/\varepsilon))$.
\end{lemma}

\begin{lemma}
\label{lem:bernstein}
Let $(U_n)_{n<M}$ be a martingale difference sequence for $(\mathcal G_n)_n$. Suppose that there are $\mathcal G_n$-measurable variables $\mathsf v_n\ge0$ and a number $\mathsf b>0$ such that, almost surely, $\mathbb E[e^{uU_n}\mid\mathcal G_n]\le\exp(u^2\mathsf v_n/(2(1-u\mathsf b)))$ for every $u\in(0,1/\mathsf b)$. Put $\mathsf V:=\sum_{n<M}\mathsf v_n$. Then, for all $\mathsf x>0$ and $\mathsf v>0$,
\begin{equation*}
\mathbf P\Bigl(\sum_{n<M}U_n\ge\mathsf x,\ \mathsf V\le\mathsf v\Bigr)\le\exp\Bigl(-\frac{\mathsf x^2}{2(\mathsf v+\mathsf b\mathsf x)}\Bigr).
\end{equation*}
\end{lemma}

\begin{proof}
This is the conditional form of \cite{Freedman1975}. For $0<u<1/\mathsf b$, the hypothesis shows that $k\mapsto\exp(u\sum_{n\le k}U_n-\frac{u^2}{2(1-u\mathsf b)}\sum_{n\le k}\mathsf v_n)$ is a supermartingale, with expectation at most one. Markov's inequality on $\{\mathsf V\le\mathsf v\}$ gives the bound $\exp(-u\mathsf x+u^2\mathsf v/(2(1-u\mathsf b)))$, and the choice $u=\mathsf x/(\mathsf v+\mathsf b\mathsf x)$ proves the claim.
\end{proof}

By expansion of the exponential, the hypothesis of Lemma~\ref{lem:bernstein} holds if $\mathbb E[U_n\mid\mathcal G_n]=0$ and $\mathbb E[|U_n|^q\mid\mathcal G_n]\le\frac{q!}2\mathsf v_n\mathsf b^{q-2}$ for every $q\ge2$. This moment condition is stable under sums of terms that are independent given $\mathcal G_n$: the proxies $\mathsf v_n$ add up, and $\mathsf b$ is the largest of the scales.

For a bounded measurable $g:Q\to\mathbb S^d$, put
\begin{equation*}
\langle g,\eta\rangle_{NM}:=\frac1{NM}\sum_{i=1}^N\sum_{n=0}^{M-1}\langle g(X^{(i)}_{t_n}),\eta^{(i)}_n\rangle_F ,
\end{equation*}
and define $\langle g,\beta\rangle_{NM}$ likewise; since $g$ vanishes outside $Q$, only the design points in $Q$ contribute.

\begin{lemma}
\label{lem:interlacing}
Let $g:Q\to\mathbb S^d$ be bounded and measurable. Then $\langle g,\eta\rangle_{NM}=\sum_{n<M}U_n$ for a martingale difference sequence $(U_n)$ that satisfies the hypothesis of Lemma~\ref{lem:bernstein} with $\sum_{n<M}\mathsf v_n\le\frac{v_\eta}{NM}\lVert g\rVert^2_{L_2(\widehat{\mathbb P}_{N,M})}$, $v_\eta:=2C_\eta c_\eta^{-2}$, and $\mathsf b=\lVert g\rVert_{\infty,Q}/(c_\eta NM)$.
\end{lemma}

\begin{proof}
Put $U_n:=\frac1{NM}\sum_i\langle g(X^{(i)}_{t_n}),\eta^{(i)}_n\rangle_F$. Since $g(X^{(i)}_{t_n})$ is $\mathcal G_n$-measurable and $\eta^{(i)}_n$ is $\mathcal G_{n+1}$-measurable and centred given $\mathcal G_n$, $(U_n)$ is a martingale difference sequence, and given $\mathcal G_n$ its $N$ summands are independent and centred. Lemma~\ref{lem:decomposition} gives $\mathbb E[\lVert\eta^{(i)}_n\rVert_F^q\mid\mathcal G_n]\le q!C_\eta c_\eta^{-q}$, so the summand of index $i$ satisfies the moment condition with proxy $2C_\eta c_\eta^{-2}(NM)^{-2}\lVert g(X^{(i)}_{t_n})\rVert_F^2$ and scale $\lVert g\rVert_{\infty,Q}/(c_\eta NM)$. Summing over $i$ gives $\mathsf v_n$, and summing over $n$ gives the bound.
\end{proof}

\begin{theorem}
\label{thm:oracle-emp}
There is a constant $C$ such that, for every $S$ with $2\le S\le NM$, every $\widetilde a$ of Definition~\ref{def:estimator} satisfies
\begin{equation*}
\widehat{\mathcal R}_{\mathcal D_N}(\widetilde a,a_0)\le2\inf_{a\in\mathcal M_{S,L}}\mathcal R(a,a_0)+2\Psi^{\mathcal M_{S,L}}(\widetilde a)+C\Bigl(\frac{S\log(NM)}{NM}+\Delta^2\Bigr).
\end{equation*}
\end{theorem}

\begin{proof}
\emph{Step 1: basic inequality.} Let $a\in\mathcal M_{S,L}$. By definition of $\mathsf G$, $\mathcal Q_{\mathcal D_N}(\widetilde a)\le\mathcal Q_{\mathcal D_N}(a)+\mathsf G(\widetilde a)$. We substitute the decomposition of $Y^{(i)}_n$ and expand the squares; the terms that involve the labels alone cancel, and $\widetilde a-a$ and $\widetilde a-a_0$ vanish outside $Q$, so that
\begin{equation}
\label{eq:basic-app}
\lVert\widetilde a-a_0\rVert_{L_2(\widehat{\mathbb P}_{N,M})}^2\le\lVert a-a_0\rVert_{L_2(\widehat{\mathbb P}_{N,M})}^2+\mathsf G(\widetilde a)+2\langle\widetilde a-a,\beta\rangle_{NM}+2\langle\widetilde a-a,\eta\rangle_{NM} .
\end{equation}
For $u>0$, the Cauchy--Schwarz and Young inequalities and Lemma~\ref{lem:decomposition} give $2\langle\widetilde a-a,\beta\rangle_{NM}\le u\lVert\widetilde a-a\rVert_{L_2(\widehat{\mathbb P}_{N,M})}^2+u^{-1}C_\beta^2\Delta^2$.

\emph{Step 2: the term $\langle\widetilde a-a,\eta\rangle_{NM}$.} Let $\varepsilon:=S/(NM)\le1$, and let $\mathcal H_\varepsilon$ be an $\varepsilon$-net for $\lVert\cdot\rVert_{\infty,Q}$ of the set of differences of two elements of $\mathcal M_{S,L}$, made of such differences, with $\log|\mathcal H_\varepsilon|\le CS\log(NM)$ (Lemma~\ref{lem:covering}). Replacing $\widetilde a-a$ by its nearest point in $\mathcal H_\varepsilon$ changes $\langle\cdot,\eta\rangle_{NM}$ by at most $\frac\varepsilon{NM}\sum_{i,n}\lVert\eta^{(i)}_n\rVert_F$, whose expectation is at most $C\varepsilon$. By Lemma~\ref{lem:Mbounds}, $\lVert g\rVert_{\infty,Q}\le\mathcal B$ for $g\in\mathcal H_\varepsilon$, and, enlarging $\mathcal B$, we assume $\mathcal B\ge1\ge\varepsilon$. Put $\mathsf t:=\log|\mathcal H_\varepsilon|+\log(NM)+\log(2+\log_2(\mathcal B/\varepsilon))\le CS\log(NM)$ and $k_\varepsilon:=\lfloor\log_2(\mathcal B/\varepsilon)\rfloor+1$, so that $k_\varepsilon\ge1$ and $2^{k_\varepsilon}\varepsilon>\mathcal B$. For $g\in\mathcal H_\varepsilon$ and $0\le k\le k_\varepsilon$, let
\begin{equation*}
E_{g,k}:=\Bigl\{\langle g,\eta\rangle_{NM}\ge\sqrt{\frac{2v_\eta4^k\varepsilon^2\mathsf t}{NM}}+\frac{2\mathcal B\mathsf t}{c_\eta NM}\Bigr\}\cap\Bigl\{\lVert g\rVert_{L_2(\widehat{\mathbb P}_{N,M})}\le2^k\varepsilon\Bigr\}.
\end{equation*}
By Lemma~\ref{lem:interlacing}, Lemma~\ref{lem:bernstein} applies to $\langle g,\eta\rangle_{NM}$ with $\mathsf b:=\mathcal B/(c_\eta NM)$, and $\mathsf V\le\mathsf v:=v_\eta4^k\varepsilon^2/(NM)$ on the second event; with $\mathsf x:=\sqrt{2\mathsf v\mathsf t}+2\mathsf b\mathsf t$, for which $\mathsf x^2\ge2\mathsf t(\mathsf v+\mathsf b\mathsf x)$, it gives $\mathbf P(E_{g,k})\le e^{-\mathsf t}$. By the choice of $\mathsf t$, the complement $\Omega_\eta$ of the union of the events $E_{g,k}$ satisfies $\mathbf P(\Omega_\eta^c)\le|\mathcal H_\varepsilon|(k_\varepsilon+1)e^{-\mathsf t}\le(NM)^{-1}$. Let $g\in\mathcal H_\varepsilon$. Since $\lVert g\rVert_{L_2(\widehat{\mathbb P}_{N,M})}\le\mathcal B<2^{k_\varepsilon}\varepsilon$, either $\lVert g\rVert_{L_2(\widehat{\mathbb P}_{N,M})}\le\varepsilon$ (we use $E_{g,0}$ and $\sqrt{2v_\eta\varepsilon^2\mathsf t/(NM)}\le v_\eta\varepsilon^2+\mathsf t/(NM)$), or $2^{k-1}\varepsilon<\lVert g\rVert_{L_2(\widehat{\mathbb P}_{N,M})}\le2^k\varepsilon$ for some $1\le k\le k_\varepsilon$ (we use $E_{g,k}$ and $2^k\varepsilon<2\lVert g\rVert_{L_2(\widehat{\mathbb P}_{N,M})}$). Hence, on $\Omega_\eta$, for every $g\in\mathcal H_\varepsilon$,
\begin{equation*}
\langle g,\eta\rangle_{NM}\le\sqrt{\frac{8v_\eta\mathsf t}{NM}}\lVert g\rVert_{L_2(\widehat{\mathbb P}_{N,M})}+\frac{2\mathcal B\mathsf t}{c_\eta NM}+v_\eta\varepsilon^2+\frac{\mathsf t}{NM},
\end{equation*}
and Young's inequality gives
\begin{equation*}
2\langle\widetilde a-a,\eta\rangle_{NM}\le u\lVert\widetilde a-a\rVert_{L_2(\widehat{\mathbb P}_{N,M})}^2+Cu^{-1}\frac{S\log(NM)}{NM}+\frac{2\varepsilon}{NM}\sum_{i,n}\lVert\eta^{(i)}_n\rVert_F .
\end{equation*}
On $\Omega_\eta^c$, the bound $\lVert\widetilde a-a_0\rVert_{L_2(\widehat{\mathbb P}_{N,M})}^2\le(\mathcal B/2+\Lambda\sqrt d)^2$ contributes at most $C(NM)^{-1}$ to the expectation.

\emph{Step 3: conclusion.} We insert both bounds in \eqref{eq:basic-app}, with $u=\frac1{16}$, and use $\lVert\widetilde a-a\rVert^2\le2\lVert\widetilde a-a_0\rVert^2+2\lVert a-a_0\rVert^2$ in $L_2(\widehat{\mathbb P}_{N,M})$; the coefficient of $\lVert\widetilde a-a_0\rVert^2_{L_2(\widehat{\mathbb P}_{N,M})}$ on the right is then $\frac14$. Moving this term to the left and multiplying by $\frac43$ gives the factors $\frac43\cdot\frac54\le2$ in front of $\lVert a-a_0\rVert^2_{L_2(\widehat{\mathbb P}_{N,M})}$ and $\frac43\le2$ in front of $\mathsf G(\widetilde a)$. We take expectations: the left-hand side becomes $\widehat{\mathcal R}_{\mathcal D_N}(\widetilde a,a_0)$, the gap becomes $\Psi^{\mathcal M_{S,L}}(\widetilde a)$, and, for the fixed map $a$, $\mathbb E[\lVert a-a_0\rVert^2_{L_2(\widehat{\mathbb P}_{N,M})}]=\lVert a-a_0\rVert^2_{L_2(\mathbb P_M)}=\mathcal R(a,a_0)$ by \eqref{eq:two-norms}. The infimum over $a$ proves the claim.
\end{proof}

\subsection{From the empirical training risk to the estimation risk}
\label{sec:empirical-to-risk}

For a bounded measurable $g:Q\to\mathbb S^d$, let $O_i(g)$, $\mathsf v_g:=\lVert g\rVert^2_{L_2(\mathbb P_M)}=\mathbb E[O_i(g)]$ and $\mathsf b_g$ be defined as in Section~\ref{sec:upper}, where $\log_+:=\max\{\log,0\}$, the first term of $\mathsf b_g$ for $d=2$ is zero if $\mathsf v_g=0$, $C_{\mathrm{occ}}:=\max\{3C_{\mathrm{oc}}^{2/d},2\}$ and $C_{\mathrm{oc}}:=\max\{1,C_{\mathrm A}/c_{\mathbb P}\}$, with $C_{\mathrm A}$ and $c_{\mathbb P}$ from Lemmas~\ref{lem:aronson} and~\ref{lem:design}. Put $\mathsf b_g^\sharp:=\max\{\mathsf b_g,\mathsf v_g\}$.

\begin{lemma}
\label{lem:occupation}
Let $g$ be a bounded measurable map from $Q$ to $\mathbb S^d$. Then, for every $q\ge1$, $\mathbb E[O_1(g)^q]\le q!\mathsf v_g\mathsf b_g^{q-1}$. The variable $O_1(g)-\mathsf v_g$ satisfies the moment condition stated after Lemma~\ref{lem:bernstein}, with proxy $8\mathsf v_g\mathsf b_g^\sharp$ and scale $2\mathsf b_g^\sharp$.
\end{lemma}

\begin{proof}
Put $f:=\lVert g\rVert_F^2$, extended by zero outside $Q$, and $\mathcal Z:=\lVert g\rVert^2_{\infty,Q}$, so that $0\le f\le\mathcal Z$ and $\lVert f\rVert_{L_1}\le c_{\mathbb P}^{-1}\mathsf v_g$ by Lemma~\ref{lem:design}. For $0<t\le T$, Lemma~\ref{lem:aronson}(i) gives $\mathbb E_x[f(X_t)]\le\min\{\mathcal Z,C_{\mathrm{oc}}\mathsf v_gt^{-d/2}\}$. Put $t_{\mathrm c}:=(C_{\mathrm{oc}}\mathsf v_g/\mathcal Z)^{2/d}$, where the two terms of the minimum are equal, so that $C_{\mathrm{oc}}\mathsf v_gt_{\mathrm c}^{1-d/2}=t_{\mathrm c}\mathcal Z$, and $\mathsf T:=\sum_{\iota=0}^M\min\{\mathcal Z,C_{\mathrm{oc}}\mathsf v_g(\iota\Delta)^{-d/2}\}$, the term $\iota=0$ being $\mathcal Z$. In $\mathsf T$, the term $\iota=0$ and the first term with $\iota\Delta>t_{\mathrm c}$ are at most $\mathcal Z$ each, at most $t_{\mathrm c}/\Delta$ terms have $1\le\iota\le t_{\mathrm c}/\Delta$, and, since $t\mapsto t^{-d/2}$ decreases and $M\Delta=T$, the other terms sum to at most $\int_{t_{\mathrm c}}^TC_{\mathrm{oc}}\mathsf v_g\Delta^{-1}t^{-d/2}\dd t$ (zero if $t_{\mathrm c}\ge T$), which is at most $\frac2{d-2}t_{\mathrm c}\mathcal Z/\Delta$ if $d\ge3$ and $C_{\mathrm{oc}}\mathsf v_g\Delta^{-1}\log_+(T/t_{\mathrm c})$ if $d=2$. Hence $\mathsf T\le2\mathcal Z+3t_{\mathrm c}\mathcal Z/\Delta$ if $d\ge3$, and $\mathsf T\le2\mathcal Z+C_{\mathrm{oc}}\mathsf v_g\Delta^{-1}(1+\log_+(T\mathcal Z/(C_{\mathrm{oc}}\mathsf v_g)))$ if $d=2$. We order the indices of the $q$-th power and apply the Markov property at the largest of them, then at the next one, and so on:
\begin{equation*}
\mathbb E\bigl[O_1(g)^q\bigr]\le\frac{q!}{M^q}\sum_{n_1\le\dots\le n_q}\mathbb E\Bigl[\prod_{k=1}^qf\bigl(X_{t_{n_k}}\bigr)\Bigr]\le\frac{q!}{M^q}\mathsf T^{q-1}\sum_{n_1<M}\mathbb E\bigl[f\bigl(X_{t_{n_1}}\bigr)\bigr]=q!\mathsf v_g\Bigl(\frac{\mathsf T}M\Bigr)^{q-1}.
\end{equation*}
Since $M\Delta=T$ and $C_{\mathrm{oc}}\ge1$, the bound on $\mathsf T$ gives $\mathsf T/M\le\mathsf b_g$. Finally, for $q\ge2$,
\begin{equation*}
\mathbb E\bigl[|O_1(g)-\mathsf v_g|^q\bigr]\le2^{q-1}\bigl(\mathbb E\bigl[O_1(g)^q\bigr]+\mathsf v_g^q\bigr)\le2^qq!\mathsf v_g(\mathsf b_g^\sharp)^{q-1}=\frac{q!}2\bigl(8\mathsf v_g\mathsf b_g^\sharp\bigr)\bigl(2\mathsf b_g^\sharp\bigr)^{q-2}.\qedhere
\end{equation*}
\end{proof}

Lemma~\ref{lem:no-spike} and Corollary~\ref{cor:occupation} are proved in Appendix~\ref{app:gap}.

\begin{lemma}
\label{lem:no-spike}
Let $j\ge1$, and let $g$ be a map from $Q$ to $\mathbb S^d$ with $\lVert g\rVert_{C^j(Q)}\le L'$. Then $\lVert g\rVert_{\infty,Q}^{d+2j}\le C_{\mathrm{sp}}L'^d\lVert g\rVert^{2j}_{L_2(\mathbb P_M)}$, with $C_{\mathrm{sp}}$ depending only on $d$, $j$, $Q$ and $c_{\mathbb P}$.
\end{lemma}

\begin{corollary}
\label{cor:occupation}
Let $d\ge3$ and $j\ge1$, and let $g:Q\to\mathbb S^d$ satisfy $\lVert g\rVert_{C^j(Q)}\le L'$. Then $\mathsf b_g\le\frac CTL'^{\frac{2(d-2)}{d+2j}}\mathsf v_g^{\frac{2(j+1)}{d+2j}}+\frac{C_{\mathrm{occ}}\Delta}T\lVert g\rVert^2_{\infty,Q}$.
\end{corollary}

Put $L':=L+C_{\mathrm{reg}}L_0$ and $\mathcal B':=\mathcal B+\Lambda\sqrt d$. For every $a\in\mathcal M_{S,L}$, $\lVert a-a_0\rVert_{C^{m-1}(Q)}\le L'$ by Definition~\ref{def:decoded-class} and \eqref{eq:class-regularity}, and $\lVert a-a_0\rVert_{\infty,Q}\le\mathcal B'$ by Lemma~\ref{lem:Mbounds}. Let $c_{\mathrm r}\in(0,1]$, put $\mathsf t_S:=C_{\mathrm t}S\log(NM)$, and consider the budget condition
\begin{equation}
\label{eq:budget}
S\log^2(NM)\le\frac{c_\sharp c_{\mathrm r}^2}{C_{\mathrm t}}N,
\end{equation}
that is, $\mathsf t_S\log(NM)\le c_\sharp c_{\mathrm r}^2N$, where the constants $C_{\mathrm t}\ge1$ and $c_\sharp\in(0,1]$ are fixed in the proof of Lemma~\ref{lem:ratio}. Put
\begin{equation}
\label{eq:design-term}
\mathsf E_N:=
\begin{cases}
Cc_{\mathrm r}^{-\frac{d+4m-2}{d-2}}L'^2\Bigl(\dfrac{\mathsf t_S}{TN}\Bigr)^{\frac{d+2m-2}{d-2}}&\text{if }d\ge3,\\
0&\text{if }d=2.
\end{cases}
\end{equation}

\begin{lemma}
\label{lem:ratio}
Assume \eqref{eq:budget}. Then there is an event $\Omega_{\mathrm r}$ with $\mathbf P(\Omega_{\mathrm r}^c)\le(NM)^{-1}$ on which, for every $a\in\mathcal M_{S,L}$, the map $g:=a-a_0$ satisfies
\begin{equation*}
\Bigl|\lVert g\rVert_{L_2(\widehat{\mathbb P}_{N,M})}^2-\lVert g\rVert_{L_2(\mathbb P_M)}^2\Bigr|\le c_{\mathrm r}\lVert g\rVert_{L_2(\mathbb P_M)}^2+\mathsf E_N+\frac{C\mathsf t_S}{c_{\mathrm r}NM}.
\end{equation*}
\end{lemma}

\begin{proof}
\emph{Step 1: a fixed map.} Fix $a\in\mathcal M_{S,L}$ and put $g:=a-a_0$. The variables $O_i(g)$, $1\le i\le N$, are independent with mean $\mathsf v_g$, and $\lVert g\rVert^2_{L_2(\widehat{\mathbb P}_{N,M})}=\frac1N\sum_iO_i(g)$. Lemma~\ref{lem:bernstein} holds, with the same proof, for $N$ independent centred variables and their natural filtration. By Lemma~\ref{lem:occupation}, it applies to $N^{-1}(O_i(g)-\mathsf v_g)$, $1\le i\le N$, and to their opposites, and gives, for $\mathsf t>0$ and with probability at least $1-2e^{-\mathsf t}$, $|\lVert g\rVert^2_{L_2(\widehat{\mathbb P}_{N,M})}-\mathsf v_g|\le\sqrt{16\mathsf v_g\mathsf b_g^\sharp\mathsf t/N}+4\mathsf b_g^\sharp\mathsf t/N$. Let $\mathsf t\le\mathsf t_S$. Since $\log(NM)\ge\log2$, \eqref{eq:budget} gives $\mathsf t_S\le2c_\sharp c_{\mathrm r}^2N$. Since $\mathsf b_g^\sharp\le\mathsf b_g+\mathsf v_g$, the part $\mathsf v_g$ of $\mathsf b_g^\sharp$ contributes at most $\mathsf v_g(4\sqrt{\mathsf t/N}+4\mathsf t/N)\le\frac{c_{\mathrm r}}2\mathsf v_g$ when $c_\sharp$ is small enough. The bound $\lVert g\rVert_{\infty,Q}\le\mathcal B'$ and, when $d\ge3$, Corollary~\ref{cor:occupation} with $j=m-1$ give $\mathsf b_g\le\mathsf b'_g+\mathsf b''_g$, with $\mathsf b''_g:=C_{\mathrm{occ}}\mathcal B'^2/M$, and $\mathsf b'_g:=\frac CTL'^{\frac{2(d-2)}{d+2m-2}}\mathsf v_g^{\frac{2m}{d+2m-2}}$ if $d\ge3$, $\mathsf b'_g:=\frac{C_{\mathrm{occ}}}T\mathsf v_g(1+\log_+(T\mathcal B'^2/\mathsf v_g))$ if $d=2$. The part $\mathsf b''_g$ contributes at most $\sqrt{16\mathsf v_g\mathsf b''_g\mathsf t/N}+4\mathsf b''_g\mathsf t/N\le\frac{c_{\mathrm r}}4\mathsf v_g+C\mathsf t/(c_{\mathrm r}NM)$, and, by Steps~2 and~3, the part $\mathsf b'_g$, that is, $\Sigma'_g:=\sqrt{16\mathsf v_g\mathsf b'_g\mathsf t/N}+4\mathsf b'_g\mathsf t/N$, at most $\frac{c_{\mathrm r}}4\mathsf v_g+\mathsf E_N+C\mathsf t_S/(c_{\mathrm r}NM)$. Hence, with probability at least $1-2e^{-\mathsf t}$, $|\lVert g\rVert^2_{L_2(\widehat{\mathbb P}_{N,M})}-\mathsf v_g|\le c_{\mathrm r}\mathsf v_g+\mathsf E_N+C\mathsf t_S/(c_{\mathrm r}NM)$.

\emph{Step 2: the part $\mathsf b'_g$ when $d\ge3$.} The first term of $\Sigma'_g$ is at most $\mathsf A\mathsf v_g^\vartheta$ and the second at most $C\mathsf A^2\mathsf v_g^{2\vartheta-1}$, with $\vartheta:=\frac{d+4m-2}{2(d+2m-2)}\in(0,1)$ and $\mathsf A:=CL'^{\frac{d-2}{d+2m-2}}\sqrt{\mathsf t/(TN)}$. Young's inequality gives $\mathsf A\mathsf v_g^\vartheta\le\frac{c_{\mathrm r}}8\mathsf v_g+Cc_{\mathrm r}^{-\vartheta/(1-\vartheta)}\mathsf A^{1/(1-\vartheta)}$, where $\frac1{1-\vartheta}=\frac{2(d+2m-2)}{d-2}$ and $\frac\vartheta{1-\vartheta}=\frac{d+4m-2}{d-2}$, so that the power of $L'$ becomes $2$. The second term is treated in the same way. Since $\mathsf t\le\mathsf t_S$ and $\mathsf E_N$ increases with $\mathsf t_S$, the two terms are at most $\frac{c_{\mathrm r}}4\mathsf v_g+\mathsf E_N$.

\emph{Step 3: the part $\mathsf b'_g$ when $d=2$.} Here $\mathsf E_N=0$. For $u>0$, put $\mathsf w(u):=u(1+\log_+(T\mathcal B'^2/u))$, so that $\mathsf b'_g=C_{\mathrm{occ}}\mathsf w(\mathsf v_g)/T$. The function $\mathsf w$ is nondecreasing, since its derivative is $\log(T\mathcal B'^2/u)\ge0$ for $u<T\mathcal B'^2$ and $1$ for $u>T\mathcal B'^2$, and $\mathsf w(u)\le Cu\log(NM)$ for $u\ge(NM)^{-2}$. If $\mathsf v_g\ge(NM)^{-2}$, then, by \eqref{eq:budget} and for $c_\sharp$ small enough, $\Sigma'_g\le C\mathsf v_g(\sqrt{\mathsf t_S\log(NM)/N}+\mathsf t_S\log(NM)/N)\le\frac{c_{\mathrm r}}4\mathsf v_g$. If $\mathsf v_g<(NM)^{-2}$, then $\mathsf w(\mathsf v_g)\le\mathsf w((NM)^{-2})\le C(NM)^{-2}\log(NM)$, and $\Sigma'_g\le C(NM)^{-2}$, because $\mathsf t_S\log(NM)\le N$, hence at most $C\mathsf t_S/(c_{\mathrm r}NM)$, since $\mathsf t_S\ge1$ and $c_{\mathrm r}\le1$.

\emph{Step 4: uniformity.} Let $\mathcal H$ be an $(NM)^{-1}$-net of $\mathcal M_{S,L}$ for $\lVert\cdot\rVert_{\infty,Q}$, made of elements of $\mathcal M_{S,L}$. We apply Step~1 to the elements of $\mathcal H$ with $\mathsf t:=\log\mathcal N((NM)^{-1},\mathcal M_{S,L})+\log(2NM)$, which is at most $\mathsf t_S$ by Lemma~\ref{lem:covering} once $C_{\mathrm t}$ is large enough, and take a union bound; the resulting event $\Omega_{\mathrm r}$ satisfies $\mathbf P(\Omega_{\mathrm r}^c)\le(NM)^{-1}$. If $a\in\mathcal M_{S,L}$, $a'\in\mathcal H$ and $\lVert a-a'\rVert_{\infty,Q}\le(NM)^{-1}$, then $g=a-a_0$ and $g'=a'-a_0$ satisfy $|\lVert g\rVert^2-\lVert g'\rVert^2|\le2\mathcal B'(NM)^{-1}$ in $L_2(\mathbb P_M)$ and in $L_2(\widehat{\mathbb P}_{N,M})$, which the last term of the bound absorbs, because $\mathsf t_S\ge1$ and $c_{\mathrm r}\le1$.
\end{proof}

\begin{theorem}
\label{thm:population}
Let $S\ge2$, assume \eqref{eq:budget} with $c_{\mathrm r}=\frac12$, and let $\mathsf E_N$ be defined by \eqref{eq:design-term} with $c_{\mathrm r}=\frac12$. Then there is a constant $C$ such that every estimator $\widetilde a$ of Definition~\ref{def:estimator} satisfies
\begin{equation}
\label{eq:oracle-inequality}
\mathcal R(\widetilde a,a_0)\le C\Bigl(\inf_{a\in\mathcal M_{S,L}}\mathcal R(a,a_0)+\Psi^{\mathcal M_{S,L}}(\widetilde a)+\frac{S\log(NM)}{NM}+\mathsf E_N+\Delta^2\Bigr).
\end{equation}
\end{theorem}

\begin{proof}
Let $\Omega_{\mathrm r}$ be the event of Lemma~\ref{lem:ratio} with $c_{\mathrm r}=\frac12$, and put $g:=\widetilde a-a_0$. On $\Omega_{\mathrm r}$, this lemma gives $\lVert g\rVert^2_{L_2(\mathbb P_M)}\le2\lVert g\rVert^2_{L_2(\widehat{\mathbb P}_{N,M})}+2\mathsf E_N+4C\mathsf t_S/(NM)$; on $\Omega_{\mathrm r}^c$, whose probability is at most $(NM)^{-1}$, $\lVert g\rVert^2_{L_2(\mathbb P_M)}\le\mathcal B'^2$. Taking expectations gives $\mathcal R(\widetilde a,a_0)\le2\widehat{\mathcal R}_{\mathcal D_N}(\widetilde a,a_0)+2\mathsf E_N+(4C\mathsf t_S+\mathcal B'^2)/(NM)$. Under \eqref{eq:budget}, $S\le N\le NM$, so Theorem~\ref{thm:oracle-emp} applies, and inserting its bound gives
\begin{equation*}
\mathcal R(\widetilde a,a_0)\le4\inf_{a\in\mathcal M_{S,L}}\mathcal R(a,a_0)+4\Psi^{\mathcal M_{S,L}}(\widetilde a)+C\Bigl(\frac{S\log(NM)}{NM}+\Delta^2+\mathsf E_N\Bigr),
\end{equation*}
because $\mathsf t_S/(NM)$ and $\mathcal B'^2/(NM)$ are at most $CS\log(NM)/(NM)$. This is \eqref{eq:oracle-inequality}.
\end{proof}

\subsection{The remainder terms}
\label{sec:remainders}

\begin{lemma}
\label{lem:remainders}
Let $d\ge2$ and $m\ge2$, suppose that $c_\Delta N^{-\delta}\le\Delta\le C_\Delta N^{-\delta}$ for every $N\ge1$, with $\delta>0$ and $0<c_\Delta\le C_\Delta$, let $R\ge1$, and let $S=S_{NM}$, as in \eqref{eq:sparsity-level}. Fix $\epsilon_{\mathrm b}>0$ and $c_{\mathrm s}>0$. Then there are $\kappa_{\mathrm d}>0$ and an integer $N_0$, which depend in addition on $\delta$, $c_\Delta$, $C_\Delta$, $R$, $\epsilon_{\mathrm b}$ and $c_{\mathrm s}$, such that the following hold for every $N\ge N_0$.
\begin{enumerate}[(i)]
\item If $\delta<\delta^\ast$, then condition \eqref{eq:budget} holds with $c_{\mathrm r}=\frac12$.
\item If $\delta<\delta^\ast$, then, with $\mathsf E_N$ defined by \eqref{eq:design-term} for $c_{\mathrm r}=\frac12$, we have $\mathsf E_N\le N^{-\kappa_{\mathrm d}}R^{\frac2{2m+1}}\bigl(\frac{\log(NM)}{NM}\bigr)^{\frac{2m}{2m+1}}$.
\item If $\delta\ge\frac m{m+1}$, then $\Delta^2\le\epsilon_{\mathrm b}R^{\frac2{2m+1}}\bigl(\frac{\log(NM)}{NM}\bigr)^{\frac{2m}{2m+1}}$.
\item If $\delta>\frac2{d+2m-2}$, then $\Delta\le c_{\mathrm s}\bigl(\frac{\log(NM)}{NM}\bigr)^{\frac2{d+2m}}$.
\end{enumerate}
Moreover, $\frac m{m+1}>\frac2{d+2m-2}$, so that the four conditions on $\delta$ hold under an admissible scheme.
\end{lemma}

\begin{proof}
Since $M=T/\Delta$, we have $(T/C_\Delta)N^{1+\delta}\le NM\le(T/c_\Delta)N^{1+\delta}$.

\emph{(i).} The quotient $\mathsf t_S\log(NM)/N$ is of the order of $N^{(\delta-2m)/(2m+1)}$, up to logarithms, and $\delta<2m$, because $\delta^\ast\le2m$, with equality when $d=2$. Hence \eqref{eq:budget} holds for $N\ge N_0$.

\emph{(ii).} If $d=2$, then $\mathsf E_N=0$. Let $d\ge3$. Since $T$, $L'$ and $C_{\mathrm t}$ are constants, $\mathsf E_N\le C(S\log(NM)/N)^{(d+2m-2)/(d-2)}$. Since $(\delta-2m)/(2m+1)=\delta-2m(1+\delta)/(2m+1)$, this bound is of the order of $N^{-(\frac{2m(1+\delta)}{2m+1}-\delta)\frac{d+2m-2}{d-2}}$, which is smaller than the rate by a power of $N$ if and only if $(\frac{2m(1+\delta)}{2m+1}-\delta)\frac{d+2m-2}{d-2}>\frac{2m(1+\delta)}{2m+1}$, that is, $\delta<\frac{4m^2}{2m(d-1)+d-2}=\delta^\ast$.

\emph{(iii).} As $\delta\ge m/(m+1)$, $2\delta\ge2m(1+\delta)/(2m+1)$, so that $\Delta^2\le C_\Delta^2N^{-2\delta}\le C(NM)^{-\frac{2m}{2m+1}}$. Since $R\ge1$, this is at most $C(\log(NM))^{-\frac{2m}{2m+1}}$ times the rate, so the inequality holds for $N\ge N_0$, with a threshold that does not depend on $R$.

\emph{(iv).} We have $\Delta\le C_\Delta N^{-\delta}$ and $(\log(NM)/NM)^{2/(d+2m)}\ge cN^{-2(1+\delta)/(d+2m)}$ for a constant $c>0$, so the inequality holds for $N\ge N_0$ if $\delta>2(1+\delta)/(d+2m)$, that is, $\delta>2/(d+2m-2)$.

Finally, $\frac m{m+1}>\frac2{d+2m-2}$, because $m(d+2m-2)-2(m+1)\ge2m^2-2m-2>0$ for $d\ge2$ and $m\ge2$.
\end{proof}

\section{Proofs of the lower bounds}
\label{app:lower}

Throughout, Assumption~\ref{ass:initial} holds. Unless stated otherwise, constants depend only on $d$, $m$, $T$, $Q$, $b$, $C_\nu$, $r_\nu$, $\lambda$, $\Lambda$ and $L_0$, and $C$ denotes such a constant, which may change from line to line; in Appendix~\ref{sec:proof-minimax}, which uses Appendix~\ref{app:upper}, they may also depend on $c_{\mathrm{stab}}$, $\mathsf D$, $\kappa_F$, $L$ and $C_{\mathsf G}$.

\subsection{The hypotheses}
\label{sec:hypotheses}

Let $e_1$ be the first canonical basis vector of $\mathbb R^d$. For an integer $k\ge k_Q$ and $J\subset\mathcal J_k$ (Lemma~\ref{lem:prewavelets}(ii)), let $\psi_{\boldsymbol k,J}:=\sum_{i\in J}\psi_{\boldsymbol k,i}$, extended by zero outside $Q$; it lies in $C^{p-1}(\mathbb R^d)$ by the same lemma. We write $J\mathbin{\triangle}J'$ for the symmetric difference, and $\lVert\nabla g\rVert^2_{L_2(\mathbb R^d)}:=\sum_{j=1}^d\lVert\partial_jg\rVert^2_{L_2(\mathbb R^d)}$ for $g:\mathbb R^d\to\mathbb S^d$ with square-integrable first derivatives.

\begin{definition}
\label{def:hypotheses}
Put $c_{\mathrm{adm}}:=C_\psi^{-2}\min\{1,\frac\mu{128},\frac{\Lambda-\lambda}2\}$. Let $\mathsf c>0$, let $k\ge k_Q$ be an integer, and let $J\subset\mathcal J_k$ have $s$ elements. The hypothesis $a_J$ is the function $a_J:=a_\star+\mathsf c\psi_{\boldsymbol k,J}e_1e_1^\top$ on $\mathbb R^d$ (its dependence on $\mathsf c$ and $k$ is not indicated). The triple $(\mathsf c,k,J)$ is admissible if
\begin{equation}
\label{eq:hyp-conditions}
\mathsf c2^{k(d/2+m)}\le c_{\mathrm{adm}},
\qquad
(2s)^{2m+1}\mathsf c^2\le R^2,
\qquad
s\mathsf c^2\le4^{-m} .
\end{equation}
\end{definition}

As $\psi_{\boldsymbol k,J}=0$ outside $Q$, $a_J=a_\star$ outside $Q$, and $a_\varnothing=a_\star$.

\begin{lemma}
\label{lem:hypotheses}
Let $L_0\ge L^\ast$ and $R\ge R^\ast$. Then there is a constant $C_{\mathrm{hyp}}$, depending only on $d$, $m$ and $Q$, such that the following hold for all admissible triples $(\mathsf c,k,J)$ and $(\mathsf c,k,J')$, with $s:=|J|$.
\begin{enumerate}[(i)]
\item The function $a_J$ belongs to $\Sigma^m(R,L_0)$, and $\lVert a_J-a_\star\rVert_{\infty,\mathbb R^d}\le\mu/128$.
\item We have $\lVert a_J-a_{J'}\rVert^2_{L_2(Q)}\ge C_{\mathrm{hyp}}^{-1}\mathsf c^2|J\mathbin{\triangle}J'|$.
\item We have $\lVert a_J-a_\star\rVert^2_{L_2(\mathbb R^d)}+4^{-k}\lVert\nabla(a_J-a_\star)\rVert^2_{L_2(\mathbb R^d)}\le C_{\mathrm{hyp}}\mathsf c^2s$.
\end{enumerate}
\end{lemma}

\begin{lemma}
\label{lem:gv}
Let $k\ge k_Q$ and $s\ge1$ be integers such that $|\mathcal J_k|\ge175s$. Then there is a family $\mathfrak J$ of subsets of $\mathcal J_k$ with $s$ elements such that $|J\mathbin{\triangle}J'|>s/2$ for all distinct $J,J'\in\mathfrak J$, and $\log|\mathfrak J|\ge\frac s2\log(|\mathcal J_k|/s)$.
\end{lemma}

Both lemmas are proved in Appendix~\ref{app:gap}.

\subsection{The divergence between two coefficients}
\label{sec:divergence}

For $a$ satisfying \eqref{eq:ellipticity}, $p_a$ is the transition density of Lemma~\ref{lem:aronson}; put $p_\star:=p_{a_\star}$ and, for $\varsigma,t>0$ and $w\in\mathbb R^d$,
\begin{equation*}
\mu_a:=\sup_{x\in\mathbb R^d}\lVert a(x)\rVert_{\mathrm{op}}\in[\lambda,\Lambda],
\qquad
\mathfrak g_\varsigma(t,w):=(2\pi\varsigma t)^{-d/2}\exp\Bigl(-\frac{|w|^2}{2\varsigma t}\Bigr),
\end{equation*}
so that $\mu_{a_\star}=\mu$. In the rest of this subsection, $a$ satisfies \eqref{eq:ellipticity}, and $g:=a-a_\star$ has compact support.

Proposition~\ref{prop:chi-square} is proved in Appendix~\ref{app:chi-square}. If $\mathbf P_a\ll\mathbf P_{a_\star}$, put $\KL(\mathbf P_a,\mathbf P_{a_\star}):=\mathbb E_a[\log(\dd\mathbf P_a/\dd\mathbf P_{a_\star})]$.

\begin{lemma}
\label{lem:kl}
There is a constant $C_{\mathrm{KL}}$ such that, if $\lVert g\rVert_{\infty,\mathbb R^d}\le\mu/128$, then $\mathbf P_a\ll\mathbf P_{a_\star}$ and $\KL(\mathbf P_a,\mathbf P_{a_\star})\le C_{\mathrm{KL}}NM(\lVert g\rVert^2_{L_2(\mathbb R^d)}+\Delta\lVert\nabla g\rVert^2_{L_2(\mathbb R^d)})$.
\end{lemma}

\begin{proof}
Under $\mathbf P_a$, the data are $N$ independent Markov chains $(X_{t_n})_{0\le n\le M}$ with initial law $\nu$ and transition density $p_a(\Delta,\cdot,\cdot)$, so their law has the Lebesgue density
\begin{equation*}
\prod_{i=1}^Nf_\nu(x^{(i)}_0)\prod_{n<M}p_a(\Delta,x^{(i)}_n,x^{(i)}_{n+1})\qquad\text{on }(\mathbb R^d)^{N(M+1)};
\end{equation*}
 likewise under $\mathbf P_{a_\star}$, with $p_\star$. As $p_\star>0$ (Lemma~\ref{lem:aronson}(i)), $\mathbf P_a\ll\mathbf P_{a_\star}$, and the log-likelihood ratio is a sum of $NM$ terms. Conditioning each on $X^{(i)}_{t_n}$ gives
\begin{equation*}
\KL(\mathbf P_a,\mathbf P_{a_\star})=N\sum_{n=0}^{M-1}\mathbb E_a\Bigl[\int_{\mathbb R^d}p_a(\Delta,X_{t_n},y)\log\frac{p_a(\Delta,X_{t_n},y)}{p_\star(\Delta,X_{t_n},y)}\dd y\Bigr].
\end{equation*}
The Kullback--Leibler divergence is at most the $\chi^2$ divergence \cite{Tsybakov2009}, so each integral is at most $\int(p_a-p_\star)^2(\Delta,X_{t_n},y)/p_\star(\Delta,X_{t_n},y)\dd y$. By Lemma~\ref{lem:design} for $a$, the law of $X_{t_n}$ under $\mathbf P_a$ has a density bounded by $C_\infty$, so Proposition~\ref{prop:chi-square} bounds each of the $M$ terms by $C_\infty C_\chi(\lVert g\rVert^2_{L_2(\mathbb R^d)}+\Delta\lVert\nabla g\rVert^2_{L_2(\mathbb R^d)})$; hence $C_{\mathrm{KL}}:=C_\infty C_\chi$.
\end{proof}

\subsection{The lower bound}
\label{sec:lower-bound}

\begin{theorem}
\label{thm:lower}
Let Assumption~\ref{ass:initial} hold, let $d\ge2$, and let $L_0\ge L^\ast$ and $R\ge R^\ast$. Then there are constants $c_{\mathrm{low}}>0$ and $c_{\mathrm s}>0$, and an integer $\mathsf n_{\mathrm{low}}$, which depends in addition on $R$, such that, if $NM\ge \mathsf n_{\mathrm{low}}$ and $\Delta\le c_{\mathrm s}(\log(NM)/NM)^{2/(d+2m)}$, then
\begin{equation*}
\mathfrak R\bigl(\Sigma^m(R,L_0)\bigr)\ge c_{\mathrm{low}}R^{\frac2{2m+1}}\Bigl(\frac{\log(NM)}{NM}\Bigr)^{\frac{2m}{2m+1}} .
\end{equation*}
\end{theorem}

\begin{proof}
With $C_{\mathrm{KL}}$, $c_{\mathrm{adm}}$ and $C_{\mathrm{hyp}}$ as in Lemma~\ref{lem:kl}, Definition~\ref{def:hypotheses} and Lemma~\ref{lem:hypotheses}, put
\begin{gather*}
\kappa_{\mathrm{low}}:=\frac14\Bigl(\frac d{d+2m}-\frac1{2m+1}\Bigr),\\
c_{\mathrm{amp}}:=\min\Bigl\{1,\frac{\kappa_{\mathrm{low}}}{16C_{\mathrm{KL}}C_{\mathrm{hyp}}}\Bigr\},
\qquad
\mathsf c:=\Bigl(c_{\mathrm{amp}}\frac{\log(NM)}{NM}\Bigr)^{1/2};
\end{gather*}
$\kappa_{\mathrm{low}}>0$ as $d(2m+1)-(d+2m)=2m(d-1)>0$.

\emph{Step 1.} Let $k$ be the largest integer such that $\mathsf c2^{k(d/2+m)}\le c_{\mathrm{adm}}$. Then $2^{dk}\ge2^{-d}(c_{\mathrm{adm}}/\mathsf c)^{2d/(d+2m)}$ and $4^k\le(c_{\mathrm{adm}}/\mathsf c)^{4/(d+2m)}$. Put
\begin{equation*}
s:=\Bigl\lfloor\frac12\Bigl(\frac{R^2}{\mathsf c^2}\Bigr)^{\frac1{2m+1}}\Bigr\rfloor,
\qquad
c_{\mathrm s}:=\Bigl(\frac{c_{\mathrm{amp}}}{c_{\mathrm{adm}}^2}\Bigr)^{\frac2{d+2m}}.
\end{equation*} The condition on $\Delta$ and the bound on $4^k$ give $\Delta4^k\le1$. As $NM\to\infty$, $\mathsf c\to0$, $k,s\to\infty$, $s\mathsf c^2\le\frac12R^{2/(2m+1)}\mathsf c^{4m/(2m+1)}\to0$, and, if $k\ge k_Q$, Lemma~\ref{lem:prewavelets}(ii) gives 
\begin{equation*}
|\mathcal J_k|/s\ge2^{dk}/(C_\psi s)\ge C^{-1}R^{-2/(2m+1)}(NM/(c_{\mathrm{amp}}\log(NM)))^{4\kappa_{\mathrm{low}}}.
\end{equation*}
Hence there is an integer $\mathsf n_{\mathrm{low}}$, depending on $R$, such that $NM\ge\mathsf n_{\mathrm{low}}$ implies $k\ge k_Q$, $s\ge1$, $s\mathsf c^2\le4^{-m}$, $|\mathcal J_k|\ge175s$ and $\log(|\mathcal J_k|/s)\ge2\kappa_{\mathrm{low}}\log(NM)$. As $(2s)^{2m+1}\mathsf c^2\le R^2$ by the choice of $s$, every triple $(\mathsf c,k,J)$ with $J\subset\mathcal J_k$ and $|J|\in\{0,s\}$ is then admissible.

\emph{Step 2.} Let $\mathfrak J$ be the family of Lemma~\ref{lem:gv}. By Lemma~\ref{lem:hypotheses}(i), $a_J\in\Sigma^m(R,L_0)$ for $J\in\mathfrak J\cup\{\varnothing\}$. As $|J\mathbin{\triangle}J'|>s/2$ for distinct $J,J'\in\mathfrak J$ and $|J\mathbin{\triangle}\varnothing|=s$, Lemma~\ref{lem:hypotheses}(ii) gives $\lVert a_J-a_{J'}\rVert_{L_2(Q)}\ge2\mathsf r$, with $\mathsf r^2:=\mathsf c^2s/(8C_{\mathrm{hyp}})$, for distinct $J,J'\in\mathfrak J\cup\{\varnothing\}$. By Lemma~\ref{lem:hypotheses}(i), $a_J-a_\star$, which vanishes outside $Q$, satisfies the assumption of Lemma~\ref{lem:kl}; this lemma with $a=a_J$, Lemma~\ref{lem:hypotheses}(iii) and $\Delta\le4^{-k}$ give, for $J\in\mathfrak J$ (the last inequality by Lemma~\ref{lem:gv} and Step~1),
\begin{align*}
\KL(\mathbf P_{a_J},\mathbf P_{a_\star})&\le C_{\mathrm{KL}}C_{\mathrm{hyp}}NM\mathsf c^2s=C_{\mathrm{KL}}C_{\mathrm{hyp}}c_{\mathrm{amp}}s\log(NM)\\
&\le\frac{\kappa_{\mathrm{low}}}{16}s\log(NM)\le\frac1{16}\log|\mathfrak J| .
\end{align*}

\emph{Step 3.} Let $\widetilde a$ be an estimator. A value of $\widetilde a$ that is not square integrable on $Q$ is at infinite $L_2(Q)$-distance from every $a_J$, and we replace it by $a_\star$. We apply Fano's lemma \cite{Tsybakov2009} on the parameter set $L_2(Q;\mathbb S^d)$, which contains the $a_J$ and the values of $\widetilde a$, with the distance of $L_2(Q)$, $\alpha=\frac1{16}$, and $a_\star$ as first hypothesis. Its assumptions hold by Step~2, as $\mathbf P_{a_J}\ll\mathbf P_{a_\star}$ and $|\mathfrak J|\ge2$: Lemma~\ref{lem:gv} and Step~1 give $\log|\mathfrak J|\ge\frac s2\log175>\log2$. Hence
\begin{equation*}
\max_{J\in\mathfrak J\cup\{\varnothing\}}\mathbf P_{a_J}\bigl(\lVert\widetilde a-a_J\rVert_{L_2(Q)}\ge\mathsf r\bigr)\ge\frac{\sqrt2}{1+\sqrt2}\Bigl(1-\frac18-\Bigl(\frac1{8\log2}\Bigr)^{1/2}\Bigr)\ge\frac14 ,
\end{equation*}
and Markov's inequality gives $\max_J\mathbb E_{a_J}[\lVert\widetilde a-a_J\rVert^2_{L_2(Q)}]\ge\mathsf r^2/4$.

\emph{Step 4.} For $a\in\Sigma^m(R,L_0)$, Lemma~\ref{lem:design}, under $\mathbf P_a$, gives $\lVert\widetilde a-a\mathbf 1_Q\rVert^2_{L_2(\mathbb P_{a,M})}\ge c_{\mathbb P}\lVert\widetilde a-a\rVert^2_{L_2(Q)}$, so that $\mathcal R(\widetilde a,a\mathbf 1_Q)\ge c_{\mathbb P}\mathbb E_a[\lVert\widetilde a-a\rVert^2_{L_2(Q)}]$. By Step~3,
\begin{equation*}
\sup_{a\in\Sigma^m(R,L_0)}\mathcal R\bigl(\widetilde a,a\mathbf 1_Q\bigr)\ge c_{\mathbb P}\max_{J\in\mathfrak J\cup\{\varnothing\}}\mathbb E_{a_J}\bigl[\lVert\widetilde a-a_J\rVert^2_{L_2(Q)}\bigr]\ge\frac{c_{\mathbb P}}{32C_{\mathrm{hyp}}}\mathsf c^2s .
\end{equation*}
As $s\ge1$, $s\ge\frac14(R^2/\mathsf c^2)^{1/(2m+1)}$, so that 
\begin{equation*}
\mathsf c^2s\ge\frac14R^{\frac2{2m+1}}(\mathsf c^2)^{\frac{2m}{2m+1}}=\frac14c_{\mathrm{amp}}^{2m/(2m+1)}R^{\frac2{2m+1}}(\log(NM)/NM)^{\frac{2m}{2m+1}}.
\end{equation*}
The infimum over $\widetilde a$ gives the theorem, with $c_{\mathrm{low}}:=c_{\mathbb P}c_{\mathrm{amp}}^{2m/(2m+1)}/(128C_{\mathrm{hyp}})$.
\end{proof}

\subsection{The design floor}
\label{sec:floor}

In this subsection, constants depend only on $d$, $m$, $T$, $Q$, $b$, $C_\nu$, $r_\nu$, $\lambda$, $\Lambda$ and $L_0$. Let $(\bar\Omega,\bar{\mathcal F},(\bar{\mathcal F}_t)_{t\in[0,2T]},\bar{\mathbf P})$ be a filtered probability space satisfying the usual conditions and supporting an $\bar{\mathcal F}_0$-measurable random vector $\bar X_0$ with law $\nu$ and a $d$-dimensional $(\bar{\mathcal F}_t)$-Brownian motion $\bar B$ on $[0,2T]$. For $a$ satisfying \eqref{eq:ellipticity}, let $X^a$ be the strong solution of \eqref{eq:sde} on $[0,2T]$ with $\sigma=a^{1/2}$, driven by $\bar B$ and started at $\bar X_0$; by uniqueness in law (Appendix~\ref{sec:diffusion}), $X^a$ has on $[0,T]$ the law of the solution of \eqref{eq:sde} under $\mathbf P_a$. Lemma~\ref{lem:aronson}, whose proof uses $T$ only as the length of the time interval, holds on $(0,2T]$, with a constant $C'_{\mathrm A}$ depending only on $d$, $\lambda$, $\Lambda$, $L_0$, $\lVert b\rVert_{\infty,\mathbb R^d}$ and $T$, and, as in the proof of Lemma~\ref{lem:design}, $X^a_t$ has, for $0<t\le2T$, a density bounded by $C'_\infty:=C_\nu C'_{\mathrm A}(\pi C'_{\mathrm A})^{d/2}$.

\begin{lemma}
\label{lem:hitting}
Put
\begin{equation*}
\varepsilon_{\mathrm{loc}}:=\min\Bigl\{T,\frac1{4\lVert b\rVert_{\infty,\mathbb R^d}+1},\frac1{32d\Lambda}\Bigr\},
\qquad
C_{\mathrm{hit}}:=\frac{2^{d+2}T\lvert B(0,1)\rvert C'_\infty}{\varepsilon_{\mathrm{loc}}},
\end{equation*}
where $\lvert B(0,1)\rvert$ is the volume of the unit ball of $\mathbb R^d$. Let $a$ satisfy \eqref{eq:ellipticity}, let $y\in\mathbb R^d$ and $r\in(0,1]$, and let $\mathfrak t:=\inf\{t\in[0,2T]:|X^a_t-y|\le r\}$. Then $\bar{\mathbf P}(\mathfrak t\le T)\le C_{\mathrm{hit}}r^{d-2}$.
\end{lemma}

\begin{proof}
Write $X:=X^a$, $\sigma:=a^{1/2}$ and $u:=\varepsilon_{\mathrm{loc}}r^2\le T$. Let $\mathfrak t':=\mathfrak t$ on $\{\mathfrak t\le T\}$ and $\mathfrak t':=2T$ elsewhere, a stopping time, so that $\mathsf N_t:=\int_0^t\mathbf 1_{(\mathfrak t',\mathfrak t'+u]}(v)\sigma(X_v)\dd\bar B_v$, $0\le t\le2T$, is a continuous martingale. The interval $(\mathfrak t',\mathfrak t'+u]\cap[0,2T]$ is empty on $\{\mathfrak t>T\}$ and has length $u$ on $\{\mathfrak t\le T\}$, and $\lVert\sigma(X_v)\rVert_F^2=\Tr a(X_v)\le d\Lambda$, so Doob's inequality for each coordinate of $\mathsf N$ gives
\begin{equation*}
\bar{\mathbb E}\Bigl[\sup_{t\le2T}|\mathsf N_t|^2\Bigr]\le4\bar{\mathbb E}\Bigl[\int_0^{2T}\mathbf 1_{(\mathfrak t',\mathfrak t'+u]}(v)\Tr a(X_v)\dd v\Bigr]\le4d\Lambda u\bar{\mathbf P}(\mathfrak t\le T).
\end{equation*}
Let $\Omega_{\mathrm{loc}}:=\{\mathfrak t\le T\}\cap\{\sup_{t\le2T}|\mathsf N_t|<r/2\}$. By Chebyshev's inequality and the choice of $u$, $\bar{\mathbf P}(\Omega_{\mathrm{loc}})\ge(1-16d\Lambda u/r^2)\bar{\mathbf P}(\mathfrak t\le T)\ge\frac12\bar{\mathbf P}(\mathfrak t\le T)$. On $\Omega_{\mathrm{loc}}$, for $\mathfrak t\le v\le\mathfrak t+u$, $X_v-X_{\mathfrak t}=\int_{\mathfrak t}^vb(X_{v'})\dd v'+\mathsf N_v$, $u\lVert b\rVert_{\infty,\mathbb R^d}\le r^2/4\le r/4$, and $|X_{\mathfrak t}-y|\le r$ by continuity of the paths, so $|X_v-y|<r+\frac r4+\frac r2<2r$. Thus $X$ spends a time at least $u$ in $B(y,2r)$ during $[0,2T]$ on $\Omega_{\mathrm{loc}}$, and Fubini's theorem and the bound $C'_\infty$ give
\begin{equation*}
\frac u2\bar{\mathbf P}(\mathfrak t\le T)\le u\bar{\mathbf P}(\Omega_{\mathrm{loc}})\le\int_0^{2T}\bar{\mathbf P}\bigl(X_v\in B(y,2r)\bigr)\dd v\le2TC'_\infty2^d\lvert B(0,1)\rvert r^d .
\end{equation*}
Dividing by $u/2=\varepsilon_{\mathrm{loc}}r^2/2$ proves the lemma.
\end{proof}

\begin{lemma}
\label{lem:coupling}
Let $a$ and $a'$ satisfy \eqref{eq:ellipticity} and coincide outside an open ball $B(y,r)$, with $y\in\mathbb R^d$ and $r\in(0,1]$. Then the total variation distance between the laws of $\mathcal D_N$ under $\mathbf P_a$ and under $\mathbf P_{a'}$ is at most $NC_{\mathrm{hit}}r^{d-2}$. The same bound holds for the laws of the paths $(X^{(i)}_t)_{0\le t\le T}$, $1\le i\le N$.
\end{lemma}

\begin{proof}
On the product $(\Omega^\otimes,\mathcal F^\otimes,\mathbf P^\otimes)$ of $N$ copies of the space above, let $X^{(i)}$ and $X'^{(i)}$ be the solutions $X^a$ and $X^{a'}$ built on the $i$-th factor, from the same Brownian motion and initial point. The paths $X^{(i)}$ are independent and have on $[0,T]$ the law of the solution of \eqref{eq:sde} under $\mathbf P_a$, so their values on the grid have the law of $\mathcal D_N$ under $\mathbf P_a$; likewise for $X'^{(i)}$ and $\mathbf P_{a'}$. Fix $i$, put $X:=X^{(i)}$, $X':=X'^{(i)}$, $\sigma':=a'^{1/2}$, $Z:=X-X'$ and $\mathfrak t:=\inf\{t\in[0,2T]:|X_t-y|\le r\}$. For $t<\mathfrak t$, $X_t\notin B(y,r)$, so $a^{1/2}(X_t)=\sigma'(X_t)$, and, for $0\le t\le2T$,
\begin{equation*}
Z_{t\wedge\mathfrak t}=\int_0^{t\wedge\mathfrak t}\bigl(b(X_v)-b(X'_v)\bigr)\dd v+\int_0^{t\wedge\mathfrak t}\bigl(\sigma'(X_v)-\sigma'(X'_v)\bigr)\dd\bar B_v .
\end{equation*}
As $b$ and $\sigma'$ are bounded and Lipschitz (Appendix~\ref{sec:diffusion}), with constants $L_b$ and $L_{\sigma'}$, $\mathsf h(t):=\mathbb E^\otimes[\sup_{s\le t}|Z_{s\wedge\mathfrak t}|^2]$ is finite, and the Cauchy--Schwarz and Doob inequalities and Itô's isometry give $\mathsf h(t)\le(4TL_b^2+8L_{\sigma'}^2)\int_0^t\mathsf h(v)\dd v$ for $0\le t\le2T$. By Gronwall's lemma, $\mathsf h=0$, so $X=X'$ on $[0,\mathfrak t\wedge2T]$ almost surely. The two sets of paths thus coincide on $[0,T]$ on $\bigcap_{i\le N}\{\mathfrak t^{(i)}>T\}$, with $\mathfrak t^{(i)}$ the time $\mathfrak t$ of the $i$-th path, whose complement has probability at most $NC_{\mathrm{hit}}r^{d-2}$ by Lemma~\ref{lem:hitting}. For every measurable set $A$ of values of the data, the probabilities that the two sets of data lie in $A$ differ by at most the probability that they differ, which proves the lemma.
\end{proof}

\begin{proof}[Proof of Theorem~\ref{thm:floor}]
\emph{Step 1.} Put $\operatorname{diam}(Q):=(\sum_{r=1}^d(\overline q_r-\underline q_r)^2)^{1/2}$ and $r_k:=(2p+2)\operatorname{diam}(Q)2^{-k}$. Let $k\ge k_Q$ with $2^{k-2}\ge2p+3$, and let $\mathcal J^0_k$ be the set of indices of $\mathcal I_{\boldsymbol k}$ whose factors are the inner elements $\psi_p(2^{k-1}\cdot-i_r)$, $1\le r\le d$, with $1\le i_r\le2^{k-1}-2p-2$ and $i_r-1\in(2p+2)\mathbb Z$. By the proof of Lemma~\ref{lem:prewavelets}(ii), $\mathcal J^0_k\subset\mathcal J_k$. In each variable there are at least $(2^{k-1}-2p-3)/(2p+2)\ge2^k/(8p+8)$ such $i_r$, so $|\mathcal J^0_k|\ge(8p+8)^{-d}2^{dk}$. For $i\in\mathcal J^0_k$, $\supp\Psi_{\boldsymbol k,i}$ is the image under $T_Q^{-1}$ of $\prod_r[i_r2^{1-k},(i_r+2p+1)2^{1-k}]$; distinct indices of $\mathcal J^0_k$ differ by at least $2p+2$ in one coordinate, so these supports are pairwise disjoint. Each lies in the closed ball centred at its centre $y_i$ with radius $(2p+1)\operatorname{diam}(Q)2^{-k}$, hence in $B(y_i,r_k)$.

\emph{Step 2.} Let $k$ be the least integer such that $k\ge k_Q$, $2^{k-2}\ge2p+3$, $r_k\le1$ and $NC_{\mathrm{hit}}r_k^{d-2}\le\frac12$, and put $\mathsf c:=c_{\mathrm{adm}}2^{-k(d/2+m)}$ and $s:=\lfloor\frac12(R^2/\mathsf c^2)^{1/(2m+1)}\rfloor$. As $N\to\infty$, $k,s\to\infty$, $\mathsf c\to0$ and $s\mathsf c^2\le\frac12R^{2/(2m+1)}\mathsf c^{4m/(2m+1)}\to0$. Moreover, $s\le\frac12(R/c_{\mathrm{adm}})^{2/(2m+1)}2^{k(d+2m)/(2m+1)}$, and $(d+2m)/(2m+1)<d$ as $d\ge2$. Hence there is an integer $N_{\mathrm{floor}}$, depending on $R$, such that, for $N\ge N_{\mathrm{floor}}$, $k$ exceeds the least integer satisfying the first three conditions, $s\ge1$, $s\mathsf c^2\le4^{-m}$ and $s\le(8p+8)^{-d}2^{dk}$. Let $N\ge N_{\mathrm{floor}}$. By minimality of $k$, $NC_{\mathrm{hit}}r_{k-1}^{d-2}>\frac12$, that is,
\begin{equation}
\label{eq:floor-level}
2^{-k}>\bigl(4(p+1)\operatorname{diam}(Q)\bigr)^{-1}\bigl(2C_{\mathrm{hit}}N\bigr)^{-\frac1{d-2}} .
\end{equation}
Fix $\mathcal J^1\subset\mathcal J^0_k$ with $s$ elements. For $J\subset\mathcal J^1$, $(\mathsf c,k,J)$ is admissible, as $(2|J|)^{2m+1}\mathsf c^2\le(2s)^{2m+1}\mathsf c^2\le R^2$ and $|J|\mathsf c^2\le4^{-m}$, so $a_J\in\Sigma^m(R,L_0)$ by Lemma~\ref{lem:hypotheses}(i).

\emph{Step 3.} Let $J\subset\mathcal J^1$, $i\in\mathcal J^1\setminus J$ and $\mathcal Q_i:=\supp\Psi_{\boldsymbol k,i}$. As $a_{J\cup\{i\}}-a_J=\mathsf c\psi_{\boldsymbol k,i}e_1e_1^\top$ vanishes outside $\mathcal Q_i\subset B(y_i,r_k)$, Lemma~\ref{lem:coupling} and the choice of $k$ bound the total variation distance between $\mathbf P_{a_J}$ and $\mathbf P_{a_{J\cup\{i\}}}$ by $\frac12$. By Lemma~\ref{lem:prewavelets}(ii) for a single coefficient, $\lVert a_J-a_{J\cup\{i\}}\rVert^2_{L_2(\mathcal Q_i)}=\mathsf c^2\lVert\psi_{\boldsymbol k,i}\rVert^2_{L_2(Q)}\ge C_\psi^{-1}\mathsf c^2$.

\emph{Step 4 (Assouad's argument).} If $a,a'$ satisfy \eqref{eq:ellipticity}, $\mathsf f,\mathsf f'$ are densities of the laws of the data under $\mathbf P_a,\mathbf P_{a'}$ with respect to their sum, and $\mathsf L,\mathsf L'\ge0$ are measurable functions of the data with $\mathsf L+\mathsf L'\ge\mathfrak m\ge0$, then $\mathbb E_a[\mathsf L]+\mathbb E_{a'}[\mathsf L']\ge\mathfrak m\int\min\{\mathsf f,\mathsf f'\}=\mathfrak m(1-\mathrm{TV})$, with $\mathrm{TV}$ the total variation distance between the two laws. Let $\widetilde a$ be an estimator, and $\mathsf L_{J,i}:=\lVert\widetilde a-a_J\rVert^2_{L_2(\mathcal Q_i)}$ for $J\subset\mathcal J^1$, $i\in\mathcal J^1$. If $i\notin J$, then $\mathsf L_{J,i}+\mathsf L_{J\cup\{i\},i}\ge\frac12\lVert a_J-a_{J\cup\{i\}}\rVert^2_{L_2(\mathcal Q_i)}\ge\mathsf c^2/(2C_\psi)$, and Step~3 gives $\mathbb E_{a_J}[\mathsf L_{J,i}]+\mathbb E_{a_{J\cup\{i\}}}[\mathsf L_{J\cup\{i\},i}]\ge\mathsf c^2/(4C_\psi)$. The sets $\mathcal Q_i$, $i\in\mathcal J^1$, are disjoint subsets of $Q$, and each $i$ lies outside $2^{s-1}$ subsets of $\mathcal J^1$, so averaging over the $2^s$ subsets of $\mathcal J^1$ gives
\begin{equation*}
\max_{J\subset\mathcal J^1}\mathbb E_{a_J}\bigl[\lVert\widetilde a-a_J\rVert^2_{L_2(Q)}\bigr]\ge\frac1{2^s}\sum_{i\in\mathcal J^1}\sum_{J\subset\mathcal J^1\setminus\{i\}}\Bigl(\mathbb E_{a_J}\bigl[\mathsf L_{J,i}\bigr]+\mathbb E_{a_{J\cup\{i\}}}\bigl[\mathsf L_{J\cup\{i\},i}\bigr]\Bigr)\ge\frac{s\mathsf c^2}{8C_\psi}.
\end{equation*}
By the last assertion of Lemma~\ref{lem:coupling}, the same holds for estimators depending on the whole paths.

\emph{Step 5: conclusion.} As $s\ge1$, $s\ge\frac14(R^2/\mathsf c^2)^{1/(2m+1)}$, so
\begin{equation*}
s\mathsf c^2\ge\frac14R^{\frac2{2m+1}}\mathsf c^{\frac{4m}{2m+1}}=\frac14c_{\mathrm{adm}}^{\frac{4m}{2m+1}}R^{\frac2{2m+1}}2^{-k\frac{2m(d+2m)}{2m+1}},
\end{equation*}
and Step~4 and \eqref{eq:floor-level} give $\max_{J\subset\mathcal J^1}\mathbb E_{a_J}[\lVert\widetilde a-a_J\rVert^2_{L_2(Q)}]\ge c'_{\mathrm{floor}}R^{\frac2{2m+1}}N^{-\frac{2m(d+2m)}{(2m+1)(d-2)}}$, with
\begin{equation*}
c'_{\mathrm{floor}}:=\frac{c_{\mathrm{adm}}^{4m/(2m+1)}}{32C_\psi}\bigl(4(p+1)\operatorname{diam}(Q)\bigr)^{-\frac{2m(d+2m)}{2m+1}}\bigl(2C_{\mathrm{hit}}\bigr)^{-\frac{2m(d+2m)}{(2m+1)(d-2)}} .
\end{equation*}
As in Step~4 of the proof of Theorem~\ref{thm:lower}, Lemma~\ref{lem:design} gives $\mathcal R(\widetilde a,a\mathbf 1_Q)\ge c_{\mathbb P}\mathbb E_a[\lVert\widetilde a-a\rVert^2_{L_2(Q)}]$ for every $a\in\Sigma^m(R,L_0)$ and every estimator $\widetilde a$, also when $\widetilde a$ depends on the whole paths. Since every $a_J$ belongs to $\Sigma^m(R,L_0)$, the infimum over $\widetilde a$ gives \eqref{eq:floor}, with $c_{\mathrm{floor}}:=c_{\mathbb P}c'_{\mathrm{floor}}$.
\end{proof}

\paragraph{Comparison with the rate of Theorem~\ref{thm:minimax}.}
Suppose that $c_\Delta N^{-\delta}\le\Delta\le C_\Delta N^{-\delta}$ for every $N\ge1$, with $0<c_\Delta\le C_\Delta$ and $\delta>(2m+2)/(d-2)$, and put $\gamma_{\mathrm f}:=2m(d+2m)/((2m+1)(d-2))$. Then $NM\ge(T/C_\Delta)N^{1+\delta}$, and $\log(NM)\le C\log N$ with $C$ depending on $\delta$, $c_\Delta$ and $T$. As $(d+2m)/(d-2)=1+(2m+2)/(d-2)$, we have $\frac{2m(1+\delta)}{2m+1}-\gamma_{\mathrm f}=\frac{2m}{2m+1}(\delta-\frac{2m+2}{d-2})=:2\kappa_{\mathrm{floor}}>0$. Hence, for a constant $c>0$, the right-hand side of \eqref{eq:floor} satisfies
\begin{equation*}
c_{\mathrm{floor}}R^{\frac2{2m+1}}N^{-\gamma_{\mathrm f}}\ge cN^{2\kappa_{\mathrm{floor}}}(\log N)^{-\frac{2m}{2m+1}}R^{\frac2{2m+1}}\Bigl(\frac{\log(NM)}{NM}\Bigr)^{\frac{2m}{2m+1}} .
\end{equation*}
Thus the minimax risk exceeds the rate of Theorem~\ref{thm:minimax} by a power of $N$.

\subsection{Proofs of Theorem~\ref{thm:minimax}, of Proposition~\ref{prop:one-sided} and of the corollaries}
\label{sec:proof-minimax}

We write $\rho_{NM}:=R^{\frac2{2m+1}}(\log(NM)/NM)^{\frac{2m}{2m+1}}$ for the rate.

\begin{proof}[Proof of Proposition~\ref{prop:one-sided}]
Assume the hypotheses of Proposition~\ref{prop:one-sided}; in particular, $R\ge R^\ast\ge1$. As $p=m+1$, $\mathsf D\ge\mathsf D_\Psi+3$, and we use $\mathsf D$ as the depth of Appendix~\ref{sec:approximation}. Let $\kappa_F$, $L$, $C_{\mathrm{app}}$, $S_1$ be the constants of Theorem~\ref{thm:approximation}, and $c_{\mathrm{low}}$, $c_{\mathrm s}$, $\mathsf n_{\mathrm{low}}$ those of Theorem~\ref{thm:lower}. Put $\epsilon_{\mathrm b}:=c_{\mathrm{low}}/(4C_\beta^2)$, a choice used in the proof of Corollary~\ref{cor:l2}, and $S_\circ:=(NMR^2/\log(NM))^{1/(2m+1)}$, so that $S_\circ\le S_{NM}\le S_\circ+1$. Let $N_0\ge\mathsf n_{\mathrm{low}}$ be an integer such that, for $N\ge N_0$, the four assertions of Lemma~\ref{lem:remainders} hold with these $\epsilon_{\mathrm b}$ and $c_{\mathrm s}$, $S_\circ\ge1$ and $S_{NM}\ge\max\{2,S_\star,S_1\}$. Let $N\ge N_0$ and $S:=S_{NM}$.

\emph{Proof of (i).} Let $\delta>2/(d+2m-2)$. As $NM\ge N\ge\mathsf n_{\mathrm{low}}$, and as $\Delta$ satisfies the condition of Theorem~\ref{thm:lower} by Lemma~\ref{lem:remainders}(iv), this theorem gives $\mathfrak R(\Sigma^m(R,L_0))\ge c_{\mathrm{low}}\rho_{NM}$.

\emph{Proof of (ii).} Let $\delta<\delta^\ast$, and let $\widetilde a$ be an estimator with values in $\mathcal M_{S,L}$ whose expected optimization gap satisfies, for a constant $C_{\mathsf G}\ge0$,
\begin{equation}
\label{eq:gap-condition}
\sup_{a\in\Sigma^m(R,L_0)}\mathbb E_a\bigl[\mathsf G(\widetilde a)\bigr]\le C_{\mathsf G}R^{\frac2{2m+1}}\Bigl(\frac{\log(NM)}{NM}\Bigr)^{\frac{2m}{2m+1}}.
\end{equation}
Let $a\in\Sigma^m(R,L_0)$ and $\sigma\sigma^\top=a$, so $a_0=a\mathbf 1_Q$. By Lemma~\ref{lem:remainders}(i), \eqref{eq:budget} holds with $c_{\mathrm r}=\frac12$, so Theorem~\ref{thm:population} applies, and \eqref{eq:gap-condition} bounds its term $\Psi^{\mathcal M_{S,L}}(\widetilde a)=\mathbb E_a[\mathsf G(\widetilde a)]$. As $S\ge S_1$, Theorem~\ref{thm:approximation} and Lemma~\ref{lem:design} give $\inf_{a'\in\mathcal M_{S,L}}\mathcal R(a',a_0)\le\lVert a^\circ_S-a_0\rVert^2_{L_2(\mathbb P_M)}\le C_{\mathbb P}\lVert a^\circ_S-a\rVert^2_{L_2(Q)}\le C_{\mathbb P}C_{\mathrm{app}}^2R^2S^{-2m}$. As $S_\circ\le S\le2S_\circ$, $R^2S^{-2m}\le R^2S_\circ^{-2m}=\rho_{NM}$ and $S\log(NM)/(NM)\le2S_\circ\log(NM)/(NM)=2\rho_{NM}$. By Lemma~\ref{lem:remainders}(ii), $\mathsf E_N\le\rho_{NM}$. With the constant $C$ of Theorem~\ref{thm:population}, it follows that
\begin{equation}
\label{eq:upper-gap}
\mathcal R\bigl(\widetilde a,a\mathbf 1_Q\bigr)\le C\bigl(C_{\mathbb P}C_{\mathrm{app}}^2+C_{\mathsf G}+3\bigr)R^{\frac2{2m+1}}\Bigl(\frac{\log(NM)}{NM}\Bigr)^{\frac{2m}{2m+1}}+C\Delta^2 .
\end{equation}
As $S\ge S_\star$ and $L\ge\mu\sqrt d$, Lemma~\ref{lem:existence} gives a least-squares estimator $\widehat a$ over $\mathcal M_{S,L}$. Every such estimator satisfies \eqref{eq:gap-condition} with $C_{\mathsf G}=0$, so \eqref{eq:upper-gap} proves (ii).
\end{proof}

\begin{proof}[Proof of Theorem~\ref{thm:minimax}]
Assume the hypotheses of Theorem~\ref{thm:minimax}. The exponent $\delta$ of an admissible scheme satisfies $\delta<\delta^\ast$ and $\delta\ge\frac m{m+1}>\frac2{d+2m-2}$ (Lemma~\ref{lem:remainders}), so both parts of Proposition~\ref{prop:one-sided} apply, and we keep the notation of its proof. Let $N\ge N_0$. By Proposition~\ref{prop:one-sided}(i) and its proof, $\mathfrak R(\Sigma^m(R,L_0))\ge c_{\mathrm{low}}\rho_{NM}$. By Lemma~\ref{lem:remainders}(iii), $\Delta^2\le\epsilon_{\mathrm b}\rho_{NM}$, so, by \eqref{eq:upper-gap}, every estimator $\widetilde a$ with values in $\mathcal M_{S,L}$ that satisfies \eqref{eq:gap-condition} has a maximal risk at most $C(C_{\mathbb P}C_{\mathrm{app}}^2+C_{\mathsf G}+3+\epsilon_{\mathrm b})\rho_{NM}$. A least-squares estimator $\widehat a$ over $\mathcal M_{S,L}$ satisfies \eqref{eq:gap-condition} with $C_{\mathsf G}=0$, and it is one of the estimators of the infimum in \eqref{eq:minimax-risk}. Hence, with $C_{\mathrm{up}}:=C(C_{\mathbb P}C_{\mathrm{app}}^2+3+\epsilon_{\mathrm b})$,
\begin{equation*}
c_{\mathrm{low}}\rho_{NM}\le\mathfrak R\bigl(\Sigma^m(R,L_0)\bigr)\le\sup_{a\in\Sigma^m(R,L_0)}\mathcal R\bigl(\widehat a,a\mathbf 1_Q\bigr)\le C_{\mathrm{up}}\rho_{NM},
\end{equation*}
which proves the two relations of the theorem.
\end{proof}

\begin{proof}[Proof of Corollary~\ref{cor:l2}]
Let $N\ge N_0$, with $N_0$, $c_{\mathrm{low}}$ and $C_{\mathrm{up}}$ as in the proof of Theorem~\ref{thm:minimax}, let $\widetilde a$ be an estimator, and let $a\in\Sigma^m(R,L_0)$. By Lemma~\ref{lem:design} under $\mathbf P_a$,
\begin{equation*}
C_{\mathbb P}^{-1}\mathcal R\bigl(\widetilde a,a\mathbf 1_Q\bigr)\le\mathbb E_a\bigl[\lVert\widetilde a-a\rVert^2_{L_2(Q)}\bigr]\le c_{\mathbb P}^{-1}\mathcal R\bigl(\widetilde a,a\mathbf 1_Q\bigr).
\end{equation*}
Taking the supremum over $a$, for $\widetilde a=\widehat a$ and then with the infimum over $\widetilde a$, shows that the two quantities of the corollary lie between $C_{\mathbb P}^{-1}c_{\mathrm{low}}\rho_{NM}$ and $c_{\mathbb P}^{-1}C_{\mathrm{up}}\rho_{NM}$, by the last display of the proof of Theorem~\ref{thm:minimax}.
\end{proof}

\begin{proof}[Proof of Corollary~\ref{cor:drift}]
Neither $b$ nor $\nu$ enters $\mathcal M_{S,L}$. The drift enters the constants only through Lemmas~\ref{lem:aronson}, \ref{lem:moments} and~\ref{lem:gauss}, whose proofs use only $\lVert b\rVert_{\infty,\mathbb R^d}$, Lemma~\ref{lem:derivatives}, whose proof uses $\lVert b\rVert_{C^1}$, and Lemma~\ref{lem:ito-taylor}, whose constant depends on $\lVert b\rVert_{C^2}$; $\nu$ enters only through $C_\nu$ and $r_\nu$, in Lemma~\ref{lem:design}. Hence the upper bounds of Theorem~\ref{thm:minimax} hold uniformly over these drifts and laws, and a lower bound for one drift and one law bounds from below the minimax risk over all of them.
\end{proof}

\section{Analytic tools}
\label{app:analytic}

\subsection{Proof of Lemma~\ref{lem:aronson}}
\label{app:aronson}

\begin{proof}[Proof of Lemma~\ref{lem:aronson}]
With $\tilde b:=b-\frac12\nabla\cdot a$, $(\nabla\cdot a)_j:=\sum_i\partial_ia_{ij}$, we have $\mathcal L_af=\nabla\cdot(\frac12a\nabla f)+\tilde b\cdot\nabla f$ and $\mathcal L_a^*u=\nabla\cdot(\frac12a\nabla u-\tilde bu)$. Both $\partial_tw=\mathcal L_aw$ and $\partial_tu=\mathcal L_a^*u$ are in the class (H) of \cite{Aronson1968}, with ellipticity constants $\lambda/2$, $\Lambda/2$ and lower-order bounds depending only on $\lVert b\rVert_{\infty,\mathbb R^d}$, $d$, $L_0$ (the \emph{structure}).

If $a$, $b$ are $C^\infty$ with bounded derivatives of every order, $\partial_t-\mathcal L_a$ has a classical fundamental solution $\Gamma(x,t;\xi,\tau)$ with the properties (F.2)--(F.5) of \cite{Aronson1968}. For $f\in C_c^\infty(\mathbb R^d)$, $w(t,x):=\int\Gamma(x,t;\xi,0)f(\xi)\dd\xi$ is bounded, of class $C^{1,2}$ on $(0,T]\times\mathbb R^d$, solves $\partial_tw=\mathcal L_aw$, and tends to $f(y)$ as $(t,x)\to(0,y)$, by (F.2), (F.4). Itô's formula for $s\mapsto w(t-s,X_s)$ up to time $t-\epsilon$ and the exit time of a ball, as the radius tends to infinity and $\epsilon$ to zero, gives $\mathbb E_x[f(X_t)]=w(t,x)$. So $p_a(t,x,\xi):=\Gamma(x,t;\xi,0)$ is the transition density; it is continuous \cite{Aronson1968} and satisfies Chapman--Kolmogorov by (F.5). The results of \cite{Aronson1968} give (i), with a constant depending only on $T$ and the structure. By (F.3) and time homogeneity, $(s,\xi)\mapsto p_a(s,x,\xi)=\Gamma(x,t;\xi,t-s)$ is a weak solution of $\partial_su=\mathcal L_a^*u$. The parabolic distance from $(y,t)$ to the parabolic boundary of $\{\xi:\max_j|\xi_j-y_j|<r\}\times(t-4r^2,t]$ is $r\le1$, so the interior Hölder estimate \cite{Aronson1968} on this cylinder gives (ii), with $C_{\mathrm A}$, $\alpha_0$ depending only on the structure; applied to the solution $(t,x)\mapsto p_a(t,x,y)$ of $\partial_tw=\mathcal L_aw$, it gives the same Hölder bound in $x$.

In general, let $a_\varepsilon$, $b_\varepsilon$ be the convolutions of $a$, $b$ with a $C^\infty$ mollifier supported in the ball of radius $\varepsilon$: they are $C^\infty$ with bounded derivatives of every order, $a_\varepsilon$ satisfies \eqref{eq:ellipticity}, $\lVert b_\varepsilon\rVert_{C^1}\le\lVert b\rVert_{C^1}$, and $(a_\varepsilon,b_\varepsilon)\to(a,b)$ uniformly. Let $X^\varepsilon$ solve the equation with drift $b_\varepsilon$ and diffusion coefficient $a_\varepsilon^{1/2}$, with the same Brownian motion and starting point. As $A\mapsto A^{1/2}$ is Lipschitz on $\{A\in\mathbb S^d:A\succeq\lambda I_d\}$, Doob's inequality and Gronwall's lemma give $\mathbb E\sup_{s\le T}|X^\varepsilon_s-X_s|^2\to0$. For fixed $t$, the $p_{a_\varepsilon}(t,\cdot,\cdot)$ are bounded by $C_{\mathrm A}t^{-d/2}$ and, by the smooth case, equicontinuous on compact subsets of $\mathbb R^d\times\mathbb R^d$; by Arzelà--Ascoli, along some $\varepsilon_k\to0$ they converge locally uniformly to a continuous $\mathfrak p_t$. As $X^{\varepsilon_k}_t\to X_t$ in law, $\mathfrak p_t(x,\cdot)$ is a density of $X_t$; hence the whole family converges, and $p_a(t,x,y):=\mathfrak p_t(x,y)$ is a continuous transition density. (i) and (ii) pass to the limit, and so does Chapman--Kolmogorov, by dominated convergence and (i).
\end{proof}

\subsection{Proofs of the lemmas of Appendix~\ref{app:setting}}
\label{app:setting-proofs}

\begin{proof}[Proof of Lemma~\ref{lem:design}]
Put $p:=p_a$, $C:=C_{\mathrm A}$. For $t>0$, $X_t$ has the density $\mathfrak f_t(y)=\int f_\nu(x)p(t,x,y)\dd x$, and Lemma~\ref{lem:aronson}(i) gives $\mathfrak f_t(y)\le C_\nu C\int t^{-d/2}e^{-|x-y|^2/(Ct)}\dd x=C_\nu C(\pi C)^{d/2}$ for $0<t\le T$; also $\mathfrak f_0=f_\nu\le C_\nu$. With $C_\infty$ the larger bound, averaging over $n$ gives the upper bound with $C_{\mathbb P}:=C_\infty$. For the lower bound, let $y\in Q$, $\bar q:=\sup_{x\in Q}|x|$ and $B_\nu$ the ball of radius $r_\nu$ centred at $0$. For $T/2\le t\le T$ and $x\in B_\nu$, $|x-y|\le r_\nu+\bar q$, so Lemma~\ref{lem:aronson}(i) gives
\begin{equation*}
\mathfrak f_t(y)\ge C^{-1}\int_{B_\nu}f_\nu(x)t^{-d/2}e^{-C|x-y|^2/t}\dd x\ge\tfrac12C^{-1}T^{-d/2}e^{-2C(r_\nu+\bar q)^2/T}.
\end{equation*}
As $M\ge2$, at least $M/3$ indices $0\le n\le M-1$ satisfy $T/2\le t_n<T$; averaging over $n$ gives the lower bound with $c_{\mathbb P}:=\frac16C^{-1}T^{-d/2}e^{-2C(r_\nu+\bar q)^2/T}$.
\end{proof}

\begin{proof}[Proof of Lemma~\ref{lem:chart}]
\emph{Step 1.} Let $A\in\overline{\mathcal U}_{2\mathfrak d}$, the closure of $\mathcal U_{2\mathfrak d}$. By compactness of $\mathbb S^d_{\lambda,L_0}$, some $A'\in\mathbb S^d_{\lambda,L_0}$ has $\lVert A-A'\rVert_F\le2\mathfrak d$, and, by Weyl's inequality, the eigenvalues of $A$ are at least $\lambda-\lVert A-A'\rVert_{\mathrm{op}}\ge\lambda-2\mathfrak d=(\lambda+2c_{\mathrm{stab}})/3>c_{\mathrm{stab}}$. The argument preceding Proposition~\ref{prop:decoder}, with $\lambda-2\mathfrak d$ in place of $\lambda$, gives $A\in\mathcal C^+$. So the bounded closed set $\overline{\mathcal U}_{2\mathfrak d}$ is a compact subset of $\mathcal C^+$, and $\mathcal U_{\mathfrak d}\subset\mathcal C^+$.

\emph{Step 2.} Let $\mathsf p\ge0$ be $C^\infty$ on $\mathbb R^{p_d}$, with integral one and support in the ball of radius $\mathfrak d/2$ centred at $0$, and $\mathsf z(A):=\int\mathbf 1_{\mathcal U_{3\mathfrak d/2}}(A-\mathcal V(y))\mathsf p(y)\dd y$, $A\in\mathbb S^d$. As $\mathcal V$ is a linear isometry, $\mathsf z\circ\mathcal V$ is the convolution of an indicator with $\mathsf p$, so $\mathsf z$ is $C^\infty$ with values in $[0,1]$. For $|y|\le\mathfrak d/2$, $A\in\mathcal U_{\mathfrak d}$ implies $A-\mathcal V(y)\in\mathcal U_{3\mathfrak d/2}$, and $A\notin\mathcal U_{2\mathfrak d}$ implies $A-\mathcal V(y)\notin\mathcal U_{3\mathfrak d/2}$; so $\mathsf z=1$ on $\mathcal U_{\mathfrak d}$ and $\mathsf z=0$ outside $\mathcal U_{2\mathfrak d}$.

\emph{Step 3.} Put $\mathcal A^\dagger:=\mathsf z\mathcal A^{-1}$ on $\mathcal C^+$ and $\mathcal A^\dagger:=0$ on $\mathbb S^d\setminus\overline{\mathcal U}_{2\mathfrak d}$. These open sets cover $\mathbb S^d$ (Step~1), the definitions agree on the intersection (Step~2), and both are $C^\infty$ (Lemma~\ref{lem:inverse}). So $\mathcal A^\dagger$ is $C^\infty$, vanishes outside the compact $\overline{\mathcal U}_{2\mathfrak d}$, and (i) follows from Steps~1 and~2.

\emph{Step 4.} Let $A\in\mathbb S^d$, $A_0\in\mathbb S^d_{\lambda,L_0}$. If $A\in\mathcal U_{\mathfrak d}$, (i) and Lemma~\ref{lem:inverse} give $\mathcal A(\mathcal A^\dagger(A))=A$, and (ii) holds as $C_\dagger\ge1$. Otherwise $\lVert A-A_0\rVert_F\ge\mathfrak d$. The continuous map $\mathcal A\circ\mathcal A^\dagger$ equals $\mathcal A(0)$ outside $\overline{\mathcal U}_{2\mathfrak d}$, so $K:=\sup_{\mathbb S^d}\lVert\mathcal A\circ\mathcal A^\dagger\rVert_F<\infty$, and, as $\lVert A_0\rVert_F\le L_0$, $\lVert\mathcal A(\mathcal A^\dagger(A))-A_0\rVert_F\le K+L_0\le C_\dagger\lVert A-A_0\rVert_F$ for $C_\dagger:=\max\{1,(K+L_0)/\mathfrak d\}$.
\end{proof}

\begin{proof}[Proof of Lemma~\ref{lem:moments}]
Write $X_{t_n+t}-X_{t_n}=I_b+I_\sigma$, with $|I_b|\le\lVert b\rVert_{\infty,\mathbb R^d}t$ and $I_\sigma:=\int_{t_n}^{t_n+t}\sigma(X_s)\dd B_s$. The Burkholder--Davis--Gundy inequality \cite{revuz1999continuous} and $\Tr(\sigma\sigma^\top)\le d\Lambda$ give $\mathbb E[|I_\sigma|^{2q}\mid\mathcal G_n]\le C_q(d\Lambda t)^q$, and the moment bound follows by convexity, as $t\le T$. By the Dambis--Dubins--Schwarz theorem, each coordinate of $I_\sigma$ is a Brownian motion at a time at most $\Lambda t$, so the reflection principle and a union bound give $\mathbf P(|I_\sigma|\ge u\mid\mathcal G_n)\le2de^{-u^2/(2d\Lambda t)}$, $u>0$. Hence $|X_{t_n+t}-X_{t_n}|^2/t$ has a conditional exponential moment at a scale $c_X$ depending only on $d$, $\Lambda$, $\lVert b\rVert_{\infty,\mathbb R^d}$ and $T$. The argument uses neither the initial law nor the other paths, so it applies under $\mathbf P_x$.
\end{proof}

\begin{proof}[Proof of Lemma~\ref{lem:existence}]
The $\theta$ with $\lVert\theta\rVert_0\le S$ and $\lVert\theta\rVert_\infty\le F_S$ form a compact set (a finite union of boxes in coordinate subspaces), on which $\theta\mapsto\mathcal A\circ H_\theta\in C^{m-1}(Q)$ is continuous, as $\tanh$ and $\mathcal A$ are $C^\infty$. So the constraints of Definitions~\ref{def:networks} and~\ref{def:decoded-class} cut out a closed, hence compact, subset $\Theta_S$. It is not empty: the constant network equal to $h_\star$, whose only nonzero entries are those of $v^{(\mathsf D+1)}=h_\star$, has at most $d$ nonzero parameters, of modulus $|\alpha_\star|\le F_S$, as $S\ge S_\star$; as $L_0\ge L^\ast\ge\mu\sqrt d$, $a_\star\in\mathbb S^d_{\lambda,L_0}$, so Lemma~\ref{lem:chart}(i) gives $h_\star=\mathcal A^\dagger(a_\star)$ and $|h_\star|<B_H$; and $\mathcal A\circ h_\star=a_\star$ has norm $\mu\sqrt d\le L$ in $C^{m-1}(Q)$. As $(\theta,\mathcal D_N)\mapsto\mathcal Q_{\mathcal D_N}((\mathcal A\circ H_\theta)\mathbf 1_Q)$ is continuous in $\theta$ and measurable in $\mathcal D_N$, the measurable maximum theorem \cite{AliprantisBorder2006} gives a measurable minimizer $\widehat\theta$ over $\Theta_S$, and $\widehat a:=(\mathcal A\circ H_{\widehat\theta})\mathbf 1_Q$ is the required estimator.
\end{proof}

\begin{proof}[Proof of Lemma~\ref{lem:ito-taylor}]
Fix $x\in Q$, $r,s\le d$, and $f(y):=(y_r-x_r)(y_s-x_s)$, so that $t^{-1}\mathbb E_x[f(X_t)]$ is the $(r,s)$ entry of the left-hand side. Then $\mathcal Lf(y)=(\sigma\sigma^\top)_{rs}(y)+b_r(y)(y_s-x_s)+b_s(y)(y_r-x_r)$ and $\mathcal Lf(x)=(\sigma\sigma^\top)_{rs}(x)$. Since $\sigma\sigma^\top$ and $b$ are $C^2$, so is $\mathcal Lf$, and $\mathcal L^2f=\mathcal L(\sigma\sigma^\top)_{rs}+\mathcal L[b_r(\cdot)(\cdot-x)_s+b_s(\cdot)(\cdot-x)_r]$ satisfies $|\mathcal L^2f(y)|\le C(1+L_0)(1+|y-x|)$, with $C$ depending only on $d$, $\Lambda$, $\lVert b\rVert_{C^2}$: the first term involves derivatives of $\sigma\sigma^\top$ of order at most two, the second $b$, $\nabla b$, $\nabla^2b$ and $y-x$ to the first power. Dynkin's formula for $f$ and then for $\mathcal Lf$, legitimate since both grow polynomially and $X$ has moments of every order (Lemma~\ref{lem:moments}), gives $\mathbb E_x[f(X_t)]=t(\sigma\sigma^\top)_{rs}(x)+\int_0^t\int_0^v\mathbb E_x[\mathcal L^2f(X_u)]\dd u\dd v$. Dividing by $t$ gives the expansion, with $|\mathcal T_{rs}(t,x)|\le\frac12\sup_{u\le t}\mathbb E_x|\mathcal L^2f(X_u)|\le C(1+L_0)$ by Lemma~\ref{lem:moments}.
\end{proof}

\begin{proof}[Proof of Lemma~\ref{lem:regularity}]
Let $|\gamma|_1\le m-1$. Then $|\gamma|_\infty\le p-1$ and $\langle\gamma,l\rangle\le(m-1)|l|_\infty$, so Lemma~\ref{lem:structure}(ii) gives $\lVert\partial^\gamma\psi_{l,i}\rVert_{\infty,Q}\le C_\psi2^{|l|_1/2+\langle\gamma,l\rangle}\le C_\psi2^{|l|_1/2+(m-1)|l|_\infty}$. At $x\in Q$ and for fixed $l$, at most $C_\psi$ of the $\psi_{l,i}$ do not vanish, so condition (b) gives
\begin{equation*}
\sum_{(l,i)\in\mathcal S}|w_{l,i}\partial^\gamma\psi_{l,i}(x)|
\le C_\psi^2L_0\sum_{l\in\mathbb N_0^d}2^{-|l|_\infty}
\le C_\psi^2L_0\sum_{k\ge0}d(k+1)^{d-1}2^{-k},
\end{equation*}
as at most $d(k+1)^{d-1}$ multi-indices $l$ have $|l|_\infty=k$. So the series of derivatives converges uniformly on $Q$ for every $|\gamma|_1\le m-1$, $a_{\mathcal S}$ is $C^{m-1}$, and the bound holds with $C_{\mathrm{reg}}:=C_\psi^2\sum_{k\ge0}d(k+1)^{d-1}2^{-k}\ge1$.
\end{proof}

\begin{proof}[Proof of Lemma~\ref{lem:nonempty}]
$a_\star$ is constant with eigenvalues $\mu\in[\lambda,\Lambda]$, and $\lVert a_\star\rVert_{C^2}=\lVert\mu I_d\rVert_F=\mu\sqrt d\le L^\ast\le L_0$, so (a) holds. Constants belong to $V_0$ in each variable, so every entry of $a_\star$ lies in the tensor block of the level $\boldsymbol 0$, and, by uniqueness in Lemma~\ref{lem:prewavelets}(i), $w^\star_{l,i}=0$ unless $l=\boldsymbol 0$; this level carries $H_0$ indices, as $V_0$ is spanned by $p+1$ B-splines. Condition (b) at the level $\boldsymbol 0$ reads $|w^\star_{\boldsymbol 0,i}|\le L_0$, true as $L_0\ge L^\ast$. For (c), let $S\ge1$: if $S\ge H_0$, the $S$ largest coefficients include all nonzero ones and the tail vanishes; if $S<H_0$, the tail is at most $\lVert w^\star\rVert_{\ell_2}^2\le (R^\ast)^2H_0^{-2m}\le R^2S^{-2m}$.
\end{proof}

\subsection{Proofs of Lemmas~\ref{lem:structure} and~\ref{lem:prewavelets}}
\label{app:prewavelets}

\begin{proof}[Proof of Lemma~\ref{lem:structure}]
\emph{(i)} Second assertion: $N_p(y)=\frac1{p!}\sum_{j=0}^{p+1}(-1)^j\binom{p+1}j(y-j)^p_+$ and $(2^lx-k-j)^p_+=2^{lp}(x-t)^p_+$ with $t=(k+j)2^{-l}$. Substituting $(x-t)^p_+=(x-t)^p-(-1)^p(t-x)^p_+$ adds terms $(x-t)^p$ whose sum vanishes, being a finite difference of order $p+1$ of the polynomial $t\mapsto(x-t)^p$ of degree $p$. So $N_p(2^l\cdot-k)$ is a combination of $p+2$ functions $x\mapsto(t-x)^p_+$, with coefficients of modulus at most $2^{lp}2^{p+1}/p!$ and $t\in2^{-l}\mathbb Z\cap[-p2^{-l},1+p2^{-l}]\subset[-p,p+1]$; take $C_\psi\ge2^{p+1}/p!$. First assertion: for $l\ge l_p$, the inner elements are $\psi_p(2^{l-1}x-i)=\sum_{k=0}^{3p+1}d_kN_p(2^lx-2i-k)$, with the $d_k$ of \cite{Jia2006}, so they involve $3p+2$ restricted B-splines. A boundary element (a dilate $x\mapsto\psi^{\mathrm b}_\iota(2^{l-1}x)$ of a spline of degree $p$, or its reflection) lies in $V_l$ and is supported in an interval of length $(2p+1)2^{1-l}$ at an end point, so it is a combination, with coefficients independent of $l$, of the restricted $N_p(2^l\cdot-k)$ whose supports meet that interval, whose number is independent of $l$. For $l<l_p$, $\varphi_{l,i}\in V_l$, spanned by $2^l+p<2^{l_p}+p$ restricted B-splines, and these finitely many levels give finitely many functions. For $l\ge l_p$, the normalization $\lVert\varphi_{l,i}\rVert_{\infty,[0,1]}=1$ divides the coefficients by $\lVert\psi_p\rVert_\infty$ or $\lVert\psi^{\mathrm b}_\iota\rVert_\infty$, independent of $l$. So each $\varphi_{l,i}$ is a combination of at most $C_\psi$ restricted B-splines of $V_l$, with coefficients bounded independently of $l$, $i$.

\emph{(ii)} In one variable, $|\mathcal I_l|=\dim W_l=2^{l-1}$ for $l\ge1$ and $|\mathcal I_0|=p+1$, so $|\mathcal I_l|\le(p+1)2^l$, and $|\mathcal I_l|\le(p+1)^d2^{|l|_1}$ for $l\in\mathbb N_0^d$. Localization in one variable: for $l\ge l_p$, the inner elements have supports $[i2^{1-l},(i+2p+1)2^{1-l}]$, so a point of $[0,1]$ lies in at most $2p+2$ of them, plus $2p$ boundary elements; for $l<l_p$, $|\mathcal I_l|\le(p+1)2^{l_p}$. So a point of $[0,1]$ lies in the supports of at most $C_p$ functions $\varphi_{l,i}$, $i\in\mathcal I_l$, and, $\supp\Psi_{l,i}$ being the preimage under $T_Q$ of the product of the supports of the $\varphi_{l_r,i_r}$, $x\in Q$ lies in the supports of at most $C_p^d$ functions $\Psi_{l,i}$, $i\in\mathcal I_l$. Each $\varphi_{l,i}\in V_l$, a space of splines of degree $p$ with simple knots, is $C^{p-1}$ on $[0,1]$. Between two consecutive knots, $\varphi_{l,i}$ is a polynomial of degree $p$ bounded by one, so Markov's inequality bounds its derivative of order $j$ by $C_p2^{lj}$, on all of $[0,1]$ for $j\le p-1$ by continuity. As $\partial^\gamma\Psi_{l,i}(x)=\prod_r(\overline q_r-\underline q_r)^{-\gamma_r}\varphi^{(\gamma_r)}_{l_r,i_r}((T_Qx)_r)$, $\lVert\partial^\gamma\Psi_{l,i}\rVert_{\infty,Q}\le C2^{\langle\gamma,l\rangle}$ for $|\gamma|_\infty\le p-1$, with $C$ depending only on $p$, $d$, $Q$. Taking $C_\psi$ larger than all these constants proves (ii).
\end{proof}

\begin{proof}[Proof of Lemma~\ref{lem:prewavelets}]
\emph{(i)} It suffices to treat real functions and coefficients: in an orthonormal basis of $(\mathbb S^d,\langle\cdot,\cdot\rangle_F)$, the coordinates of $a$ are real functions, and $|w_{l,i}|^2$ is the sum of the squared coordinates of $w_{l,i}$. In each variable, the $W_l$ are mutually orthogonal with direct sum $L_2([0,1])$, as splines of vanishing mesh are dense. So the tensor blocks $W_{l_1}\otimes\cdots\otimes W_{l_d}$ are mutually orthogonal, span $L_2([0,1]^d)$, and are finite dimensional, with the tensor products of the univariate bases as bases; via $T_Q$, this gives existence and uniqueness of the expansion. For \eqref{eq:riesz}, orthogonality reduces the upper bound to one level $l$, where at most $C_\psi$ of the $\psi_{l,i}$ do not vanish at a given point, so $|\sum_iw_{l,i}\psi_{l,i}(x)|^2\le C_\psi\sum_i|w_{l,i}|^2\psi_{l,i}(x)^2$, and $\lVert\psi_{l,i}\rVert^2_{L_2(Q)}\le C$, as $|\psi_{l,i}|\le2^{|l|_1/2}$ on a support of volume at most $C2^{-|l|_1}$. For the lower bound, in one variable, the $2^{l/2}\varphi_{l,i}$, $i\in\mathcal I_l$, form a Riesz basis of $W_l$ with bounds independent of $l\ge l_p$ by \cite{Jia2006}, our normalization differing from that of \cite{Jia2006} by factors independent of $l$; the finitely many levels $l<l_p$ carry fixed bases of finite-dimensional spaces. By orthogonality of the $W_l$, the $2^{l/2}\varphi_{l,i}$, $l\ge0$, $i\in\mathcal I_l$, form a Riesz basis of $L_2([0,1])$, and tensor products of Riesz bases are Riesz bases.

\emph{(ii)} Let $k\ge l_p$. The inner elements $\psi_p(2^{k-1}x-i)$, $1\le i\le2^{k-1}-2p-2$, have supports $[i2^{1-k},(i+2p+1)2^{1-k}]\subset(0,1)$, and there are at least $2^{k-2}$ of them in each variable when $2^{k-2}\ge2p+2$, which fixes $k_Q$. The spline $\psi_p$ is $C^{p-1}$ on $\mathbb R$, hence so is its extension by zero. By \cite{Jia2006}, the $2^{(k-1)/2}\psi_p(2^{k-1}\cdot-i)$ satisfy a lower Riesz bound with a constant independent of $k$, and $2^{k/2}\varphi_{k,i}$ differs from them by the factor $\sqrt2/\lVert\psi_p\rVert_\infty$. Tensor products of Riesz sequences are Riesz sequences, the constants multiplying, which gives (ii).
\end{proof}

\section{Constructions of neural networks}
\label{app:networks}

The notation is that of Appendix~\ref{sec:approximation}. In the proof of a result, $C$ denotes a constant depending only on the quantities on which the constants of that result depend; its value may change from line to line. A parameter $((W^{(k)},v^{(k)}))_{1\le k\le\mathsf D'+1}$ has $\mathsf D'$ hidden layers (for $\mathsf D'=0$, it gives the affine map $x\mapsto W^{(1)}x+v^{(1)}$), and zero entries may be added to give all hidden layers the same width. Since $\tanh$ acts coordinatewise, the definition of $H_\theta$ gives two facts.

(P) Let $\theta_q=((W^{(k)}_q,v^{(k)}_q))_{k\le\mathsf D'+1}$, $1\le q\le\mathsf J$, have $\mathsf D'\ge1$ hidden layers, and let $A_q,b_q,C_q,c$ be matrices and vectors of compatible sizes. Then $x\mapsto\sum_qC_qH_{\theta_q}(A_qx+b_q)+c$ is $H_\theta$, where $\theta$ has $\mathsf D'$ hidden layers, whose widths are the sums of those of the $\theta_q$: $W^{(1)}$ and $v^{(1)}$ stack the blocks $W^{(1)}_qA_q$ and $W^{(1)}_qb_q+v^{(1)}_q$; for $2\le k\le\mathsf D'$, $W^{(k)}$ is block diagonal with blocks $W^{(k)}_q$ and $v^{(k)}$ stacks the $v^{(k)}_q$; $W^{(\mathsf D'+1)}:=(C_1W^{(\mathsf D'+1)}_1\ \cdots\ C_{\mathsf J}W^{(\mathsf D'+1)}_{\mathsf J})$ and $v^{(\mathsf D'+1)}:=\sum_qC_qv^{(\mathsf D'+1)}_q+c$. Indeed, by induction on $k\le\mathsf D'$, the $k$-th hidden layer of $H_\theta$ at $x$ concatenates those of the $H_{\theta_q}$ at $A_qx+b_q$.

(C) Let $\theta'$ and $\theta''$ have $\mathsf D'\ge0$ and $\mathsf D''\ge1$ hidden layers, the output dimension of $\theta'$ being the input dimension of $\theta''$. Substituting $H_{\theta'}(x)=W'^{(\mathsf D'+1)}z'_{\mathsf D'}(x)+v'^{(\mathsf D'+1)}$, where $z'_{\mathsf D'}$ is the last hidden layer of $H_{\theta'}$ and $z'_0(x)=x$, in the first layer of $H_{\theta''}$ shows that $H_{\theta''}\circ H_{\theta'}=H_\theta$, where $\theta$ has $\mathsf D'+\mathsf D''$ hidden layers and the layers $(W'^{(k)},v'^{(k)})_{k\le\mathsf D'}$, $(W''^{(1)}W'^{(\mathsf D'+1)},W''^{(1)}v'^{(\mathsf D'+1)}+v''^{(1)})$ and $(W''^{(k)},v''^{(k)})_{2\le k\le\mathsf D''+1}$.

\subsection{Truncated powers}
\label{app:truncated-power}

For $\upsilon\in(0,1]$ and $s\in\mathbb R$, put $\mathsf q_\upsilon(s):=\frac12(1+\tanh\frac s\upsilon)$ and $\Phi_\upsilon(s):=s^p\mathsf q_\upsilon(s)$.
\begin{lemma}
\label{lem:truncated-power}
The following hold.
\begin{enumerate}[(i)]
\item For $0\le r\le p-1$ and $|s|\le p+1$, we have $|\Phi_\upsilon^{(r)}(s)-((\cdot)^p_+)^{(r)}(s)|\le C_p\upsilon^{p-r}$.
\item Let $j\le p-1$ and $\mathfrak b\in(0,1)$. Then there is a neural network $\widetilde\Phi$ with input and output dimension $1$, $\lceil\log_2p\rceil+1$ hidden layers, at most $C_p$ nonzero parameters and weights of modulus at most $C_p(\upsilon\mathfrak b)^{-\kappa_0}$, such that $|\widetilde\Phi^{(r)}(s)-\Phi_\upsilon^{(r)}(s)|\le\mathfrak b$ for $0\le r\le j$ and $|s|\le p+1$.
\end{enumerate}
\end{lemma}

The constants $C_p$ and $\kappa_0$ depend only on $p$ and $j$.

\begin{proof}
\emph{(i).} Put $\mathsf e_\upsilon:=\mathsf q_\upsilon-\mathbf 1_{(0,\infty)}$, so $\Phi_\upsilon(s)-s^p_+=s^p\mathsf e_\upsilon(s)$. As $1-\tanh v\le2e^{-2v}$ for $v\ge0$, $|\mathsf e_\upsilon(s)|\le e^{-2|s|/\upsilon}$. By induction, every derivative of $\tanh$ is $1-\tanh^2$ times a polynomial in $\tanh$; as $1-\tanh^2v\le4e^{-2|v|}$, $|\mathsf e_\upsilon^{(q)}(s)|\le C_q\upsilon^{-q}e^{-2|s|/\upsilon}$ for $q\ge1$ and $s\ne0$. For $r\le p-1$ and $s\ne0$, Leibniz's rule gives $(s^p\mathsf e_\upsilon)^{(r)}(s)=\sum_{\iota\le r}\binom r\iota\frac{p!}{(p-\iota)!}s^{p-\iota}\mathsf e_\upsilon^{(r-\iota)}(s)$, and both sides extend continuously to $s=0$, as $(\cdot)^p_+$ is of class $C^{p-1}$. The term of index $\iota$ is at most $C_p|s|^{p-\iota}\upsilon^{-(r-\iota)}e^{-2|s|/\upsilon}\le C_p\upsilon^{p-r}$, since $v^{p-\iota}e^{-2v}$ is bounded on $[0,\infty)$.

\emph{(ii).} Let $\epsilon\in(0,1]$. The maps (a)--(c) are networks with one hidden layer, of widths $1$, $4$ and $1$ (see \cite{Deryck2021} for such constructions).
\begin{enumerate}[(a)]
\item $\mathsf i_\epsilon(x):=\epsilon^{-1}\tanh(\epsilon x)$. As $\tanh$ is odd and $\tanh'(0)=1$, Taylor's formula gives $|\mathsf i_\epsilon(x)-x|\le C\epsilon^2|x|^3$; moreover, $(\mathsf i_\epsilon-\mathrm{id})'=-\tanh^2(\epsilon\,\cdot)$ and $(\mathsf i_\epsilon-\mathrm{id})^{(r)}=\epsilon^{r-1}\tanh^{(r)}(\epsilon\,\cdot)$ for $r\ge2$. Hence $|(\mathsf i_\epsilon-\mathrm{id})^{(r)}|\le C_{r,B}\epsilon$ on $[-B,B]$ for all $r\ge0$ and $B\ge1$. Let $\mathsf i_\epsilon^{\circ k}$ be the composition of $k$ copies of $\mathsf i_\epsilon$.
\item $\mathsf m_\epsilon(u,v):=\frac14(\mathsf s_\epsilon(u+v)-\mathsf s_\epsilon(u-v))$, with weights of order $\epsilon^{-2}$, where $\mathsf s_\epsilon(x):=(\tanh(1+\epsilon x)+\tanh(1-\epsilon x)-2\tanh1)/(\epsilon^2\tanh''(1))$ satisfies $\mathsf s_\epsilon^{(r)}(x)-(x^2)^{(r)}=O(\epsilon^2)$ on bounded sets, by its expansion in even powers of $\epsilon$; so $\mathsf m_\epsilon$ approximates $(u,v)\mapsto uv$.
\item $\mathsf q_\upsilon$, with one hidden neuron of weight $\upsilon^{-1}$ and $\lVert\mathsf q_\upsilon^{(r)}\rVert_{\infty,\mathbb R}\le C_r\upsilon^{-r}$.
\end{enumerate}
For $n\ge2$, let $\Xi_n:\mathbb R^n\to\mathbb R^{\lceil n/2\rceil}$ map $u$ to $(\mathsf m_\epsilon(u_1,u_2),\dots,\mathsf m_\epsilon(u_{2\lfloor n/2\rfloor-1},u_{2\lfloor n/2\rfloor}))$, followed by $\mathsf i_\epsilon(u_n)$ if $n$ is odd, and define $E_n$ likewise, with $uv$ and $u$ in place of $\mathsf m_\epsilon(u,v)$ and $\mathsf i_\epsilon(u)$. By (a), (b) and (P), $\Xi_n$ is a network with one hidden layer of width at most $4\lfloor n/2\rfloor+1$. Put $\mathsf D_0:=\lceil\log_2p\rceil\ge2$ (as $p\ge3$), $n_0:=p$ and $n_k:=\lceil n_{k-1}/2\rceil$, so $n_{\mathsf D_0}=1$, and define $\mathsf Y_1(s):=(\Xi_{n_0}(s,\dots,s),\mathsf q_\upsilon(s))$, $\mathsf Y_k(u,w):=(\Xi_{n_{k-1}}(u),\mathsf i_\epsilon(w))$ for $2\le k\le\mathsf D_0$, $u\in\mathbb R^{n_{k-1}}$ and $w\in\mathbb R$, and $\widetilde\Phi:=\mathsf m_\epsilon\circ\mathsf Y_{\mathsf D_0}\circ\cdots\circ\mathsf Y_1$. By (P), each $\mathsf Y_k$ has one hidden layer of width at most $2p+2$, so, by (C) applied $\mathsf D_0$ times, $\widetilde\Phi$ has $\mathsf D_0+1=\lceil\log_2p\rceil+1$ hidden layers of width at most $2p+2$, hence at most $C_p$ nonzero parameters.

Let $\Pi:=\Xi_{n_{\mathsf D_0-1}}\circ\cdots\circ\Xi_{n_0}$ and $\Pi_0:=E_{n_{\mathsf D_0-1}}\circ\cdots\circ E_{n_0}$, so $\Pi_0(s,\dots,s)=s^p$, and put $U(s):=\Pi(s,\dots,s)$ and $V:=\mathsf i_\epsilon^{\circ(\mathsf D_0-1)}\circ\mathsf q_\upsilon$. Then $\widetilde\Phi(s)=\mathsf m_\epsilon(U(s),V(s))$ and, omitting the variable $s$,
\begin{equation*}
\widetilde\Phi-\Phi_\upsilon=\bigl(\mathsf m_\epsilon(U,V)-UV\bigr)+\bigl(U-s^p\bigr)V+s^p\bigl(V-\mathsf q_\upsilon\bigr).
\end{equation*}
Let $\mathfrak b'\in(0,1]$, and choose $\epsilon$ so that $\mathsf i_\epsilon$ and $\mathsf m_\epsilon$ have accuracy $\mathfrak b'$ in $C^j$ on $[-B_p,B_p]$ and $[-B_p,B_p]^2$, where $B_p\ge1$ depends only on $p$. Induction on $k$ and Faà di Bruno's formula show that, for $B_p$ large enough, the arguments of all copies of $\mathsf i_\epsilon$ and $\mathsf m_\epsilon$ lie in $[-B_p,B_p]$ when $|s|\le p+1$, and that, for $r\le j$ and $|s|\le p+1$, $|U^{(r)}(s)-(s^p)^{(r)}|\le C\mathfrak b'$, $|V^{(r)}(s)-\mathsf q_\upsilon^{(r)}(s)|\le C\mathfrak b'\upsilon^{-r}$ and $|V^{(r)}(s)|\le C\upsilon^{-r}$. Faà di Bruno's formula for the first term and Leibniz's rule for the other two give $|\widetilde\Phi^{(r)}-\Phi_\upsilon^{(r)}|\le C_{p,j}\mathfrak b'\upsilon^{-j}$ on $[-p-1,p+1]$ for $r\le j$, and $\mathfrak b':=\mathfrak b\upsilon^j/C_{p,j}$ yields the accuracy $\mathfrak b$. By (a) and (b), $\epsilon$ may be taken of order $\mathfrak b'$, and (P) and (C) only add and multiply weights in pairs, so the weights of $\widetilde\Phi$ are polynomial in $(\upsilon\mathfrak b)^{-1}$.
\end{proof}

Accuracy in $C^j$ is needed in Theorem~\ref{thm:realization}: by Lemma~\ref{lem:structure}, $\varphi_{l,i}$ combines functions $y\mapsto(t-y)^p_+$ with coefficients of order $2^{lp}$, while its $r$-th derivative is of order $2^{lr}$; only an accurate approximation of each summand preserves this cancellation.

\subsection{Proof of Theorem~\ref{thm:realization}}
\label{app:realization}

\begin{proof}[Proof of Theorem~\ref{thm:realization}]
\emph{One variable.} Let $l\ge0$, $i\in\mathcal I_l$ and $\mathfrak a'\in(0,1]$. By Lemma~\ref{lem:structure}(i), $\varphi_{l,i}=\sum_\iota c_\iota(t_\iota-\cdot)^p_+$ on $[0,1]$, with at most $C(p+2)$ terms, $|c_\iota|\le C2^{lp}$ and $t_\iota\in[-p,p+1]$, so $t_\iota-y\in[-p-1,p+1]$ for $y\in[0,1]$. Put $\widetilde\varphi_{l,i}:=\sum_\iota c_\iota\widetilde\Phi(t_\iota-\cdot)$, with $\widetilde\Phi$ given by Lemma~\ref{lem:truncated-power}(ii) for $\upsilon$ and $\mathfrak b$. By both parts of this lemma, for $r\le j\le p-1$ and $\upsilon\le1$, $\lVert\widetilde\varphi^{(r)}_{l,i}-\varphi^{(r)}_{l,i}\rVert_{\infty,[0,1]}\le C2^{lp}(\upsilon^{p-r}+\mathfrak b)\le C2^{lp}(\upsilon^{p-j}+\mathfrak b)$, which is at most $\mathfrak a'$ for $\upsilon=(\mathfrak a'2^{-lp}/2C)^{1/(p-j)}$ and $\mathfrak b=\mathfrak a'2^{-lp}/2C$. By Lemma~\ref{lem:structure}(ii), $\lVert\varphi^{(r)}_{l,i}\rVert_{\infty,[0,1]}\le C2^{lr}$, and the same bound holds for $\widetilde\varphi_{l,i}$, as $\mathfrak a'\le1$.

\emph{Tensorization.} Let $\mathfrak b''\in(0,1]$, and take $\Xi_n$ and $E_n$ as above, with $\epsilon\in(0,1]$ such that $\mathsf i_\epsilon$ and $\mathsf m_\epsilon$ have accuracy $\mathfrak b''$ in $C^j$ on $[-B,B]$ and $[-B,B]^2$, where $B\ge1$ depends only on $p$ and $d$ and is fixed below. Put $n_0:=d$, $n_k:=\lceil n_{k-1}/2\rceil$ and $\mathsf D_2:=\lceil\log_2d\rceil$, so $n_{\mathsf D_2}=1$, let $\Pi:=\Xi_{n_{\mathsf D_2-1}}\circ\cdots\circ\Xi_{n_0}$ and $\Pi_0:=E_{n_{\mathsf D_2-1}}\circ\cdots\circ E_{n_0}$, both the identity if $d=1$, and put $F(x):=(\widetilde\varphi_{l_r,i_r}((T_Qx)_r))_{r\le d}$, $G(x):=(\varphi_{l_r,i_r}((T_Qx)_r))_{r\le d}$ and $\widetilde\Psi_{l,i}:=\Pi\circ F$. Then $\Pi_0(u)=u_1\cdots u_d$, so $\Psi_{l,i}=\Pi_0\circ G$ and $\widetilde\Psi_{l,i}-\Psi_{l,i}=(\Pi-\Pi_0)\circ F+(\Pi_0\circ F-\Pi_0\circ G)$. The $r$-th coordinates of $F$ and $G$ depend only on $x_r$, through an affine map with slope depending only on $Q$; by the one-variable step, they are bounded by a constant $C_0$, their derivatives of order $k\le j$ by $C2^{kl_r}$, and those of their difference by $C\mathfrak a'$. Let $|\gamma|_1\le j$. Writing $\Pi_0\circ F-\Pi_0\circ G$ as a telescoping sum of $d$ products of functions of one variable gives $\lVert\partial^\gamma(\Pi_0\circ F-\Pi_0\circ G)\rVert_{\infty,Q}\le C\mathfrak a'2^{\langle\gamma,l\rangle}\le C\mathfrak a'2^{j|l|_1}$. Induction on $k$ and Faà di Bruno's formula show that $\Xi_{n_{k-1}}\circ\cdots\circ\Xi_{n_0}$ and $E_{n_{k-1}}\circ\cdots\circ E_{n_0}$ map $[-C_0,C_0]^d$ into $[-B,B]^{n_k}$ for $B$ large enough, depending only on $p$ and $d$, and that their derivatives of order at most $j$ differ by at most $C\mathfrak b''$ there. Faà di Bruno's formula writes $\partial^\gamma((\Pi-\Pi_0)\circ F)$ as a sum of products of a derivative of $\Pi-\Pi_0$ at $F(x)$ and of at most $j$ derivatives of coordinates of $F$, each bounded by $C2^{j|l|_1}$, so $\lVert\partial^\gamma((\Pi-\Pi_0)\circ F)\rVert_{\infty,Q}\le C\mathfrak b''2^{j^2|l|_1}$. The choice $\mathfrak a'=\mathfrak b''=\mathfrak a2^{-j^2|l|_1}/2C$ gives the accuracy $\mathfrak a$.

\emph{Size.} For $r\le d$, the one-variable step for $(l_r,i_r)$ gives coefficients $c_{r,\iota}$ and points $t_{r,\iota}$, with at most $C(p+2)$ indices $\iota$, and a network $\widetilde\Phi_r$ of Lemma~\ref{lem:truncated-power}(ii) with $\widetilde\varphi_{l_r,i_r}=\sum_\iota c_{r,\iota}\widetilde\Phi_r(t_{r,\iota}-\cdot)$. As the construction of this lemma depends on $\upsilon$ and $\mathfrak b$ only through the weights, $\widetilde\Phi_r=H_{\vartheta_r}$, where $\vartheta_r$ has $\mathsf D_1:=\lceil\log_2p\rceil+1$ hidden layers of a width $w_p$ depending only on $p$. As $(T_Qx)_r=\mathfrak u_r(x_r-\underline q_r)$ with $\mathfrak u_r:=1/(\overline q_r-\underline q_r)$, $F(x)=\sum_{r,\iota}c_{r,\iota}e_rH_{\vartheta_r}(-\mathfrak u_re_r^\top x+t_{r,\iota}+\mathfrak u_r\underline q_r)$, with $e_r$ the $r$-th canonical basis vector of $\mathbb R^d$. By (P) over the at most $C(p+2)d$ pairs $(r,\iota)$, with $A=-\mathfrak u_re_r^\top$, $b=t_{r,\iota}+\mathfrak u_r\underline q_r$ and $C=c_{r,\iota}e_r$, $F=H_{\theta_{\mathrm f}}$, where $\theta_{\mathrm f}$ has $\mathsf D_1$ hidden layers of width at most $C(p+2)dw_p$. By (P), each $\Xi_n$ with $n\le d$ has one hidden layer of width at most $4\lfloor n/2\rfloor+1\le4d$, so, by (C) applied $\mathsf D_2$ times, $\widetilde\Psi_{l,i}=\Xi_{n_{\mathsf D_2-1}}\circ\cdots\circ\Xi_{n_0}\circ H_{\theta_{\mathrm f}}=H_\theta$, where $\theta$ has $\mathsf D_1+\mathsf D_2=\mathsf D_\Psi$ hidden layers, width at most $w:=\max\{C(p+2)dw_p,4d\}$ and at most $(\mathsf D_\Psi+2)(w+d+2)w$ entries, two numbers that depend only on $p$ and $d$. Finally, by the formulas in (P) and (C), each weight of $\theta$ is a sum of at most $C$ products of at most three factors among the numbers $1$, $\mathfrak u_r$, $t_{r,\iota}+\mathfrak u_r\underline q_r$ and $c_{r,\iota}$ and the weights of $\widetilde\Phi_r$, $\mathsf i_\epsilon$ and $\mathsf m_\epsilon$, which are polynomial in $\upsilon^{-1}$, $\mathfrak b^{-1}$ and $\mathfrak b''^{-1}$, hence in $2^{|l|_1}/\mathfrak a$. So all weights of $\widetilde\Psi_{l,i}$ are polynomial in $2^{|l|_1}/\mathfrak a$.
\end{proof}

\subsection{Proof of Lemma~\ref{lem:chart-network}}
\label{app:chart-network}

\begin{proof}[Proof of Lemma~\ref{lem:chart-network}]
\emph{Step 1: network for $\mathcal A^\dagger\circ\mathcal V$.} Put $\mathsf B:=[-B',B']^{p_d}$, $\mathfrak s:=(d+2m)(p_d+1)+m$ and $T_{\mathsf B}(y):=(y+B'\mathbf 1)/(2B')$, with $\mathbf 1:=(1,\dots,1)\in\mathbb R^{p_d}$, so $T_{\mathsf B}(\mathsf B)=[0,1]^{p_d}$. By Lemma~\ref{lem:chart}, the coordinates $f_1,\dots,f_{p_d}$ of $\mathcal A^\dagger\circ\mathcal V\circ T_{\mathsf B}^{-1}$ are of class $C^\infty$ on $\mathbb R^{p_d}$, with $C^{\mathfrak s}([0,1]^{p_d})$-norms at most $C$. Let $j\le p_d$. By \cite{Deryck2021}, applied to $f_j$ in dimension $p_d$ with smoothness $\mathfrak s$ and with the factor multiplying its error bounds equal to two, for every integer $\mathfrak q$ above a threshold depending only on $p_d$, there is a network $\widehat f_{j,\mathfrak q}$ with two hidden layers of widths at most $C\mathfrak q$ and $C\mathfrak q^{p_d}$ and weights of modulus at most $C\mathfrak q^{\kappa'}$, $\kappa'$ depending only on $p_d$ and $\mathfrak s$, such that, for $|\gamma|_1\le m-1$,
\begin{equation*}
\bigl\lVert\partial^\gamma(\widehat f_{j,\mathfrak q}-f_j)\bigr\rVert_{\infty,[0,1]^{p_d}}\le C(1+\log\mathfrak q)^{|\gamma|_1}\mathfrak q^{-(\mathfrak s-|\gamma|_1)}\le C\mathfrak q^{-(\mathfrak s-m)}.
\end{equation*}
As $B'\ge1$, the derivatives of order at most $m-1$ of $\widehat f_{j,\mathfrak q}\circ T_{\mathsf B}$ and of $(\mathcal A^\dagger\circ\mathcal V)_j$ differ by at most $C\mathfrak q^{-(\mathfrak s-m)}$ on $\mathsf B$. By (P), with $A_j:=(2B')^{-1}I_{p_d}$, $b_j:=\frac12\mathbf 1$ and $C_j$ the $j$-th canonical basis vector of $\mathbb R^{p_d}$, $\mathsf N_{\mathfrak q}:=(\widehat f_{j,\mathfrak q}\circ T_{\mathsf B})_{j\le p_d}$ is a network with two hidden layers and input and output dimension $p_d$, with widths at most $C\mathfrak q^{p_d}$ and at most $C\mathfrak q^{p_d+1}$ nonzero parameters, of modulus at most $C\mathfrak q^{\kappa'}$. Given $\varepsilon\in(0,1]$, let $\mathfrak q$ be the least such integer with $C\mathfrak q^{-(\mathfrak s-m)}\le\varepsilon$, and put $\mathsf N:=\mathsf N_{\mathfrak q}$. As $\mathfrak q\le C\varepsilon^{-1/(\mathfrak s-m)}$ and $\mathfrak s-m=(d+2m)(p_d+1)$, $\mathsf N$ has widths and a number of nonzero parameters at most $C\varepsilon^{-1/(d+2m)}$, weights of modulus at most $C\varepsilon^{-\kappa'/(\mathfrak s-m)}$, and
\begin{equation}
\label{eq:chart-net}
\bigl\lVert\partial^\gamma\bigl(\mathsf N-\mathcal A^\dagger\circ\mathcal V\bigr)\bigr\rVert_{\infty,\mathsf B}\le\varepsilon
\qquad\text{for }|\gamma|_1\le m-1 .
\end{equation}

\emph{Step 2: identity layers.} Applied coordinatewise on $\mathbb R^{p_d}$, the map $\mathsf i_\varepsilon$ of (a) in the proof of Lemma~\ref{lem:truncated-power}(ii), with $\epsilon=\varepsilon$, is the network with one hidden layer of width $p_d$ and parameter $((\varepsilon I_{p_d},0),(\varepsilon^{-1}I_{p_d},0))$. By (a), $\lVert\partial^\gamma(\mathsf i_\varepsilon-\mathrm{id})\rVert_{\infty,\mathsf B}\le C\varepsilon$ for $|\gamma|_1\le m-1$, and, as $|\tanh u|\le|u|$, $\mathsf i_\varepsilon$ and $\mathsf i_\varepsilon^{\circ k}$ map $\mathsf B$ into $\mathsf B$. As $\mathsf i_\varepsilon^{\circ k}-\mathrm{id}=(\mathsf i_\varepsilon-\mathrm{id})\circ\mathsf i_\varepsilon^{\circ(k-1)}+(\mathsf i_\varepsilon^{\circ(k-1)}-\mathrm{id})$, induction on $k$ and Faà di Bruno's formula give $\lVert\partial^\gamma(\mathsf i_\varepsilon^{\circ\mathsf D_{\mathrm{id}}}-\mathrm{id})\rVert_{\infty,\mathsf B}\le C\varepsilon$ for $|\gamma|_1\le m-1$.

\emph{Step 3: composition.} Put $H:=\mathsf N\circ\mathsf i_\varepsilon^{\circ\mathsf D_{\mathrm{id}}}\circ G$, and let $(W_G,v_G)$ be the output layer of $G$ and $(W_{\mathsf N},v_{\mathsf N})$ the first layer of $\mathsf N$. By (C), applied successively to $G$, the $\mathsf D_{\mathrm{id}}$ copies of $\mathsf i_\varepsilon$ and $\mathsf N$, $H$ is a network with $\mathsf D'+\mathsf D_{\mathrm{id}}+2$ hidden layers, whose layers are the first $\mathsf D'$ layers of $G$, then $(\varepsilon W_G,\varepsilon v_G)$, $(I_{p_d},0)$ repeated $\mathsf D_{\mathrm{id}}-1$ times and $(\varepsilon^{-1}W_{\mathsf N},v_{\mathsf N})$, then the last two layers of $\mathsf N$. As $\varepsilon W_G$, $\varepsilon^{-1}W_{\mathsf N}$, $\varepsilon v_G$ and $v_{\mathsf N}$ have the supports of $W_G$, $W_{\mathsf N}$, $v_G$ and $v_{\mathsf N}$, $H$ has at most $S'+(\mathsf D_{\mathrm{id}}-1)p_d+C\varepsilon^{-1/(d+2m)}$ nonzero parameters. Its widths are those of $G$, $p_d$ and those of $\mathsf N$; as $\varepsilon\le1$, its weights have modulus at most $\max\{F',1,C\varepsilon^{-1-\kappa'/(\mathfrak s-m)}\}$.

Let $x\in Q$. As $\lVert G\rVert_{\infty,Q}\le B'$, $G(x)$ and $\mathsf i_\varepsilon^{\circ\mathsf D_{\mathrm{id}}}(G(x))$ lie in $\mathsf B$, and \eqref{eq:chart-net} gives $|H(x)|\le|\mathcal A^\dagger(\mathcal V(\mathsf i_\varepsilon^{\circ\mathsf D_{\mathrm{id}}}(G(x))))|+\varepsilon\le B_H$. Finally,
\begin{equation*}
H-\mathcal A^\dagger\circ\mathcal V\circ G=\bigl(\mathsf N-\mathcal A^\dagger\circ\mathcal V\bigr)\circ\mathsf i_\varepsilon^{\circ\mathsf D_{\mathrm{id}}}\circ G+\bigl(\mathcal A^\dagger\circ\mathcal V\circ\mathsf i_\varepsilon^{\circ\mathsf D_{\mathrm{id}}}-\mathcal A^\dagger\circ\mathcal V\bigr)\circ G .
\end{equation*}
By Faà di Bruno's formula, a derivative of order at most $m-1$ of each term is a sum of products of a derivative of the outer map at a point of $\mathsf B$ and of derivatives of the inner maps. On $Q$, the derivatives of $G$ of order at most $m-1$ are bounded by $B'$. On $\mathsf B$, those of $\mathsf i_\varepsilon^{\circ\mathsf D_{\mathrm{id}}}$ are bounded by Step~2, those of $\mathcal A^\dagger\circ\mathcal V$ by Lemma~\ref{lem:chart}, those of $\mathsf N-\mathcal A^\dagger\circ\mathcal V$ by $\varepsilon$, by \eqref{eq:chart-net}, and those of $\mathcal A^\dagger\circ\mathcal V\circ\mathsf i_\varepsilon^{\circ\mathsf D_{\mathrm{id}}}-\mathcal A^\dagger\circ\mathcal V$ by $C\varepsilon$, by Step~2 and the mean value inequality on the convex set $\mathsf B$. The lemma follows, with $\kappa_2:=1+\kappa'/(\mathfrak s-m)$ and $C_{\mathrm{ch}}$ the largest of $p_d$ and of the constants $C$ above.
\end{proof}

\subsection{Proof of Theorem~\ref{thm:approximation}}
\label{app:approximation}

\begin{proof}[Proof of Theorem~\ref{thm:approximation}]
Let $a\in\Sigma^m(R,L_0)$ have coefficients $w_{l,i}\in\mathbb S^d$, and let $C_{\mathrm{blk}}\ge p_d$ be the constant of Theorem~\ref{thm:realization} with $j=m-1$, enlarged if necessary. Put $C_{\mathrm{net}}:=(p_d+2)C_{\mathrm{blk}}$, $S_0:=\lfloor S/(2C_{\mathrm{net}})\rfloor$ and $B':=C_{\mathrm{reg}}L_0+1$, and let $C_{\mathrm{ch}}$ and $\kappa_2$ be the constants of Lemma~\ref{lem:chart-network} for this $B'$ and for $\mathsf D_{\mathrm{id}}=\mathsf D-\mathsf D_\Psi-2$.

\emph{Step 1: truncation.} By Lemma~\ref{lem:structure}(ii) and condition (b),
\begin{equation*}
\begin{aligned}
\sum_{|l|_\infty>k}\sum_i|w_{l,i}|^2&\le C_\psi L_0^2\sum_{|l|_\infty>k}2^{-2m|l|_\infty}\le C_\psi L_0^2\sum_{k'>k}d(k'+1)^{d-1}2^{-2mk'}\\
&\le CL_0^2(k+1)^{d-1}2^{-2mk},
\end{aligned}
\end{equation*}
because at most $d(k'+1)^{d-1}$ multi-indices $l$ satisfy $|l|_\infty=k'$. Let $k_S$ be the least integer for which the right-hand side is at most $R^2S_0^{-2m}$. Then $2^{k_S}\le C(L_0/R)^{1/m}S_0(\log S_0)^{(d-1)/(2m)}$, so $2^{|l|_1}\le S^{2d}$ whenever $|l|_\infty\le k_S$ and $S\ge S_1$, for an integer $S_1$ that depends on $R$. We also take $S_1\ge\max\{S_\star,4C_{\mathrm{net}}\}$, so that $S_0\ge2$ and $S_0\ge S/(4C_{\mathrm{net}})$.

\emph{Step 2: selection.} Let $\mathcal S'$ index the $S_0$ largest norms $|w_{l,i}|$, $\mathcal S:=\mathcal S'\cap\{(l,i):|l|_\infty\le k_S\}$ and $a_{\mathcal S}:=\sum_{(l,i)\in\mathcal S}w_{l,i}\psi_{l,i}$. By \eqref{eq:riesz}, condition (c) and Step~1,
\begin{equation*}
\lVert a-a_{\mathcal S}\rVert^2_{L_2(Q)}\le C_\psi\Bigl(\sum_{k>S_0}|w|^2_{(k)}+\sum_{|l|_\infty>k_S}\sum_i|w_{l,i}|^2\Bigr)\le2C_\psi R^2S_0^{-2m}.
\end{equation*}

\emph{Step 3: a sparse network.} With $j=m-1$ and $\mathfrak a:=(R/L_0)S^{-m-1}$, let $\widetilde\Psi_{l,i}$ be the networks of Theorem~\ref{thm:realization}, put $c_{l,i}:=2^{|l|_1/2}\mathcal V^{-1}(w_{l,i})\in\mathbb R^{p_d}$ and $G:=\sum_{(l,i)\in\mathcal S}c_{l,i}\widetilde\Psi_{l,i}$. As $\mathcal V$ is a linear isometry, condition (b) gives $|c_{l,i}|=2^{|l|_1/2}|w_{l,i}|\le L_0$, and $\mathcal S$ has at most $S_0\le S$ elements, so, for $|\gamma|_1\le m-1$,
\begin{equation}
\label{eq:sparse-error}
\lVert\partial^\gamma(\mathcal V\circ G-a_{\mathcal S})\rVert_{\infty,Q}\le S_0L_0\mathfrak a\le RS^{-m}.
\end{equation}
Adding zero entries, each $\widetilde\Psi_{l,i}$ has $\mathsf D_\Psi$ hidden layers of width $C_{\mathrm{blk}}$. By (P), with $A=I_d$, $b=0$, $C=c_{l,i}$ and $c=0$, $G$ is a network with output dimension $p_d$ and $\mathsf D_\Psi$ hidden layers of width at most $C_{\mathrm{blk}}S_0\le S$, with at most $(p_d+1)C_{\mathrm{blk}}S_0+p_d\le C_{\mathrm{net}}S_0\le S/2$ nonzero parameters. Put $\mathfrak W_S:=C_{\mathrm{blk}}(L_0S^{2d+m+1}/R)^{\kappa_1}$. The hidden weights of $G$ are those of the $\widetilde\Psi_{l,i}$, of modulus at most $\mathfrak W_S$ as $2^{|l|_1}\le S^{2d}$; its output weights are coordinates of the $c_{l,i}$ times output weights of the $\widetilde\Psi_{l,i}$, and its output shift vector is a sum of at most $S_0$ such terms. So all its weights have modulus at most $S_0L_0\mathfrak W_S$. By Lemma~\ref{lem:regularity} and \eqref{eq:sparse-error}, $\lVert G\rVert_{C^{m-1}(Q)}\le C_{\mathrm{reg}}L_0+1=B'$ as soon as $RS^{-m}\le1$, which holds for $S\ge S_1$.

\emph{Step 4: chart.} Put $\varepsilon:=RS^{-m}\le1$. Lemma~\ref{lem:chart-network}, applied to $G$ with $\mathsf D'=\mathsf D_\Psi$, gives a network $H$ with $\mathsf D=\mathsf D_\Psi+\mathsf D_{\mathrm{id}}+2$ hidden layers, of widths at most $\max\{C_{\mathrm{blk}}S_0,C_{\mathrm{ch}}\varepsilon^{-1/(d+2m)}\}$, with at most $C_{\mathrm{net}}S_0+C_{\mathrm{ch}}\varepsilon^{-1/(d+2m)}$ nonzero parameters, of modulus at most $\max\{S_0L_0\mathfrak W_S,C_{\mathrm{ch}}\varepsilon^{-\kappa_2}\}$, such that $\lVert H\rVert_{\infty,Q}\le B_H$ and
\begin{equation}
\label{eq:chart-error}
\bigl\lVert\partial^\gamma\bigl(H-\mathcal A^\dagger\circ\mathcal V\circ G\bigr)\bigr\rVert_{\infty,Q}\le C_{\mathrm{ch}}RS^{-m}
\qquad\text{for }|\gamma|_1\le m-1 .
\end{equation}
As $R\ge R^\ast\ge1$ and $m<d+2m$, $C_{\mathrm{ch}}\varepsilon^{-1/(d+2m)}=C_{\mathrm{ch}}(S^m/R)^{1/(d+2m)}\le S/2$ for $S\ge S_1$. With $\kappa_F:=2+\kappa_1(2d+m+1)+(d+2m)\kappa_2$, which depends only on $d$, $m$ and $Q$, $S_0L_0\mathfrak W_S$ and $C_{\mathrm{ch}}\varepsilon^{-\kappa_2}$ are at most $S^{\kappa_F}$ for $S\ge S_1$, so $H\in\mathcal F_S$ after the addition of zero entries.

\emph{Step 5: the error.} Put $a^\circ_S:=(\mathcal A\circ H)\mathbf 1_Q$, and let $L_{\mathcal A}(B_H)$ be the constant of Proposition~\ref{prop:decoder} for the cube $[-B_H,B_H]^{p_d}$. Let $x\in Q$ and $A_x:=\mathcal V(G(x))$. The points $H(x)$ and $\mathcal A^\dagger(A_x)$ lie in this cube, and $a(x)\in\mathbb S^d_{\lambda,L_0}$ by condition (a). Proposition~\ref{prop:decoder}, \eqref{eq:chart-error} with $\gamma=0$ and Lemma~\ref{lem:chart}(ii) give
\begin{equation*}
\begin{aligned}
\lVert a^\circ_S(x)-a(x)\rVert_F&\le\bigl\lVert\mathcal A(H(x))-\mathcal A\bigl(\mathcal A^\dagger(A_x)\bigr)\bigr\rVert_F+\bigl\lVert\mathcal A\bigl(\mathcal A^\dagger(A_x)\bigr)-a(x)\bigr\rVert_F\\
&\le L_{\mathcal A}(B_H)C_{\mathrm{ch}}RS^{-m}+C_\dagger\lVert A_x-a(x)\rVert_F .
\end{aligned}
\end{equation*}
By \eqref{eq:sparse-error} with $\gamma=0$, Step~2 and $S_0\ge S/(4C_{\mathrm{net}})$,
\begin{equation*}
\lVert\mathcal V\circ G-a\rVert_{L_2(Q)}\le|Q|^{1/2}RS^{-m}+(2C_\psi)^{1/2}RS_0^{-m}\le\bigl(|Q|^{1/2}+(2C_\psi)^{1/2}(4C_{\mathrm{net}})^m\bigr)RS^{-m}.
\end{equation*}
The last two displays give the claim with 
\begin{equation*}
C_{\mathrm{app}}:=|Q|^{1/2}L_{\mathcal A}(B_H)C_{\mathrm{ch}}+C_\dagger(|Q|^{1/2}+(2C_\psi)^{1/2}(4C_{\mathrm{net}})^m).
\end{equation*}
Finally, by \eqref{eq:chart-error}, Lemma~\ref{lem:chart} and Faà di Bruno's formula, the derivatives of $H$ of order at most $m-1$ are bounded on $Q$; as those of $\mathcal A$ are bounded on $[-B_H,B_H]^{p_d}$, Faà di Bruno's formula bounds $\lVert\mathcal A\circ H\rVert_{C^{m-1}(Q)}$ by a constant $L_{\mathrm{app}}$ depending only on $d$, $m$, $Q$, $\lambda$, $c_{\mathrm{stab}}$, $L_0$ and $\mathsf D$. With $L:=\max\{L_{\mathrm{app}},\mu\sqrt d\}$, $\mathcal M_{S,L}$ also contains $a_\star\mathbf 1_Q$, and $a^\circ_S\in\mathcal M_{S,L}$.
\end{proof}

\subsection{Proof of Lemma~\ref{lem:covering}}
\label{app:covering}

\begin{proof}[Proof of Lemma~\ref{lem:covering}]
\emph{Step 1: Lipschitz bound.} Let $F\ge1$, and let $\theta$ and $\theta'$ be parameters with entries of modulus at most $F$; primes denote the weight matrices, shift vectors and layers of $\theta'$, and $z_{\mathsf D+1}:=H_\theta$, $z'_{\mathsf D+1}:=H_{\theta'}$. Put $\mathcal W:=\max\{S,d,p_d\}$, $\bar x_Q:=\max\{1,\sup_{x\in Q}|x|_\infty\}$, where $|x|_\infty$ is the largest modulus of a coordinate of $x$, and $L_F:=\bar x_Q(1+\mathcal WF)^{\mathsf D+1}$. Let $x\in Q$, $1\le j\le\mathsf D+1$ and $z_j:=z_j(x)$. Each row of $W^{(j)}$ has at most $\mathcal W$ entries, and $|z_{j-1}|_\infty\le\bar x_Q$, as $z_0=x$ and $|\tanh|\le1$. As $\tanh$ is $1$-Lipschitz and the output layer has no activation, $|z_j-z'_j|_\infty\le|(W^{(j)}-W'^{(j)})z_{j-1}|_\infty+|W'^{(j)}(z_{j-1}-z'_{j-1})|_\infty+|v^{(j)}-v'^{(j)}|_\infty\le(\mathcal W\bar x_Q+1)\lVert\theta-\theta'\rVert_\infty+\mathcal WF|z_{j-1}-z'_{j-1}|_\infty$. As $z_0=z'_0$ and $\mathcal W\bar x_Q+1\le\bar x_Q(1+\mathcal WF)$, induction on $j$ gives $|H_\theta(x)-H_{\theta'}(x)|_\infty\le\bar x_Q(1+\mathcal WF)\sum_{k=0}^{\mathsf D}(\mathcal WF)^k\lVert\theta-\theta'\rVert_\infty\le L_F\lVert\theta-\theta'\rVert_\infty$.

\emph{Step 2: a net of a larger set.} A parameter has $\mathsf P_S:=Sd+(\mathsf D-1)S^2+\mathsf DS+p_dS+p_d\le(\mathsf D+2)(S+d+p_d+1)S$ entries. Put $F:=F_S$ and $\varepsilon':=\varepsilon/(2\sqrt{p_d}L_{\mathcal A}L_F)$, where $L_{\mathcal A}:=\max\{1,L_{\mathcal A}(B_H+1)\}$ and $L_{\mathcal A}(B_H+1)$ is the constant of Proposition~\ref{prop:decoder} for the cube $[-B_H-1,B_H+1]^{p_d}$. Let $\Gamma$ consist of the projections onto $[-F,F]$ of the points $-F+(2k-1)\varepsilon'$, $1\le k\le\lceil F/\varepsilon'\rceil$. Every point of $[-F,F]$ lies within $\varepsilon'$ of $\Gamma$, and $|\Gamma|\le2F/\varepsilon'$, as $\varepsilon'\le1\le F$. For a set $I$ of $S$ entries, let $G_I$ be the set of parameters vanishing outside $I$ with entries in $\Gamma$ on $I$, and $G:=\bigcup_IG_I$. Then
\begin{equation*}
|G|\le\binom{\mathsf P_S}S\Bigl(\frac{2F}{\varepsilon'}\Bigr)^S\le\Bigl(\frac{e\mathsf P_S}S\Bigr)^S\Bigl(\frac{4\sqrt{p_d}F_SL_{\mathcal A}L_F}\varepsilon\Bigr)^S .
\end{equation*}
Let $H_\theta\in\mathcal F_S$. The support of $\theta$ lies in a set $I$ of $S$ entries, so some $\theta'\in G_I$ satisfies $\lVert\theta-\theta'\rVert_\infty\le\varepsilon'$. By Step~1, for $x\in Q$, $|H_\theta(x)-H_{\theta'}(x)|\le\sqrt{p_d}|H_\theta(x)-H_{\theta'}(x)|_\infty\le\sqrt{p_d}L_F\varepsilon'=\varepsilon/(2L_{\mathcal A})\le\frac12$. As $\lVert H_\theta\rVert_{\infty,Q}\le B_H$, $H_\theta(x)$ and $H_{\theta'}(x)$ lie in $[-B_H-1,B_H+1]^{p_d}$, and Proposition~\ref{prop:decoder} gives $\lVert(\mathcal A\circ H_\theta)\mathbf 1_Q-(\mathcal A\circ H_{\theta'})\mathbf 1_Q\rVert_{\infty,Q}\le\varepsilon/2$.

\emph{Step 3: a net in $\mathcal M_{S,L}$.} For $\theta'\in G$, put $f_{\theta'}:=(\mathcal A\circ H_{\theta'})\mathbf 1_Q$, let $G'$ be the set of the $\theta'\in G$ such that $\lVert a-f_{\theta'}\rVert_{\infty,Q}\le\varepsilon/2$ for some $a\in\mathcal M_{S,L}$, and choose such an $a=:a_{\theta'}$ for each $\theta'\in G'$. By Definition~\ref{def:decoded-class}, every $a\in\mathcal M_{S,L}$ is $(\mathcal A\circ H_\theta)\mathbf 1_Q$ for some $H_\theta\in\mathcal F_S$, so Step~2 gives $\theta'\in G$ with $\lVert a-f_{\theta'}\rVert_{\infty,Q}\le\varepsilon/2$; then $\theta'\in G'$ and $\lVert a-a_{\theta'}\rVert_{\infty,Q}\le\lVert a-f_{\theta'}\rVert_{\infty,Q}+\lVert f_{\theta'}-a_{\theta'}\rVert_{\infty,Q}\le\varepsilon$. Hence $\{a_{\theta'}:\theta'\in G'\}\subset\mathcal M_{S,L}$ is an $\varepsilon$-net of $\mathcal M_{S,L}$, and $\mathcal N(\varepsilon,\mathcal M_{S,L})\le|G|$. As $\mathsf P_S\le CS^2$, $\mathcal W\le CS$ and $F_S=S^{\kappa_F}$, both $\log(e\mathsf P_S/S)$ and $\log(4\sqrt{p_d}F_SL_{\mathcal A}L_F)$ are at most $C\log S$ for $S\ge2$, which proves the claim.
\end{proof}

\section{Gaussian estimates}
\label{app:gauss}

The notation is that of Appendix~\ref{sec:divergence}, integrals without domain are over $\mathbb R^d$, and constants depend only on $d$, $m$, $T$, $Q$, $b$, $C_\nu$, $r_\nu$, $\lambda$, $\Lambda$ and $L_0$.

\subsection{Gaussian bounds}
\label{app:gauss-bounds}

\begin{lemma}
\label{lem:gauss}
For every $\mathfrak e\in(0,\frac12]$ there is a constant $C_{\mathfrak e}$, which depends in addition on $\mathfrak e$, such that the following hold for $0<t\le T$, $x,y,z\in\mathbb R^d$ and every $a$ that satisfies \eqref{eq:ellipticity}.
\begin{enumerate}[(i)]
\item $p_a(t,x,y)\le C_{\mathfrak e}\mathfrak g_{(1+\mathfrak e)\mu_a}(t,y-x)$.
\item $p_\star(t,x,y)\ge C_{\mathfrak e}^{-1}\mathfrak g_{(1-\mathfrak e)\mu}(t,y-x)$.
\item With $\alpha_0$ the exponent of Lemma~\ref{lem:aronson}, 
\begin{equation*}
|p_a(t,x,z)-p_a(t,x,y)|\le C_{\mathfrak e}(|z-y|/\sqrt t)^{\alpha_0}\bigl(\mathfrak g_{(1+\mathfrak e)\mu_a}(t,z-x)+\mathfrak g_{(1+\mathfrak e)\mu_a}(t,y-x)\bigr).
\end{equation*}

\end{enumerate}
\end{lemma}

As in Lemma~\ref{lem:aronson}, $C_{\mathfrak e}$ depends on $b$ only through $\lVert b\rVert_{\infty,\mathbb R^d}$.

\begin{proof}
\emph{(i)} If $y=x$, (i) follows from Lemma~\ref{lem:aronson}(i). Let $y\ne x$, $\mathbf n:=(y-x)/|y-x|$, $\varkappa:=\min\{\frac12,\mathfrak e^2\lambda/(32C_{\mathrm A})\}$ and $t':=(1-\varkappa)t$. We split the Chapman--Kolmogorov integral $p_a(t,x,y)=\int p_a(t',x,\xi)p_a(\varkappa t,\xi,y)\dd\xi$ at $|\xi-y|=\mathfrak e|y-x|/8$. If $|\xi-y|\ge\mathfrak e|y-x|/8$, Lemma~\ref{lem:aronson}(i), the choice of $\varkappa$ and $\lambda\le\mu_a$ give $p_a(\varkappa t,\xi,y)\le C_{\mathrm A}(\varkappa t)^{-d/2}\exp(-\mathfrak e^2|y-x|^2/(64C_{\mathrm A}\varkappa t))\le C_{\mathrm A}(\varkappa t)^{-d/2}\exp(-|y-x|^2/(2(1+\mathfrak e)\mu_at))$, and $p_a(t',x,\cdot)$ is a probability density. If $|\xi-y|<\mathfrak e|y-x|/8$, then $p_a(\varkappa t,\xi,y)\le C_{\mathrm A}(\varkappa t)^{-d/2}$ and $\mathbf n\cdot(\xi-x)\ge(1-\mathfrak e/8)|y-x|$. Let $X$ solve \eqref{eq:sde} with $\sigma=a^{1/2}$, started at $x$. Then $\mathbf n\cdot(X_v-x)=\int_0^v\mathbf n\cdot b(X_{v'})\dd v'+\mathsf M_v$, where $\mathsf M_v:=\int_0^v\mathbf n^\top a^{1/2}(X_{v'})\dd B_{v'}$ is a continuous martingale with $\langle\mathsf M\rangle_v\le\mu_av$. Put $\mathsf y:=((1-\mathfrak e/8)|y-x|-\lVert b\rVert_{\infty,\mathbb R^d}t)_+$. For $\mathsf l\ge0$, $\exp(\mathsf l\mathsf M_v-\mathsf l^2\langle\mathsf M\rangle_v/2)$ is a positive local martingale, hence a supermartingale with expectation at most one, and Markov's inequality with $\mathsf l:=\mathsf y/(\mu_at')$ gives $\int_{|\xi-y|<\mathfrak e|y-x|/8}p_a(t',x,\xi)\dd\xi\le\mathbf P(\mathsf M_{t'}\ge\mathsf y)\le\exp(-\mathsf l\mathsf y+\mathsf l^2\mu_at'/2)=\exp(-\mathsf y^2/(2\mu_at'))$. By $(A-A')_+^2\ge A^2-2AA'$ for $A,A'\ge0$ and $2|y-x|\lVert b\rVert_{\infty,\mathbb R^d}t\le\frac{\mathfrak e}8|y-x|^2+\frac8{\mathfrak e}\lVert b\rVert^2_{\infty,\mathbb R^d}t^2$, $\mathsf y^2\ge(1-\frac{3\mathfrak e}8)|y-x|^2-\frac8{\mathfrak e}\lVert b\rVert^2_{\infty,\mathbb R^d}t^2$. As $(1-\frac{3\mathfrak e}8)(1+\mathfrak e)\ge1$ for $\mathfrak e\le\frac12$ and $t^2/t'\le2T$, both parts of the integral are at most $C(\varkappa t)^{-d/2}\exp(-|y-x|^2/(2(1+\mathfrak e)\mu_at))$, which proves (i).

\emph{(ii)} Put $t':=(1-\frac{\mathfrak e}4)t$, $\mathsf X_v:=x+\sqrt\mu B_v$ and 
\begin{equation*}
\mathsf Z_v:=\exp(\mu^{-1/2}\int_0^vb(\mathsf X_{v'})\cdot\dd B_{v'}-(2\mu)^{-1}\int_0^v|b(\mathsf X_{v'})|^2\dd v')
\end{equation*}
for $0\le v\le t'$. Since $b$ is bounded, $\mathsf Z$ is a martingale by Novikov's condition \cite{karatzas1991brownian}, and, by Girsanov's theorem \cite{karatzas1991brownian}, $\widetilde B_v:=B_v-\mu^{-1/2}\int_0^vb(\mathsf X_{v'})\dd v'$ is a Brownian motion on $[0,t']$ under $\widetilde{\mathbf P}:=\mathsf Z_{t'}\cdot\mathbf P$. As $\dd\mathsf X_v=b(\mathsf X_v)\dd v+\sqrt\mu\dd\widetilde B_v$, $\mathsf X$ solves \eqref{eq:sde} with $\sigma=\sqrt\mu I_d$ under $\widetilde{\mathbf P}$, started at $x$, and the martingale problem for $\mu I_d$ and $b$ is well posed \cite{StroockVaradhan1979}, so that 
\begin{equation*}
\int_Ap_\star(t',x,\xi)\dd\xi=\widetilde{\mathbf P}(\mathsf X_{t'}\in A)=\mathbb E[\mathsf Z_{t'}\mathbf 1_A(\mathsf X_{t'})]
\end{equation*}
for every Borel set $A\subset\mathbb R^d$. Now $\mathsf Z_{t'}^{-4/\mathfrak e}$ is the product of the stochastic exponential at time $t'$ of $-4\mathfrak e^{-1}\mu^{-1/2}\int_0^\cdot b(\mathsf X_v)\cdot\dd B_v$, of expectation one by Novikov's condition, and of $\exp((8\mathfrak e^{-2}+2\mathfrak e^{-1})\mu^{-1}\int_0^{t'}|b(\mathsf X_v)|^2\dd v)$, so that 
\begin{equation*}
\mathbb E[\mathsf Z_{t'}^{-4/\mathfrak e}]\le\mathsf F:=\exp((8\mathfrak e^{-2}+2\mathfrak e^{-1})\lVert b\rVert^2_{\infty,\mathbb R^d}T/\mu).
\end{equation*}
Hölder's inequality with the exponents $1+\mathfrak e/2$ and $(2+\mathfrak e)/\mathfrak e$, then the Cauchy--Schwarz inequality, give
\begin{align*}
\mathbf P(\mathsf X_{t'}\in A)&=\mathbb E\Bigl[\bigl(\mathsf Z_{t'}\mathbf 1_A(\mathsf X_{t'})\bigr)^{\frac2{2+\mathfrak e}}\bigl(\mathsf Z_{t'}^{-2/\mathfrak e}\mathbf 1_A(\mathsf X_{t'})\bigr)^{\frac{\mathfrak e}{2+\mathfrak e}}\Bigr]\\
&\le\mathbb E\bigl[\mathsf Z_{t'}\mathbf 1_A(\mathsf X_{t'})\bigr]^{\frac2{2+\mathfrak e}}\bigl(\mathsf F\mathbf P(\mathsf X_{t'}\in A)\bigr)^{\frac{\mathfrak e}{2(2+\mathfrak e)}},
\end{align*}
hence 
\begin{equation*}
\int_Ap_\star(t',x,\xi)\dd\xi\ge\mathsf F^{-\mathfrak e/4}(\int_A\mathfrak g_\mu(t',\xi-x)\dd\xi)^{1+\mathfrak e/4}.
\end{equation*}
Let $\mathsf O$ be the ball of centre $y$ and radius $\sqrt{\mathfrak et}/2$. The Chapman--Kolmogorov equation and Lemma~\ref{lem:aronson}(i) give 
\begin{equation*}
p_\star(t,x,y)\ge\int_{\mathsf O}p_\star(t',x,\xi)p_\star(\mathfrak et/4,\xi,y)\dd\xi\ge C_{\mathrm A}^{-1}e^{-C_{\mathrm A}}(\mathfrak et/4)^{-d/2}\int_{\mathsf O}p_\star(t',x,\xi)\dd\xi.
\end{equation*}
For $\xi\in\mathsf O$, $|\xi-x|^2\le(|y-x|+\sqrt{\mathfrak et}/2)^2\le(1+\frac{\mathfrak e}4)(|y-x|^2+t)$, and $t/2\le t'\le t$; as $|\mathsf O|$ is a constant times $t^{d/2}$, 
\begin{equation*}
\int_{\mathsf O}\mathfrak g_\mu(t',\xi-x)\dd\xi\ge C^{-1}\exp(-(1+\mathfrak e/4)|y-x|^2/(2(1-\mathfrak e/4)\mu t)).
\end{equation*}
Since $(1+\frac{\mathfrak e}4)^2\le(1-\frac{\mathfrak e}4)/(1-\mathfrak e)$ for $\mathfrak e\le\frac12$, the last three bounds, with $A=\mathsf O$, give $p_\star(t,x,y)\ge C^{-1}t^{-d/2}\exp(-|y-x|^2/(2(1-\mathfrak e)\mu t))$, which is (ii).

\emph{(iii)} Let $r:=\min\{1,\sqrt t/4\}$ be the radius of Lemma~\ref{lem:aronson}(ii); then $r\ge c_T\sqrt t$, with $c_T:=\min\{T^{-1/2},\frac14\}$. If $|z-y|\ge r$, then $(|z-y|/\sqrt t)^{\alpha_0}\ge c_T^{\alpha_0}$, and (iii) follows from (i), as its left-hand side is at most $p_a(t,x,z)+p_a(t,x,y)$. If $|z-y|<r$, Lemma~\ref{lem:aronson}(ii) bounds $|p_a(t,x,z)-p_a(t,x,y)|$ by $C_{\mathrm A}c_T^{-\alpha_0}(|z-y|/\sqrt t)^{\alpha_0}$ times the supremum of $p_a(v,x,\xi)$ over $\frac34t<v\le t$ and $|\xi-y|<\sqrt dr$. For such $v,\xi$, (i) with $\mathfrak e/3$ in place of $\mathfrak e$, the inequality $|\xi-x|^2\ge(1-\frac{\mathfrak e}3)|y-x|^2-\frac3{\mathfrak e}|\xi-y|^2\ge(1-\frac{\mathfrak e}3)|y-x|^2-\frac{3dt}{16\mathfrak e}$ and $(1+\frac{\mathfrak e}3)/(1-\frac{\mathfrak e}3)\le1+\mathfrak e$ give $p_a(v,x,\xi)\le C\mathfrak g_{(1+\mathfrak e)\mu_a}(t,y-x)$.
\end{proof}

\begin{lemma}
\label{lem:derivatives}
Let $y\in\mathbb R^d$. Then the function $(t,z)\mapsto p_\star(t,z,y)$ is of class $C^{1,2}$ on $(0,T]\times\mathbb R^d$, and it satisfies $\partial_tp_\star=\mathcal L_{a_\star}p_\star$ there. For every $\mathfrak e\in(0,\frac12]$ there is a constant $C'_{\mathfrak e}$, which depends in addition on $\mathfrak e$, such that, for $0<t\le T$ and $z\in\mathbb R^d$,
\begin{equation*}
|\nabla_zp_\star(t,z,y)|\le\frac{C'_{\mathfrak e}}{\sqrt t}\mathfrak g_{(1+\mathfrak e)\mu}(t,y-z),
\qquad
\lVert\nabla_z^2p_\star(t,z,y)\rVert_F\le\frac{C'_{\mathfrak e}}t\mathfrak g_{(1+\mathfrak e)\mu}(t,y-z).
\end{equation*}
\end{lemma}

\begin{proof}
For $\varepsilon>0$, let $b_\varepsilon$ be the convolution of $b$ with a mollifier, as in the proof of Lemma~\ref{lem:aronson}, and $p_\varepsilon$ the transition density of \eqref{eq:sde} with the drift $b_\varepsilon$ and $\sigma=\sqrt\mu I_d$. As $\lVert b_\varepsilon\rVert_{\infty,\mathbb R^d}\le\lVert b\rVert_{\infty,\mathbb R^d}$, Lemma~\ref{lem:gauss}(i) holds for $p_\varepsilon$ with a constant independent of $\varepsilon$. By the proof of Lemma~\ref{lem:aronson}, with the horizon $2T$ in place of $T$, $\mathsf u_\varepsilon(t,z):=p_\varepsilon(t,z,y)$ is a classical solution of $\partial_t\mathsf u_\varepsilon=b_\varepsilon\cdot\nabla\mathsf u_\varepsilon+\frac\mu2\Tr(\nabla^2\mathsf u_\varepsilon)$ on $(0,2T)\times\mathbb R^d$. The operator $\frac\mu2\Tr(\nabla_z^2\cdot)+b_\varepsilon\cdot\nabla_z-\partial_t=\sum_{j=1}^dX_j^2+X_0$, with $X_j:=(\mu/2)^{1/2}\partial_{z_j}$ and $X_0:=b_\varepsilon\cdot\nabla_z-\partial_t$, smooth vector fields on $\mathbb R^{d+1}$ that span $\mathbb R^{d+1}$ at every point, is hypoelliptic \cite{Hormander1967}, so $\mathsf u_\varepsilon\in C^\infty((0,2T)\times\mathbb R^d)$.

Fix $(t,z)\in(0,T]\times\mathbb R^d$, $r:=\sqrt t/2$ and $\mathsf U:=\{\xi:|\xi-z|<r\}\times(t-r^2,t]$. Mapping $\mathsf U$ onto a cylinder of unit size gives an equation with the diffusion coefficient $\frac\mu2I_d$ and the drift $rb_\varepsilon$, of $C^1$ norm at most $(\sqrt T+T)\lVert b\rVert_{C^1}$. The interior Schauder estimate \cite{Lieberman1996}, applied there and transported back to $\mathsf U$, gives $r|\nabla\mathsf u_\varepsilon(t,z)|+r^2\lVert\nabla^2\mathsf u_\varepsilon(t,z)\rVert_F+r^2|\partial_t\mathsf u_\varepsilon(t,z)|\le C\sup_{\mathsf U}\mathsf u_\varepsilon$, and bounds the Hölder seminorms of exponent $\frac12$ of $\nabla^2\mathsf u_\varepsilon$ and $\partial_t\mathsf u_\varepsilon$ on $\{\xi:|\xi-z|<r/2\}\times(t-r^2/4,t]$ by $Cr^{-5/2}\sup_{\mathsf U}\mathsf u_\varepsilon$, with $C$ independent of $\varepsilon$. For $(v,\xi)\in\mathsf U$, $\frac34t<v\le t$ and $|\xi-z|<\sqrt t/2$, so Lemma~\ref{lem:gauss}(i) with $\mathfrak e/3$ in place of $\mathfrak e$, the inequality $|y-\xi|^2\ge(1-\frac{\mathfrak e}3)|y-z|^2-\frac{3t}{4\mathfrak e}$ and $(1+\frac{\mathfrak e}3)/(1-\frac{\mathfrak e}3)\le1+\mathfrak e$ give $\mathsf u_\varepsilon(v,\xi)\le C(4/3)^{d/2}(2\pi\mu t)^{-d/2}\exp(1/(2\mathfrak e\mu)-(1-\mathfrak e/3)|y-z|^2/(2(1+\mathfrak e/3)\mu t))\le C\mathfrak g_{(1+\mathfrak e)\mu}(t,y-z)$. The bounds of the lemma therefore hold for $p_\varepsilon$. As $\varepsilon\to0$, $p_\varepsilon(t,\cdot,\cdot)\to p_\star(t,\cdot,\cdot)$ locally uniformly, by the proof of Lemma~\ref{lem:aronson}. The bounds above, with $\mathfrak e=\frac12$, make $\mathsf u_\varepsilon$, $\nabla\mathsf u_\varepsilon$, $\nabla^2\mathsf u_\varepsilon$ and $\partial_t\mathsf u_\varepsilon$ bounded and equicontinuous on every compact subset of $(0,T]\times\mathbb R^d$, so that, by the Arzelà--Ascoli theorem, they converge locally uniformly along a sequence $\varepsilon_j\to0$. Hence $(t,z)\mapsto p_\star(t,z,y)$ is of class $C^{1,2}$, with the limits as derivatives, and letting $\varepsilon_j\to0$ in the equation and in the bounds proves the lemma.
\end{proof}

From now on, $\mathfrak e:=\frac1{128}$ in Lemmas~\ref{lem:gauss} and~\ref{lem:derivatives}.

\begin{lemma}
\label{lem:compare}
The following hold for $0<t\le T$ and $x,y,w\in\mathbb R^d$.
\begin{enumerate}[(i)]
\item Let $\varsigma>0$ and $0\le\varpi<1/(2\varsigma)$, and define $\varsigma'$ by $1/(2\varsigma')=1/(2\varsigma)-\varpi$. Then 
\begin{equation*}
e^{\varpi|w|^2/t}\mathfrak g_\varsigma(t,w)=(\varsigma'/\varsigma)^{d/2}\mathfrak g_{\varsigma'}(t,w).
\end{equation*}
If $0<\varsigma\le\varsigma'$, then $\mathfrak g_\varsigma(t,w)\le(\varsigma'/\varsigma)^{d/2}\mathfrak g_{\varsigma'}(t,w)$.
\item If $a$ satisfies \eqref{eq:ellipticity} and $\lVert a-a_\star\rVert_{\infty,\mathbb R^d}\le\mu/128$, then
\begin{equation*}
\mathfrak g_{(1+\mathfrak e)\mu_a}(t,y-x)\le Ce^{|y-x|^2/(64\mu t)}p_\star(t,x,y).
\end{equation*}
\end{enumerate}
\end{lemma}

\begin{proof}
Item (i) follows from the definition of $\mathfrak g_\varsigma$. For (ii), as the operator norm is at most the Frobenius norm, $\lambda\le\mu_a\le\mu+\mu/128=(1+\mathfrak e)\mu$. With $1/(1-\mathfrak e)\le1+2\mathfrak e$ and $1/(1+\mathfrak e)^2\ge1-2\mathfrak e$, we get $1/((1-\mathfrak e)\mu)-1/((1+\mathfrak e)\mu_a)\le\mu^{-1}(1/(1-\mathfrak e)-1/(1+\mathfrak e)^2)\le4\mathfrak e/\mu=1/(32\mu)$, hence $\mathfrak g_{(1+\mathfrak e)\mu_a}(t,w)\le(\mu/\lambda)^{d/2}e^{|w|^2/(64\mu t)}\mathfrak g_{(1-\mathfrak e)\mu}(t,w)$, and Lemma~\ref{lem:gauss}(ii), at $w=y-x$, concludes the proof.
\end{proof}

\subsection{Duhamel's formula and integrals along bridges}
\label{app:duhamel}

In this subsection and the next one, $a$ satisfies \eqref{eq:ellipticity}, and $g:=a-a_\star$ has compact support. For $0<t<\Delta\le T$ and $x,y\in\mathbb R^d$, by the Chapman--Kolmogorov equation, $z\mapsto p_\star(t,x,z)p_\star(\Delta-t,z,y)/p_\star(\Delta,x,y)$ is a probability density: that of the bridge of the stochastic process with diffusion coefficient $a_\star$ from $x$ to $y$, of duration $\Delta$, at time $t$. For a measurable $f\ge0$ on $\mathbb R^d$ and $z\in\mathbb R^d$, put $\mathbb E^t_{x,y}[f]:=\int f(z)p_\star(t,x,z)p_\star(\Delta-t,z,y)\dd z/p_\star(\Delta,x,y)$ and $\Upsilon_t(x,z,y):=\exp(|z-x|^2/(32\mu t)+|y-z|^2/(32\mu(\Delta-t)))$.

\begin{lemma}
\label{lem:duhamel}
Let $0<\Delta\le T$ and $x\in\mathbb R^d$. Then, for $0<t<\Delta$ and $y\in\mathbb R^d$, the integral
\begin{equation*}
\mathsf K_t(y):=\int p_a(t,x,z)\frac12\Tr\bigl(g(z)\nabla_z^2p_\star(\Delta-t,z,y)\bigr)\dd z
\end{equation*}
converges absolutely, $\int_0^\Delta\sup_{y\in\mathbb R^d}|\mathsf K_t(y)|\dd t<\infty$, and
\begin{equation}
\label{eq:duhamel}
p_a(\Delta,x,y)-p_\star(\Delta,x,y)=\int_0^\Delta\mathsf K_t(y)\dd t\qquad\text{for almost every }y\in\mathbb R^d .
\end{equation}
\end{lemma}

\begin{proof}
Here constants may also depend on $x$, $\Delta$ and $g$; we use Lemmas~\ref{lem:gauss} and~\ref{lem:derivatives} with $\mathfrak e=\frac12$, and $|\Tr(AA')|\le\lVert A\rVert_F\lVert A'\rVert_F$.

\emph{Step 1: absolute convergence.} If $0<t\le\Delta/2$, then $\Delta-t\ge\Delta/2$, Lemma~\ref{lem:derivatives} gives $\lVert\nabla_z^2p_\star(\Delta-t,z,y)\rVert_F\le C$, and $|\mathsf K_t(y)|\le C\lVert g\rVert_{\infty,\mathbb R^d}$, as $p_a(t,x,\cdot)$ is a probability density. For $0<v\le T$ and $y\in\mathbb R^d$, by Lemma~\ref{lem:derivatives}, $\nabla_zp_\star(v,\cdot,y)$ is integrable, has integrable derivatives and tends to zero at infinity, hence
\begin{equation}
\label{eq:centering}
\int\nabla_z^2p_\star(v,z,y)\dd z=0,
\qquad 0<v\le T,\quad y\in\mathbb R^d .
\end{equation}
Let $\Delta/2<t<\Delta$. By \eqref{eq:centering}, we may subtract $p_a(t,x,y)g(y)$ from $p_a(t,x,z)g(z)$ in $\mathsf K_t(y)$. As $t\ge\Delta/2$, Lemma~\ref{lem:gauss}(i) and (iii) give $p_a(t,x,y)\le C$ and $|p_a(t,x,z)-p_a(t,x,y)|\le C|z-y|^{\alpha_0}$; as $g$ is bounded and Lipschitz, $\lVert p_a(t,x,z)g(z)-p_a(t,x,y)g(y)\rVert_F\le C(|z-y|^{\alpha_0}+|z-y|)$. With Lemma~\ref{lem:derivatives}, uniformly in $y$, $|\mathsf K_t(y)|\le C(\Delta-t)^{-1}\int(|z-y|^{\alpha_0}+|z-y|)\mathfrak g_{3\mu/2}(\Delta-t,y-z)\dd z\le C((\Delta-t)^{\alpha_0/2-1}+(\Delta-t)^{-1/2})$. Both bounds are integrable on $(0,\Delta)$.

\emph{Step 2: the identity.} Let $f\in C_c^\infty(\mathbb R^d)$, and $\mathsf u(t,z):=\int p_\star(\Delta-t,z,y)f(y)\dd y$ for $0\le t<\Delta$, $z\in\mathbb R^d$. By Lemma~\ref{lem:derivatives}, which allows differentiation under the integral sign, $\mathsf u$ is of class $C^{1,2}$ on $[0,\Delta)\times\mathbb R^d$, $\partial_t\mathsf u+\mathcal L_{a_\star}\mathsf u=0$, and $\nabla\mathsf u$ is bounded on $[0,\Delta-\varepsilon]\times\mathbb R^d$ for every $\varepsilon\in(0,\Delta)$. Since $\int p_\star(\Delta-t,z,y)\dd y=1$, we have $\int\nabla_z^2p_\star(\Delta-t,z,y)\dd y=0$, and Lemma~\ref{lem:derivatives} yields $\lVert\nabla^2\mathsf u(t,z)\rVert_F=\lVert\int\nabla_z^2p_\star(\Delta-t,z,y)(f(y)-f(z))\dd y\rVert_F\le C\lVert\nabla f\rVert_{\infty,\mathbb R^d}(\Delta-t)^{-1/2}$. Let $X$ solve \eqref{eq:sde} with $\sigma=a^{1/2}$, started at $x$. Itô's formula on $[0,\Delta-\varepsilon]$, the martingale property of the stochastic integral, whose integrand is bounded, and Fubini's theorem give
\begin{equation*}
\mathbb E\bigl[\mathsf u(\Delta-\varepsilon,X_{\Delta-\varepsilon})\bigr]-\mathsf u(0,x)=\int_0^{\Delta-\varepsilon}\int p_a(t,x,z)\frac12\Tr\bigl(g(z)\nabla^2\mathsf u(t,z)\bigr)\dd z\dd t .
\end{equation*}
By Dynkin's formula for $a_\star$, $\sup_{z\in\mathbb R^d}|\mathsf u(\Delta-\varepsilon,z)-f(z)|\le\varepsilon\lVert\mathcal L_{a_\star}f\rVert_{\infty,\mathbb R^d}$, and, as $X$ has continuous paths, the left-hand side tends to $\mathbb E[f(X_\Delta)]-\mathsf u(0,x)$ as $\varepsilon\to0$. The right-hand side converges by dominated convergence and the bound on $\nabla^2\mathsf u$. Finally, $\nabla^2\mathsf u(t,z)=\int\nabla_z^2p_\star(\Delta-t,z,y)f(y)\dd y$, and Fubini's theorem, first in $(z,y)$ for a fixed $t$, then in $(t,y)$, which Step~1 allows, gives $\int f(y)(p_a(\Delta,x,y)-p_\star(\Delta,x,y))\dd y=\int f(y)\int_0^\Delta\mathsf K_t(y)\dd t\dd y$. Since $f$ is arbitrary, \eqref{eq:duhamel} follows.
\end{proof}

\begin{lemma}
\label{lem:bridge}
Let $0<\Delta\le T$, let $\mathsf k\ge0$ be integrable on $(0,\Delta)$, and let $f\ge0$ be measurable on $\mathbb R^d$. Then
\begin{equation*}
\int\int p_\star(\Delta,x,y)\Bigl(\int_0^\Delta\mathsf k(t)\mathbb E^t_{x,y}\bigl[\Upsilon_t(x,\cdot,y)f\bigr]\dd t\Bigr)^2\dd y\dd x\le C\lVert\mathsf k\rVert_{L_1(0,\Delta)}^2\lVert f\rVert^2_{L_2(\mathbb R^d)} .
\end{equation*}
\end{lemma}

\begin{proof}
For fixed $x,y$, the Cauchy--Schwarz inequality, for $\mathsf k(t)\dd t$ and for the bridge densities, bounds the squared time integral by $\lVert\mathsf k\rVert_{L_1(0,\Delta)}\int_0^\Delta\mathsf k(t)\mathbb E^t_{x,y}[\Upsilon_t(x,\cdot,y)^2f^2]\dd t$. For $0<t<\Delta$, the factor $p_\star(\Delta,x,y)$ cancels the denominator of the bridge density, and Tonelli's theorem gives
\begin{align*}
&\int p_\star(\Delta,x,y)\mathbb E^t_{x,y}\bigl[\Upsilon_t(x,\cdot,y)^2f^2\bigr]\dd y\\
&\qquad=\int p_\star(t,x,z)e^{\frac{|z-x|^2}{16\mu t}}f(z)^2\int p_\star(\Delta-t,z,y)e^{\frac{|y-z|^2}{16\mu(\Delta-t)}}\dd y\dd z .
\end{align*}
By Lemma~\ref{lem:gauss}(i) for $a_\star$ and Lemma~\ref{lem:compare}(i), with $\varsigma=(1+\mathfrak e)\mu$ and $\varpi=1/(16\mu)$, the inner integral is at most $C$, and $p_\star(t,x,z)e^{|z-x|^2/(16\mu t)}\le C\mathfrak g_{2\mu}(t,z-x)$. Since $\mathfrak g_{2\mu}(t,z-\cdot)$ has integral one, integrating in $x$ proves the claim.
\end{proof}

\subsection{Proof of Proposition~\ref{prop:chi-square}}
\label{app:chi-square}

\begin{proof}[Proof of Proposition~\ref{prop:chi-square}]
Fix $0<\Delta\le T$ and $x\in\mathbb R^d$; $\lVert g\rVert_F$ denotes the map $z\mapsto\lVert g(z)\rVert_F$.

\emph{Step 1: decomposition.} As $p_\star>0$, \eqref{eq:duhamel} gives $(p_a(\Delta,x,y)-p_\star(\Delta,x,y))/p_\star(\Delta,x,y)=\int_0^\Delta\mathsf H_t(y)\dd t$ for almost every $y$, with $\mathsf H_t(y):=\mathsf K_t(y)/p_\star(\Delta,x,y)$. For $\Delta/2\le t<\Delta$, \eqref{eq:centering} gives $\mathsf H_t=\mathsf H^{(1)}_t+\mathsf H^{(2)}_t$, with
\begin{align*}
\mathsf H^{(1)}_t(y)&:=\frac1{p_\star(\Delta,x,y)}\int\bigl(p_a(t,x,z)-p_a(t,x,y)\bigr)\frac12\Tr\bigl(g(z)\nabla_z^2p_\star(\Delta-t,z,y)\bigr)\dd z,\\
\mathsf H^{(2)}_t(y)&:=\frac{p_a(t,x,y)}{p_\star(\Delta,x,y)}\int\frac12\Tr\bigl((g(z)-g(y))\nabla_z^2p_\star(\Delta-t,z,y)\bigr)\dd z .
\end{align*}

\emph{Step 2: four bounds.} For $0<v\le T$ and $z,z'\in\mathbb R^d$, Lemmas~\ref{lem:derivatives} and~\ref{lem:compare}(ii) for $a_\star$ give the first bound below, and Lemmas~\ref{lem:gauss}(i) and~\ref{lem:compare}(ii) the second:
\begin{equation*}
\lVert\nabla_z^2p_\star(v,z,z')\rVert_F\le\frac Cve^{\frac{|z'-z|^2}{64\mu v}}p_\star(v,z,z'),
\qquad
p_a(v,z,z')\le Ce^{\frac{|z'-z|^2}{64\mu v}}p_\star(v,z,z').
\end{equation*}
(a) For $0<t<\Delta/2$, these bounds at the times $\Delta-t$ and $t$ give $|\mathsf H_t(y)|\le C(\Delta-t)^{-1}\mathbb E^t_{x,y}[\Upsilon_t(x,\cdot,y)\lVert g\rVert_F]$.

(b) Let $\Delta/2\le t<\Delta$. By Lemma~\ref{lem:gauss}(iii), $|\mathsf H^{(1)}_t|\le\mathsf R^{(1)}_t+\mathsf R^{(2)}_t$, with
\begin{multline*}
\mathsf R^{(1)}_t(y):=\frac C{p_\star(\Delta,x,y)}\\
\times\int\Bigl(\frac{|z-y|}{\sqrt t}\Bigr)^{\alpha_0}\mathfrak g_{(1+\mathfrak e)\mu_a}(t,z-x)\lVert g(z)\rVert_F\lVert\nabla_z^2p_\star(\Delta-t,z,y)\rVert_F\dd z,
\end{multline*}
and $\mathsf R^{(2)}_t$ defined likewise with $\mathfrak g_{(1+\mathfrak e)\mu_a}(t,y-x)$ in place of $\mathfrak g_{(1+\mathfrak e)\mu_a}(t,z-x)$. We bound $\mathfrak g_{(1+\mathfrak e)\mu_a}(t,z-x)$ by Lemma~\ref{lem:compare}(ii) and $\nabla_z^2p_\star$ by the first bound above; as $t^{-\alpha_0/2}\le2\Delta^{-\alpha_0/2}$ and 
\begin{equation*}
|z-y|^{\alpha_0}e^{|y-z|^2/(64\mu(\Delta-t))}\le C(\Delta-t)^{\alpha_0/2}e^{|y-z|^2/(32\mu(\Delta-t))},
\end{equation*}
we obtain 
\begin{equation*}
\mathsf R^{(1)}_t(y)\le C\Delta^{-\alpha_0/2}(\Delta-t)^{\alpha_0/2-1}\mathbb E^t_{x,y}[\Upsilon_t(x,\cdot,y)\lVert g\rVert_F].
\end{equation*}

(c) Let $\Delta/2\le t<\Delta$. As $\mathfrak g_\varsigma(t,\cdot)\le2^{d/2}\mathfrak g_\varsigma(\Delta,\cdot)$ for $\varsigma>0$, Lemma~\ref{lem:compare}(ii) gives $\mathfrak g_{(1+\mathfrak e)\mu_a}(t,y-x)\le Ce^{|y-x|^2/(64\mu\Delta)}p_\star(\Delta,x,y)$. Lemma~\ref{lem:derivatives}, the inequality of (b) on $|z-y|^{\alpha_0}$ and Lemma~\ref{lem:compare}(i) yield $|z-y|^{\alpha_0}\lVert\nabla_z^2p_\star(\Delta-t,z,y)\rVert_F\le C(\Delta-t)^{\alpha_0/2-1}\mathfrak g_{2\mu}(\Delta-t,y-z)$. Hence, with $\ast$ the convolution in space, $\mathsf R^{(2)}_t(y)\le C\Delta^{-\alpha_0/2}(\Delta-t)^{\alpha_0/2-1}e^{|y-x|^2/(64\mu\Delta)}(\mathfrak g_{2\mu}(\Delta-t,\cdot)\ast\lVert g\rVert_F)(y)$.

(d) Let $\Delta/2\le t<\Delta$. As in (c), $p_a(t,x,y)\le Ce^{|y-x|^2/(64\mu\Delta)}p_\star(\Delta,x,y)$, and Lemmas~\ref{lem:derivatives} and~\ref{lem:compare}(i) give $|\mathsf H^{(2)}_t(y)|\le C(\Delta-t)^{-1}e^{|y-x|^2/(64\mu\Delta)}\mathsf W_{\Delta-t}(y)$, with $\mathsf W_v(y):=\int\mathfrak g_{2\mu}(v,y-z)\lVert g(z)-g(y)\rVert_F\dd z$.

\emph{Step 3: integration.} Put $\mathsf I_1:=\int_0^{\Delta/2}|\mathsf H_t|\dd t$, $\mathsf I_2:=\int_{\Delta/2}^\Delta\mathsf R^{(1)}_t\dd t$, $\mathsf I_3:=\int_{\Delta/2}^\Delta\mathsf R^{(2)}_t\dd t$ and $\mathsf I_4:=\int_{\Delta/2}^\Delta|\mathsf H^{(2)}_t|\dd t$. By Step~1, the inner integral of the proposition is at most $4\sum_{\iota=1}^4\int p_\star(\Delta,x,y)\mathsf I_\iota(y)^2\dd y$; we integrate each term in $x$.

For $\mathsf I_1$ and $\mathsf I_2$, we apply Lemma~\ref{lem:bridge} with $f:=\lVert g\rVert_F$ and the weights given by (a) and (b): $\mathsf k_1(t):=C(\Delta-t)^{-1}$ for $0<t<\Delta/2$, $\mathsf k_2(t):=C\Delta^{-\alpha_0/2}(\Delta-t)^{\alpha_0/2-1}$ for $\Delta/2\le t<\Delta$, both zero elsewhere. Their integrals, $C\log2$ and $2C\alpha_0^{-1}2^{-\alpha_0/2}$, do not depend on $\Delta$, so both contributions are at most $C\lVert g\rVert^2_{L_2(\mathbb R^d)}$.

For $\mathsf I_3$, the Cauchy--Schwarz inequality for the weight $\mathsf k_2$ and Jensen's inequality $(\mathfrak g_{2\mu}(v,\cdot)\ast\lVert g\rVert_F)^2\le\mathfrak g_{2\mu}(v,\cdot)\ast\lVert g\rVert_F^2$, $0<v\le T$, give
\begin{equation*}
\mathsf I_3(y)^2\le Ce^{|y-x|^2/(32\mu\Delta)}\int_{\Delta/2}^\Delta\mathsf k_2(t)\bigl(\mathfrak g_{2\mu}(\Delta-t,\cdot)\ast\lVert g\rVert_F^2\bigr)(y)\dd t .
\end{equation*}
By Lemmas~\ref{lem:gauss}(i) and~\ref{lem:compare}(i), $p_\star(\Delta,x,y)e^{|y-x|^2/(32\mu\Delta)}\le C\mathfrak g_{2\mu}(\Delta,y-x)$; integrating in $x$, then in $y$, bounds the contribution of $\mathsf I_3$ by $C\lVert g\rVert^2_{L_2(\mathbb R^d)}$.

For $\mathsf I_4$, the Cauchy--Schwarz inequality for the weight $v^{-1/2}\dd v$ on $(0,\Delta/2]$ gives 
\begin{equation*}
(\int_0^{\Delta/2}\mathsf W_v(y)v^{-1}\dd v)^2\le\sqrt{2\Delta}\int_0^{\Delta/2}\mathsf W_v(y)^2v^{-3/2}\dd v,
\end{equation*}
and the integrations used for $\mathsf I_3$ bound the contribution of $\mathsf I_4$ by
\begin{equation*}
C\sqrt\Delta\int_0^{\Delta/2}v^{-3/2}\lVert\mathsf W_v\rVert^2_{L_2(\mathbb R^d)}\dd v .
\end{equation*}
By Taylor's formula and Minkowski's inequality, $\lVert g(\cdot-w)-g\rVert_{L_2(\mathbb R^d)}\le|w|\lVert\nabla g\rVert_{L_2(\mathbb R^d)}$ for $w\in\mathbb R^d$, hence 
\begin{equation*}
\lVert\mathsf W_v\rVert_{L_2(\mathbb R^d)}\le\int\mathfrak g_{2\mu}(v,w)\lVert g(\cdot-w)-g\rVert_{L_2(\mathbb R^d)}\dd w\le C\sqrt v\lVert\nabla g\rVert_{L_2(\mathbb R^d)}.
\end{equation*}
The contribution of $\mathsf I_4$ is thus at most $C\Delta\lVert\nabla g\rVert^2_{L_2(\mathbb R^d)}$, and the four contributions prove the proposition.
\end{proof}

\section{Auxiliary proofs for Appendices~\ref{app:upper} and~\ref{app:lower}}
\label{app:gap}

\begin{proof}[Proof of Lemma~\ref{lem:no-spike}]
Put $\mathsf h:=\lVert g\rVert_{\infty,Q}$, attained at some $x_0\in Q$, and let $r_Q$ be the smallest side length of $Q$. For $\varepsilon\in(0,r_Q]$, some cube $B\subset Q$ of side $\varepsilon$ contains $x_0$. Let $P_g$ be the Taylor polynomial of $g$ of degree $j-1$ at $x_0$; Taylor's formula on the convex set $B$ gives $\lVert g(x)-P_g(x)\rVert_F\le C_{d,j}L'\varepsilon^j$ for $x\in B$. On the space of polynomials of degree less than $j$ with values in $\mathbb S^d$, the norms $\varepsilon^{-d/2}\lVert\cdot\rVert_{L_2(B)}$ and $\lVert\cdot\rVert_{\infty,B}$ are equivalent, with constants depending only on $d$ and $j$ (by finite dimension on the unit cube, and an affine change of variables). As $\lVert P_g\rVert_{\infty,B}\ge\lVert P_g(x_0)\rVert_F=\mathsf h$, we get $\lVert g\rVert_{L_2(B)}\ge\lVert P_g\rVert_{L_2(B)}-\lVert g-P_g\rVert_{L_2(B)}\ge\varepsilon^{d/2}(c_{d,j}\mathsf h-C_{d,j}L'\varepsilon^j)$. Take $\varepsilon=\min\{r_Q,(c_{d,j}\mathsf h/(2C_{d,j}L'))^{1/j}\}$. If the minimum is the second term, then $\lVert g\rVert^2_{L_2(Q)}\ge c\mathsf h^2(\mathsf h/L')^{d/j}$, that is, $\mathsf h^{d+2j}\le CL'^d\lVert g\rVert^{2j}_{L_2(Q)}$. If it is $r_Q$, then $\lVert g\rVert^2_{L_2(Q)}\ge c\mathsf h^2$, and $\mathsf h\le L'$ gives the same inequality. Lemma~\ref{lem:design} replaces $L_2(Q)$ by $L_2(\mathbb P_M)$.
\end{proof}

\begin{proof}[Proof of Corollary~\ref{cor:occupation}]
By Lemma~\ref{lem:no-spike}, $\lVert g\rVert_{\infty,Q}^{2-4/d}\le CL'^{\frac{2(d-2)}{d+2j}}\mathsf v_g^{\frac{2j(d-2)}{d(d+2j)}}$. Inserted in the first term of $\mathsf b_g$, this turns the exponent of $\mathsf v_g$ into $\frac2d+\frac{2j(d-2)}{d(d+2j)}=\frac{2(d+2j)+2j(d-2)}{d(d+2j)}=\frac{2(j+1)}{d+2j}$.
\end{proof}

\begin{proof}[Proof of Lemma~\ref{lem:hypotheses}]
Let $(\mathsf c,k,J)$ be admissible, $x\in Q$, and $\gamma\in\mathbb N_0^d$ with $|\gamma|_1\le2$. Then $|\gamma|_\infty\le2\le p-1$ and $\langle\gamma,\boldsymbol k\rangle=k|\gamma|_1$. By Lemma~\ref{lem:structure}(ii), at most $C_\psi$ of the functions $\psi_{\boldsymbol k,i}=2^{dk/2}\Psi_{\boldsymbol k,i}$ do not vanish at $x$, and $|\partial^\gamma\psi_{\boldsymbol k,i}|\le C_\psi2^{dk/2+k|\gamma|_1}$. As $m\ge2$ and $\psi_{\boldsymbol k,J}=0$ outside $Q$, the first condition of \eqref{eq:hyp-conditions} gives
\begin{equation*}
\bigl\lVert\partial^\gamma(\mathsf c\psi_{\boldsymbol k,J})\bigr\rVert_{\infty,\mathbb R^d}\le C_\psi^2\mathsf c2^{k(d/2+m)}\le C_\psi^2c_{\mathrm{adm}}\le\min\Bigl\{1,\frac\mu{128},\frac{\Lambda-\lambda}2\Bigr\}.
\end{equation*}

\emph{Proof of (i).} For $x\in\mathbb R^d$, the eigenvalues of $a_J(x)$ are $\mu$ and $\mu+\mathsf c\psi_{\boldsymbol k,J}(x)\in[\lambda,\Lambda]$ (by the display and the definition of $\mu$), and $\lVert a_J(x)-a_\star\rVert_F=|\mathsf c\psi_{\boldsymbol k,J}(x)|\le\mu/128$. The derivatives of order one and two of $a_J$ are those of $\mathsf c\psi_{\boldsymbol k,J}$ times $e_1e_1^\top$, of Frobenius norm one, hence bounded by one; with $\lVert a_J(x)\rVert_F\le\lVert a_\star\rVert_F+1$, $\lVert a_J\rVert_{C^2}\le\mu\sqrt d+1\le L^\ast\le L_0$. Hence $a_J$ satisfies \eqref{eq:ellipticity}, condition (a) of Definition~\ref{def:class}.

By the proof of Lemma~\ref{lem:nonempty}, $a_\star=\sum_{i\in\mathcal I_{\boldsymbol 0}}w^\star_{\boldsymbol 0,i}\psi_{\boldsymbol 0,i}$ on $Q$, and $\boldsymbol k\ne\boldsymbol 0$ as $k\ge k_Q\ge l_p\ge1$. By uniqueness in Lemma~\ref{lem:prewavelets}(i), the coefficients of $a_J$ are $w^\star_{\boldsymbol 0,i}$ at level $\boldsymbol 0$, $\mathsf ce_1e_1^\top$ at $(\boldsymbol k,i)$ for $i\in J$, and zero elsewhere. Condition (b) holds at level $\boldsymbol 0$ as in the proof of Lemma~\ref{lem:nonempty}, and at $(\boldsymbol k,i)$, $i\in J$, where $|\boldsymbol k|_1=dk$ and $|\boldsymbol k|_\infty=k$, the first condition of \eqref{eq:hyp-conditions} and $c_{\mathrm{adm}}\le1\le L_0$ give $|\mathsf ce_1e_1^\top|=\mathsf c\le c_{\mathrm{adm}}2^{-k(d/2+m)}\le L_02^{-|\boldsymbol k|_1/2-m|\boldsymbol k|_\infty}$. For condition (c), let $S\ge1$. If $S\ge s+H_0$, the $S$ largest coefficients include all nonzero ones, and the left-hand side of (c) vanishes. If $S<H_0$, the definition of $R^\ast$ and $s\mathsf c^2\le1$ give $\sum_{j>S}|w|_{(j)}^2\le\lVert w^\star\rVert^2_{\ell_2}+s\mathsf c^2\le (R^\ast)^2H_0^{-2m}\le R^2S^{-2m}$. If $H_0\le S<s+H_0$, the sum of the squares of the $S$ largest norms is at least that over the $H_0$ coefficients of level $\boldsymbol 0$ and $S-H_0$ coefficients equal to $\mathsf ce_1e_1^\top$, so $\sum_{j>S}|w|_{(j)}^2\le(s+H_0-S)\mathsf c^2\le s\mathsf c^2$. Then, if $S<2s$, the second condition of \eqref{eq:hyp-conditions} gives $s\mathsf c^2\le R^2/(2(2s)^{2m})\le R^2S^{-2m}$; otherwise $S<s+H_0\le S/2+H_0$, so $S<2H_0$, and the third condition and the definition of $R^\ast$ give $s\mathsf c^2\le4^{-m}\le (R^\ast)^2(2H_0)^{-2m}\le R^2S^{-2m}$. Thus (c) holds, which proves (i).

\emph{Proof of (ii).} For $x\in Q$, $\lVert a_J(x)-a_{J'}(x)\rVert_F=\mathsf c|\psi_{\boldsymbol k,J}(x)-\psi_{\boldsymbol k,J'}(x)|$, and $\psi_{\boldsymbol k,J}-\psi_{\boldsymbol k,J'}$ is the sum of the $\psi_{\boldsymbol k,i}$, $i\in J\setminus J'$, and $-\psi_{\boldsymbol k,i}$, $i\in J'\setminus J$. Lemma~\ref{lem:prewavelets}(ii) gives (ii), with $C_{\mathrm{hyp}}\ge C_\psi$.

\emph{Proof of (iii).} For $x\in\mathbb R^d$ and $1\le j\le d$, $\lVert a_J(x)-a_\star\rVert_F=\mathsf c|\psi_{\boldsymbol k,J}(x)|$ and $\lVert\partial_j(a_J-a_\star)(x)\rVert_F=\mathsf c|\partial_j\psi_{\boldsymbol k,J}(x)|$. The upper bound in \eqref{eq:riesz} yields $\lVert\psi_{\boldsymbol k,J}\rVert^2_{L_2(Q)}\le C_\psi s$. At each point, at most $C_\psi$ of the functions $\partial_j\psi_{\boldsymbol k,i}$ do not vanish, and the Cauchy--Schwarz inequality gives
\begin{equation*}
\lVert\partial_j\psi_{\boldsymbol k,J}\rVert^2_{L_2(\mathbb R^d)}\le C_\psi\sum_{i\in J}\lVert\partial_j\psi_{\boldsymbol k,i}\rVert^2_{L_2(\mathbb R^d)}\le C4^ks ,
\end{equation*}
where the last inequality holds as $|\partial_j\psi_{\boldsymbol k,i}|\le C_\psi2^{dk/2+k}$ (Lemma~\ref{lem:structure}(ii)) on a support of volume at most $C2^{-dk}$ (as in the proof of Lemma~\ref{lem:prewavelets}(i)). Summing over $j$ and multiplying by $4^{-k}$ proves (iii), with $C_{\mathrm{hyp}}$ depending only on $d$, $m$ and $Q$.
\end{proof}

\begin{proof}[Proof of Lemma~\ref{lem:gv}]
We follow the proof of the Varshamov--Gilbert bound \cite{Tsybakov2009}. Let $\mathfrak J$ be a maximal family of subsets of $\mathcal J_k$ with $s$ elements such that $|J\mathbin{\triangle}J'|>s/2$ for all distinct $J,J'\in\mathfrak J$. Fix $J\subset\mathcal J_k$ with $|J|=s$. If $J'\subset\mathcal J_k$, $|J'|=s$ and $|J\mathbin{\triangle}J'|\le s/2$, then $j:=|J'\setminus J|=\frac12|J\mathbin{\triangle}J'|\le s/4$, and $J'$ is determined by $J\cap J'$, a subset of $J$ with $s-j$ elements, and by $J'\setminus J$, a subset of $\mathcal J_k$ with $j$ elements. As $u\mapsto(e|\mathcal J_k|/u)^u$ is nondecreasing on $(0,|\mathcal J_k|]$, $\binom{|\mathcal J_k|}j\le(4e|\mathcal J_k|/s)^{s/4}$ for $0\le j\le s/4$, so the number of such $J'$ is at most $\sum_{0\le j\le s/4}\binom s{s-j}\binom{|\mathcal J_k|}j\le2^s(4e|\mathcal J_k|/s)^{s/4}$. By maximality, every subset of $\mathcal J_k$ with $s$ elements is at symmetric difference at most $s/2$ from an element of $\mathfrak J$, and there are $\binom{|\mathcal J_k|}s\ge(|\mathcal J_k|/s)^s$ such subsets, so
\begin{equation*}
\log|\mathfrak J|\ge s\log\frac{|\mathcal J_k|}s-s\log2-\frac s4\log\frac{4e|\mathcal J_k|}s=\frac{3s}4\log\frac{|\mathcal J_k|}s-\frac s4\log(64e)\ge\frac s2\log\frac{|\mathcal J_k|}s ,
\end{equation*}
where the last inequality holds as $|\mathcal J_k|/s\ge175\ge64e$.
\end{proof}

\section{Details of the numerical experiments}
\label{app:numerics}

This appendix completes Section~\ref{sec:numerics}. Table~\ref{tab:numerics-protocol} gives the protocol, and Table~\ref{tab:numerics-risk} the risks shown in Figures~\ref{fig:upper-bound} and~\ref{fig:comparison}.

\begin{table}[ht]
\centering
\small
\begin{tabular}{@{}p{0.24\textwidth}p{0.70\textwidth}@{}}
\toprule
Item & Value \\
\midrule
Coefficient & In \eqref{eq:numerics-coefficient}, the directions $u_k$ are drawn uniformly on the unit sphere. Each $\phi_k$ is a product of B-splines of degree $6$ with knots on the dyadic grid of $Q$ of level $4$ or $5$, in one coordinate for $k\le4$ and in two coordinates for $k\ge5$, with centres in $[-1.5,2]$. The coefficient is drawn once for each dimension. \\
Data & For each repetition, $2048$ training paths, of which the first $N$ are used, $1000$ validation paths and $1000$ test paths, simulated in double precision. \\
Risk & The mean of $\lVert\widehat a(x)-a(x)\rVert_F^2$ over the $1000M$ test points $x$, the points outside $Q$ contributing zero. \\
Neural network & Activation $\tanh$, with $8$ hidden layers for $d=2$ and $10$ for $d=5$, of width $16$ or $32$. The proportion of nonzero weights is $0.5$ or $1$; after each optimization step, the weights of largest modulus are kept and the others are set to zero. The bounds $F_S$, $B_H$ and $L$ of Definitions~\ref{def:networks} and~\ref{def:decoded-class} are not imposed. \\
Optimization & Adam with learning rate $10^{-3}$ and cosine decay, batches of $4096$ points, gradients clipped at norm $1$, at most $20000$ steps. \\
Early stopping & The validation error is computed every $200$ steps, and the training stops after $20$ evaluations without improvement. \\
Kernel estimator & Nadaraya--Watson with a Gaussian kernel and a bandwidth in $\{0.025,0.05,0.1,0.2,0.4,0.8,1.6,3.2\}$. Its risk is computed on $20000$ test points. \\
Projection & Least-squares projection on the prewavelets of level at most $J$ in every coordinate, with $J\in\{0,\dots,5\}$, that is, on $(2^J+6)^2$ functions for each entry, with a ridge penalty. It is computed for $d=2$ only. \\
Selection & In Figure~\ref{fig:comparison}, for each $d$, each $N$ and each method, we keep the configuration with the smallest mean validation error. The validation error is computed with the true coefficient, which is not available in practice. \\
Reference & The risk of the constant predictor $I_d$ is $0.41$ for $d=2$ and $0.52$ for $d=5$. \\
Hardware & One NVIDIA RTX PRO 4000 GPU, with PyTorch 2.14.1. \\
\bottomrule
\end{tabular}
\caption{Protocol of the numerical experiments.}
\label{tab:numerics-protocol}
\end{table}

\begin{table}[ht]
\centering
\small
\begin{tabular}{@{}llrrrrr@{}}
\toprule
$d$ & Method & $N=128$ & $256$ & $512$ & $1024$ & $2048$ \\
\midrule
$2$ & Neural network, selected & $1.73$ & $0.98$ & $0.55$ & $0.35$ & $0.24$ \\
$2$ & Neural network, fixed & $1.88$ & $0.98$ & $0.55$ & $0.37$ & $0.31$ \\
$2$ & Prewavelet projection & $8.00$ & $3.55$ & $1.56$ & $0.94$ & $0.69$ \\
$2$ & Kernel & $4.44$ & $3.39$ & $1.71$ & $0.99$ & $0.69$ \\
\midrule
$5$ & Neural network, selected & $4.62$ & $3.46$ & $1.78$ & $1.43$ & $1.22$ \\
$5$ & Neural network, fixed & $4.62$ & $3.50$ & $1.78$ & $1.43$ & $1.22$ \\
$5$ & Kernel & $29.2$ & $26.0$ & $21.5$ & $18.7$ & $17.1$ \\
\bottomrule
\end{tabular}
\caption{Mean estimation risk over $30$ repetitions, in units of $10^{-2}$. \emph{Selected}: the configuration selected on the validation paths, as in Figure~\ref{fig:comparison}. \emph{Fixed}: width $32$ and half of the weights, as in Figure~\ref{fig:upper-bound}.}
\label{tab:numerics-risk}
\end{table}

\paragraph{Fitted curves.}
In Figure~\ref{fig:upper-bound}, the constants of the curve $A+B\log(NM)/(NM)$ are fitted by least squares to the five mean risks. We obtain $A=1.1\cdot10^{-3}$ and $B=114$ for $d=2$, and $A=9.3\cdot10^{-3}$ and $B=256$ for $d=5$. For $d=2$, the three other architectures follow the same form, with a coefficient of determination of at least $0.99$. For $d=5$, some trainings of the other architectures diverge, and their mean risk is not monotone in $N$.

\paragraph{Optimization.}
For $N\ge512$, most trainings reach the maximal number of steps, with a validation error that still decreases. The risks reported for these values of $N$ therefore include an optimization gap.

\end{document}